\documentclass[a4paper,11pt]{amsart}
\usepackage{amsfonts,bm}
\usepackage{amssymb}
\usepackage[utf8]{inputenc}
\usepackage{amsmath}
\usepackage{pdflscape}
\usepackage{float}
\usepackage{tikz}
\usetikzlibrary{arrows.meta,positioning}
\usepackage{multicol}
\usepackage{easyReview}
\usepackage{graphicx}
\usepackage[colorlinks=true, linkcolor=red, citecolor=blue]{hyperref}
\usepackage{booktabs}
\newcommand{\nv}[1]{#1}

\usepackage[]{epsfig}
\usepackage[]{pstricks}
\usepackage{tikz}

\newtheorem{theorem}{Theorem}[section]
\newtheorem{proposition}[theorem]{Proposition}
\newtheorem{lemma}[theorem]{Lemma}
\newtheorem{corollary}[theorem]{Corollary}

\newtheorem{remark}{Remark}
\theoremstyle{remark}

\usepackage{mathrsfs}

\numberwithin{equation}{section}
\makeatletter
\@namedef{subjclassname@2010}{\textup{2020} Mathematics Subject Classification}
\makeatother

\usepackage{algorithm}
\usepackage{algpseudocode}
 
\DeclareMathOperator{\Real}{Re}
\DeclareMathOperator{\Imag}{Im}

\usepackage{caption}

\begin{document}
	
	\pagenumbering{arabic}	
	\title[Numerical 1-D Schrödinger Equation]{A convergent Galerkin--Newton method for numerical bilinear Schrödinger control}
	\author[Capistrano-Filho]{Roberto de A. Capistrano-Filho*}
	\address{Departamento de Matem\'atica,  Universidade Federal de Pernambuco (UFPE), 50740-545, Recife (PE), Brazil.}
\email{\url{roberto.capistranofilho@ufpe.br}}

\author[Carvalho]{Pitagoras P. de Carvalho}
	\address{Coordenação de Matemática, Universidade Estadual do Piauí (UESPI), Teresina (PI), Brazil.}
		\email{\url{pitagorascarvalho@ccn.uespi.br, pitagorascarvalho@gmail.com}}
		
	\author[Henriques]{Jefferson Henriques Bezerra}
	\address{Departamento de Matem\'atica,  Universidade Federal de Pernambuco (UFPE), 50740-545, Recife (PE), Brazil.}
	\email{\url{jefferson.henriques@ufpe.br}}

\thanks{*Corresponding author: \url{roberto.capistranofilho@ufpe.br}}
		

\date{\today}
	
\begin{abstract}
We study the numerical approximation of the local controllability problem for a one-dimensional bilinear Schrödinger equation based on the local controllability framework developed by Urbani \cite{urbani2018}. More precisely, we construct
a convergent numerical scheme for computing controls that steer initial states close to the ground state toward the corresponding ground-state trajectory at a prescribed final time. The method combines a spectral Galerkin approximation of the Schrödinger dynamics, a finite-dimensional truncation of the associated trigonometric moment problem, and a modified Newton iteration for the nonlinear end-point map. Using the right inverse constructed in the moment space, we prove the consistency of the Galerkin approximation and establish the convergence of the resulting Galerkin--Newton scheme. In particular, we show that the computed controls converge in the successive limits in which the Galerkin truncation is first removed for fixed moment dimension, followed by the moment truncation. Finally, we present numerical experiments, implemented in GNU Octave, that validate the theory developed here. For the potential $\mu(x)=x$, they reproduce the rate of the Galerkin approximation, the geometric convergence of the modified Newton iteration with an observed rate independent of the moment dimension, the convergence of the computed controls as the Galerkin and moment truncations are removed, and the transfer from the ground state to nearby targets. Comparing two assemblies of the coupling matrix, by the trapezoidal rule and in closed form, we also show that the quadrature error sets a floor on the terminal error that the residual of the iteration does not reveal; for $\mu(x)=e^{-x^2}$, which admits no closed form, this floor is detected by doubling the quadrature nodes.
\end{abstract}
	\maketitle
	\tableofcontents
\section{Introduction}

Bilinear control problems arise naturally in quantum dynamics, where
an external field acts multiplicatively on the state of the system.
Such systems form an important class of infinite-dimensional control
problems and have been studied both in abstract settings and for
Schr\"odinger equations; see, for instance,
\cite{BallMarsdenSlemrod1982,beauchard2005local,
beauchard2010local,chambrion2009controllability,Nersesyan2010}.
For Schr\"odinger equations, this leads to control systems in which the
uncontrolled dynamics is linear, while the dependence on the control
introduces a nonlinear input--state interaction. A central question is
whether one can construct a time-dependent control capable of steering
the solution from a prescribed initial state to a desired target at a
given final time.

In an abstract Hilbert space setting, such systems can be written as
\[
i u'(t)
=
Au(t)-p(t)Bu(t),
\]
where $A$ is the generator of the free Schr\"odinger dynamics,
$B$ is a bounded control operator, and
$p\in L^2(0,T;\mathbb R)$ is the scalar control. When $A$ is
self-adjoint with compact resolvent, its eigenfunctions form an
orthonormal basis, and the dynamics can be represented as an infinite
system of coupled spectral modes. This spectral structure is fundamental
in the analysis of bilinear quantum systems and underlies several
controllability results; see
\cite{beauchard2010local,chambrion2009controllability,
boussaid2013weakly,urbani2018}.

The control problem considered here is studied locally around the
ground-state trajectory associated with the first eigenfunction
$\varphi_1$. Linearizing the end-point map around this reference
trajectory leads to a trigonometric moment problem involving the shifted
spectral frequencies
\begin{equation}\label{freq}
\omega_k=\lambda_k-\lambda_1
\end{equation}
and the coupling coefficients
\begin{equation}\label{coup}
\langle B\varphi_1,\varphi_k\rangle.
\end{equation}
This mechanism is classical in the local controllability analysis of
bilinear Schr\"odinger equations and is developed, in particular, in
\cite{beauchard2005local,beauchard2010local,urbani2018}. The coupling
coefficients measure the interaction between the ground state and the
higher spectral modes and play a decisive role in the solvability of
the linearized control problem.

In the Dirichlet--Robin setting considered in this work, the relevant
quantitative nondegeneracy condition takes the form
\[
\left|
\langle B\varphi_1,\varphi_k\rangle
\right|
\geq
\frac{C}{\lambda_k},
\qquad
k\geq1,
\]
for some constant $C>0$. Together with the spectral properties of the
Dirichlet--Robin Laplacian, this condition provides the basis for the
moment construction and the local controllability framework developed
by Urbani \cite[Section~5.4.1]{urbani2018}, on which the numerical
analysis of the present paper is built.

\subsection{Theoretical controllability}

The local controllability of bilinear Schr\"odinger equations has been studied extensively from different points of view. A fundamental result was obtained by Beauchard \cite{beauchard2005local}, who proved local exact controllability around the ground state for a one-dimensional Schr\"odinger equation with bilinear control. This approach was further
developed by Beauchard and Laurent \cite{beauchard2010local}, combining spectral analysis, moment problems, and an inverse mapping argument. The influence of the control time and the occurrence of minimal-time phenomena were subsequently investigated by Beauchard and Morancey \cite{BeauchardMorancey2014}. More recently, Bournissou
\cite{bournissou2023local} established local controllability results
for the bilinear one-dimensional Schr\"odinger equation together with
simultaneous estimates on the control.

Approximate controllability results based on different mechanisms were
also obtained by Nersesyan \cite{Nersesyan2010}, while global
controllability properties for discrete-spectrum quantum systems were
investigated, among others, in
\cite{chambrion2009controllability,boussaid2013weakly}. These works
illustrate the central role played by the spectral structure of the
uncontrolled operator and by the interaction between the control
potential and its eigenfunctions.

The moment method plays a central role in several of these local
controllability results. After linearization around the ground-state
trajectory, the control problem is reduced to a trigonometric moment
problem involving the spectral gaps \eqref{freq} and the coupling
coefficients \eqref{coup}. Moment techniques constitute a classical
tool in the controllability of partial differential equations; see,
for instance, \cite{russell1978}. In the bilinear Schr\"odinger
setting, their solvability is closely related to spectral gap
properties and to quantitative nondegeneracy of the coupling
coefficients.

Related developments have also been obtained for bilinear control of
parabolic-type evolution equations. Alabau-Boussouira, Cannarsa, and
Urbani studied exact controllability to the ground state
\cite{AlabauBoussouiraCannarsaUrbani2018}, as well as stabilization
and controllability to eigensolutions
\cite{AlabauBoussouiraCannarsaUrbani2019,
AlabauBoussouiraCannarsaUrbani2021}. Bilinear controllability to
eigensolutions has also been investigated on compact networks for the
heat equation by Cannarsa, Duca, and Urbani
\cite{CannarsaDucaUrbani2021}. These contributions provide a broader
framework in which spectral conditions, linearization, moment
problems, and inverse mapping arguments are systematically combined.

The framework used in the present paper is based more specifically on
the local controllability analysis developed by Urbani
\cite[Section~5.4.1]{urbani2018} for the one-dimensional Schr\"odinger
equation with Dirichlet--Robin boundary conditions. Under the
quantitative coupling condition
\begin{equation}
\label{eq:quantitative-coupling}
\left|
\langle\mu\varphi_1,\varphi_k\rangle
\right|
\geq
\frac{C_\mu}{\lambda_k},
\qquad k\geq1,
\end{equation}
Urbani proves local exact controllability around the ground-state
trajectory. The argument is based on the differentiability of the
end-point map and on the construction of a continuous right inverse of
its differential through a trigonometric moment problem. This
continuous right inverse is the starting point of the numerical
construction developed below.

For completeness, we recall the controllability result that provides
the analytical basis of the present work.

\begin{theorem}\cite[Theorem~5.4.1]{urbani2018}
\label{thm:urbani-schrodinger}
Let $T>0$ and let $\mu\in H^2(0,1;\mathbb R)$ satisfy
\eqref{eq:quantitative-coupling} for some constant $C_\mu>0$.
Then there exists $\delta>0$ such that every $u_f\in
\mathcal S\cap H^2_{(0)}(0,1;\mathbb C)$
satisfying $\|u_f-\psi_1(T)\|_{H^2_{(0)}}<\delta$
is reachable from $\varphi_1$ at time $T$ by means of a control
$p\in L^2(0,T;\mathbb R)$, where
\[
\mathcal S
:=
\left\{
u\in L^2(0,1;\mathbb C):
\|u\|_{L^2}=1
\right\},
\quad\text{and }
\psi_1(t)=e^{-i\lambda_1t}\varphi_1.
\]
\end{theorem}

The result above is qualitative and infinite-dimensional. Its proof
provides the structural ingredients needed for control construction,
but does not by itself yield a convergent finite-dimensional numerical
algorithm. The main difficulty is therefore to approximate consistently
the controlled dynamics, the associated moment problem, and the
nonlinear end-point equation.

\subsection{Numerical challenge and main contribution} From the numerical point of view, the controllability argument described
above is intrinsically infinite-dimensional. The controlled
Schr\"odinger equation must first be approximated by a finite-dimensional
dynamical system, the infinite trigonometric moment problem must be
truncated, and the nonlinear end-point condition must ultimately be
solved by an iterative procedure. These approximations are not
independent: the control obtained from the truncated moment problem is
applied to an approximate state equation, whose solution in turn
determines the finite-dimensional approximation of the nonlinear
end-point map.

Spectral methods provide a natural approximation of Schr\"odinger
dynamics because they retain the eigenstructure of the underlying
operator; see, for instance,
\cite{trefethen2000spectral,lubich2008analysis}. Nevertheless, the
numerical issue considered here is not merely the approximation of the
Schr\"odinger evolution. The main question is whether the entire control construction, comprising the state approximation, moment truncation, and nonlinear iteration,
remains consistent with the infinite-dimensional controllability
mechanism and converges to a control of the original system.

A central ingredient in our construction is a modified Newton
iteration for the nonlinear end-point equation. In contrast with the
classical Newton method, where the derivative of the nonlinear map is
inverted at every iteration, the modified Newton method keeps fixed the
inverse, or a suitable right inverse, of the derivative computed at a
reference configuration. Newton-like procedures of this type have been
studied for nonlinear operator equations in Banach spaces; see, for
instance, \cite{pavaloiu2009,yamamoto1987}. This formulation is
particularly natural in the present control problem. Indeed, the local
controllability argument of Urbani \cite{urbani2018} provides a
continuous right inverse of the differential of the end-point map at
the reference pair corresponding to the ground-state trajectory and
the zero control. Rather than recomputing a new inverse along the
iteration, we keep this right inverse fixed and use it to correct the
nonlinear end-point error. This leads to a constructive iteration that
retains the moment structure of the continuous controllability
argument.

The purpose of this work is to establish the convergence of the
resulting numerical procedure. More precisely, our contribution
consists of three interconnected approximation steps:

\begin{itemize}

\item[$\bullet$]
First, we introduce a spectral Galerkin approximation of the
Dirichlet--Robin Schr\"odinger equation and prove convergence in
$C([0,T];L^2(0,1;\mathbb C))$. For initial data in
$H^2_{(0)}(0,1;\mathbb C)$, we obtain the estimate
\[
\sup_{t\in[0,T]}
\|u(t)-u^N(t)\|_{L^2(0,1)}
\leqslant
\frac{C}{\lambda_{N+1}}
\|u_0\|_{H^2_{(0)}},
\]
and hence the rigorous convergence rate
\[
\sup_{t\in[0,T]}
\|u(t)-u^N(t)\|_{L^2(0,1)}
=
O(N^{-2}).
\]

\item[$\bullet$]
Second, we introduce finite-dimensional real moment spaces
$\mathcal U_K$ generated by the first shifted spectral frequencies.
We prove that the solution of the truncated moment problem is precisely
the orthogonal projection of the continuous moment correction onto
$\mathcal U_K$. Consequently, the truncated corrections converge
strongly in $L^2(0,T;\mathbb R)$ as $K\to\infty$. This projection
structure also allows the continuous right inverse to be realized in
the moment space and provides the finite-dimensional corrections used
in the numerical iteration.

\item[$\bullet$]
Third, using this fixed right inverse, we analyze the modified Newton
iteration for the nonlinear end-point problem. We prove its local
convergence and show that the contraction mechanism persists under
moment truncation and for initial states sufficiently close to the
ground state. We then replace the exact end-point map by its spectral
Galerkin approximation and establish the convergence of the resulting
Galerkin--Newton procedure. In particular, for each fixed $K$,
\[
p_{N,K}^\ast(u_0)
\longrightarrow
p_K^\ast(u_0)
\qquad
\text{in }L^2(0,T;\mathbb R), \quad \text{as }N\to\infty, 
\]
while
\[
p_K^\ast(u_0)
\longrightarrow
p^\ast(u_0)
\qquad
\text{in }L^2(0,T;\mathbb R), \quad \text{as }K\to\infty.
\]
Thus the control of the continuous problem is
recovered through the corresponding successive limits.

\end{itemize}

Numerical experiments complement the analysis for the explicit
potential
\begin{equation}
\label{eq:mu-choice}
\mu(x)=x.
\end{equation}
For this choice, we verify directly the quantitative coupling condition required by the controllability theory. The computations illustrate the Galerkin--Newton procedure and show that a moderate real-valued control can accurately steer a perturbation of the ground state toward the prescribed ground-state trajectory.

\subsection{Outline} The paper is organized as follows. Section~\ref{sec:preliminaries} introduces the functional
setting, the spectral properties of the Dirichlet--Robin Laplacian, the
admissibility condition on the coupling potential, and the
controllability framework on which the numerical construction is based.
In particular, we develop the functional and spectral setting
underlying Theorem~\ref{thm:urbani-schrodinger} and derive the
fixed-target formulation used in the numerical procedure.
Section~\ref{sec:numerical-aproximation} develops the approximation theory. We first study the spectral
Galerkin scheme, then the truncation of the moment problem, and finally
the modified Newton iteration and its Galerkin approximation. The
convergence of the resulting numerical controls and states is established
there. Section~\ref{red:experimental-results} presents the numerical experiments. Section~\ref{sec:conclusions}
contains concluding comments and discusses possible extensions of the
method.

\section{Preliminaries}
\label{sec:preliminaries}
We now introduce the functional and spectral setting associated with
Theorem~\ref{thm:urbani-schrodinger}.
\subsection{Functional setting and well-posedness}
Let $X:=L^2(0,1;\mathbb C),$ endowed with its usual Hermitian inner product, and consider the Dirichlet--Robin Laplacian
\[
A:D(A)\subset X\longrightarrow X,
\qquad
A\varphi=-\varphi'',
\]
with domain
\[
D(A):=
\left\{
\varphi\in H^2(0,1;\mathbb C):
\varphi(0)=0,\;
\varphi'(1)+\varphi(1)=0
\right\}.
\]
The operator $A$ is self-adjoint, nonnegative, and has compact
resolvent. Consequently, there exists an orthonormal basis
$\{\varphi_k\}_{k\geq 1}$ of $X$ consisting of eigenfunctions of
$A$, associated with a sequence of eigenvalues
$\{\lambda_k\}_{k\geq 1}$.

We consider the bilinear Schr\"odinger equation
\begin{equation}
\label{schro}
\begin{cases}
i\partial_tu(t,x)
=
-\partial_x^2u(t,x)-p(t)\mu(x)u(t,x),
&
(t,x)\in(0,T)\times(0,1),
\\
u(t,0)=0,\qquad
\partial_xu(t,1)+u(t,1)=0,
&
t\in(0,T),
\\
u(0,x)=u_0(x),
\end{cases}
\end{equation}
where $u_0\in X$, $p\in L^2(0,T;\mathbb R)$ and $\mu\in H^2(0,1;\mathbb R)$. Following Urbani's thesis \cite{urbani2018}, for $s>0$ we define
\[
H^s_{(0)}(0,1;\mathbb C):=D(A^{s/2}),
\]
endowed with its natural graph norm. In particular,
\[
H^2_{(0)}(0,1;\mathbb C)
=
D(A)
=
\left\{
u\in H^2(0,1;\mathbb C):
u(0)=0,\;
u'(1)+u(1)=0
\right\}.
\]
The free evolution associated with the first eigenpair
$(\lambda_1,\varphi_1)$ is
\begin{equation}
\label{ground-state}
\psi_1(t,x)
=
e^{-i\lambda_1t}\varphi_1(x),
\end{equation}
which will be used as the reference trajectory in the
controllability analysis.

For later use, we also consider the nonhomogeneous problem
\begin{equation}
\label{eq:schro-forced}
\begin{cases}
i\partial_tu
=
-\partial_x^2u-p(t)\mu(x)u-f(t,x),
\\
u(t,0)=0,\qquad
u(t,1)+\partial_xu(t,1)=0,
\\
u(0,x)=u_0(x).
\end{cases}
\end{equation}
The well-posedness results associated with this system are given below. 
\begin{proposition}\label{prop:wellposedness}
Let $T>0$ and $\mu\in H^2(0,1;\mathbb R)$. Assume that $u_0\in H^2_{(0)}(0,1;\mathbb C)$, $p\in L^2(0,T;\mathbb R)$ and
\[
f\in
L^2\bigl(
0,T;(H^2\cap H^1_{(0)})(0,1;\mathbb C)
\bigr).
\]
Then problem \eqref{eq:schro-forced} admits a unique solution $u\in C([0,T];H^2_{(0)}(0,1;\mathbb C))$ satisfying
\[
u(t)
=
e^{-iAt}u_0
+
i\int_0^t
e^{-iA(t-s)}
\bigl(
p(s)\mu u(s)+f(s)
\bigr)\,ds .
\]
Moreover, for every $R>0$, there exists
$C=C(T,\mu,R)>0$ such that, whenever $\|p\|_{L^2(0,T)}\leq R$, one has
\begin{equation}
\label{eq:wellposedness-estimate}
\|u\|_{C([0,T];H^2_{(0)})}
\leq
C
\left(
\|u_0\|_{H^2_{(0)}}
+
\|f\|_{L^2(0,T;H^2\cap H^1_{(0)})}
\right).
\end{equation}
\end{proposition}

The preceding functional setting and well-posedness result follow \cite[Section~5.4.1]{urbani2018}.

\subsection{Spectral properties and admissible coupling potentials}
\label{subsec:spectral-coupling}

We now collect the spectral properties of the Dirichlet--Robin
Laplacian that will be used throughout the controllability analysis
and, later, in the construction of the spectral Galerkin
approximation. We also recall the nondegeneracy condition on the
bilinear coupling coefficients and explain how it can be verified
within the framework developed by Urbani in
\cite[Sections~5.3 and~5.4.1]{urbani2018}.

Observe that the operator $A$ defined in the previous subsection is self-adjoint and nonnegative. Indeed, for every $u\in D(A)$, integration by parts and the Robin boundary condition
give
\[
\langle Au,u\rangle_X
=
\int_0^1 |u'(x)|^2\,dx+|u(1)|^2
\geq0.
\]
Moreover, $D(A)$, endowed with the graph norm, is continuously
embedded in $H^2(0,1;\mathbb C)$. Since
\[
H^2(0,1;\mathbb C)
\hookrightarrow
L^2(0,1;\mathbb C)
\]
is compact, the embedding $D(A)\hookrightarrow X$ is compact.
Consequently, $A$ has a compact resolvent.

The corresponding eigenvalue problem is
\begin{equation}
\label{eig_DR}
\begin{cases}
-\varphi''=\lambda\varphi,\\
\varphi(0)=0,
\qquad
\varphi'(1)+\varphi(1)=0.
\end{cases}
\end{equation}
Since $\lambda=0$ is not an eigenvalue, we write $\lambda=r^2$ with
$r>0$. The condition $\varphi(0)=0$ yields
\[
\varphi(x)=C\sin(rx),
\]
and the Robin condition at $x=1$ becomes
\begin{equation}
\label{eq:DR-root}
r\cos r+\sin r=0.
\end{equation}
For every $k\geq1$, equation \eqref{eq:DR-root} has a unique root
\[
r_k\in
\left(
\left(k-\frac12\right)\pi,k\pi
\right).
\]
Hence the eigenvalues are $\lambda_k=r_k^2$, for $k\geq1$,
and the associated normalized eigenfunctions are
\[
\varphi_k(x)
=
\eta_k\sin(r_kx),
\qquad\text{and}\qquad
\eta_k
=
\frac{\sqrt{2}\,r_k}
{\sqrt{r_k^2+\sin^2(r_k)}}.
\]
The family $\{\varphi_k\}_{k\geq1}$ is an orthonormal basis of
$X$. The localization of $r_k$ immediately gives
\[
\left(k-\frac12\right)^2\pi^2
<
\lambda_k
<
k^2\pi^2,
\qquad k\geq1 \implies\lambda_k\asymp k^2,
\qquad\text{as }k\to\infty.
\]
In particular, $\lambda_k\to+\infty$ and the eigenvalues are simple.

Following \cite[Section~5.4.1]{urbani2018}, for $s>0$ we also
introduce the weighted sequence space
\[
h^s(\mathbb N^*,\mathbb C)
:=
\left\{
a=(a_k)_{k\geq1}:
\sum_{k=1}^{\infty}
\left|
\lambda_k^{s/2}a_k
\right|^2
<+\infty
\right\},
\]
endowed with the norm
\[
\|a\|_{h^s}
:=
\left(
\sum_{k=1}^{\infty}
\left|
\lambda_k^{s/2}a_k
\right|^2
\right)^{1/2}.
\]
Accordingly, if
\[
u=\sum_{k=1}^{\infty}u_k\varphi_k,
\qquad
u_k:=\langle u,\varphi_k\rangle_X,
\]
then
\[
u\in H^s_{(0)}(0,1;\mathbb C)
\quad\Longleftrightarrow\quad
(u_k)_{k\geq1}\in h^s(\mathbb N^*,\mathbb C),
\]
with
\[
\|u\|_{H^s_{(0)}}^2
=
\sum_{k=1}^{\infty}
\lambda_k^s
\left|
\langle u,\varphi_k\rangle_X
\right|^2.
\]

We next introduce the multiplication operator associated with the
bilinear potential,
\[
B:X\longrightarrow X,
\qquad
Bu=\mu u.
\]
Since $\mu\in H^2(0,1;\mathbb R)
\hookrightarrow L^\infty(0,1)$,
the operator $B$ is bounded on $X$. Moreover, because $\mu$ is
real-valued, $B$ is self-adjoint.

With respect to the eigenbasis $\{\varphi_k\}_{k\geq1}$, we define
the coupling coefficients
\[
b_{kj}
:=
\langle B\varphi_j,\varphi_k\rangle_X
=
\int_0^1
\mu(x)\varphi_j(x)\varphi_k(x)\,dx,
\qquad j,k\geq1.
\]
Since $\mu$ and the eigenfunctions are real-valued, $b_{kj}=b_{jk}\in\mathbb R$. Of particular importance are the coefficients coupling the ground
state $\varphi_1$ with the remaining spectral modes:
\[
b_k
:=
\langle\mu\varphi_1,\varphi_k\rangle_X
=
\int_0^1
\mu(x)\varphi_1(x)\varphi_k(x)\,dx,
\qquad k\geq1.
\]

For the Dirichlet--Robin problem, this estimate is closely related
to the boundary behavior of the potential. More precisely,
\cite[Lemma~5.4.7]{urbani2018} shows that, for every
$\mu\in H^2(0,1)$,
\begin{equation}
\label{eq:urbani-integration-by-parts}
\lambda_k
\langle\mu\varphi_1,\varphi_k\rangle_X
=
\mu'(1)\varphi_1(1)\varphi_k(1)
-
\left\langle
(\mu\varphi_1)'',
\varphi_k
\right\rangle_X,
\qquad k\geq1.
\end{equation}
The second term on the right-hand side of \eqref{eq:urbani-integration-by-parts} tends to zero as
$k\to\infty$, while \cite[Lemma~5.4.8]{urbani2018} provides the
corresponding asymptotic information on the boundary values
$\varphi_k(1)$. Consequently, if $\mu'(1)\neq0$, then there exist $k_0\geq1$ and $c_\infty>0$ such that
\[
\lambda_k
\left|
\langle\mu\varphi_1,\varphi_k\rangle_X
\right|
\geq c_\infty,
\qquad k\geq k_0.
\]
Therefore, if in addition
\begin{equation}
\label{eq:nonzero-all-modes}
\langle\mu\varphi_1,\varphi_k\rangle_X
\neq0,
\qquad k\geq1,
\end{equation}
then the finitely many coefficients corresponding to
$1\leq k<k_0$ can be incorporated into the constant. Namely, setting
\[
C_\mu
:=
\min
\left\{
c_\infty,\,
\min_{1\leq k<k_0}
\lambda_k
\left|
\langle\mu\varphi_1,\varphi_k\rangle_X
\right|
\right\},
\]
we obtain $C_\mu>0$, and hence
\eqref{eq:quantitative-coupling} holds for every $k\geq1$.

The nonvanishing property \eqref{eq:nonzero-all-modes} is the
delicate part of the construction. In \cite[Theorem~5.3.18]{urbani2018} the author provides a constructive procedure for producing polynomial potentials satisfying this condition for the Dirichlet--Robin spectral problem. Combined with Lemmas~5.4.7--5.4.8, this yields admissible potentials for the local controllability result.

In the numerical analysis developed below, however, we shall work
with the explicit potential \eqref{eq:mu-choice}. For this choice, $\mu'(1)=1$, and the nonvanishing of all the
coupling coefficients, together with the quantitative estimate
\eqref{eq:quantitative-coupling}, will be established directly.
This direct verification will also provide useful information on the
asymptotic behavior of the modal coupling coefficients employed in
the numerical scheme.

\subsection{An explicit admissible potential}

For the numerical implementation, we choose the simple real-valued
potential \eqref{eq:mu-choice}. Clearly, $\mu\in H^2(0,1;\mathbb R)$ and $\mu'(1)=1\neq0$.
Although the general admissibility criterion follows from Urbani's framework, we verify directly that this particular choice satisfies the required quantitative coupling condition \eqref{eq:quantitative-coupling}.
\begin{proposition}
\label{prop:mu-x}
Let $\mu(x)=x$. Then there exists a constant $C_\mu>0$ such that \eqref{eq:quantitative-coupling} is satisfied. In particular, $\mu(x)=x$ is an admissible potential for the
controllability result of Theorem~\ref{thm:urbani-schrodinger}.
\end{proposition}
\begin{proof}
From the eigenvalue problem \eqref{eig_DR}, the boundary relation gives
\[
\cos r_k=-\frac{\sin r_k}{r_k},
\]
and hence
\begin{equation}
\label{eq:sin-rk}
\sin r_k
=
(-1)^{k+1}
\frac{r_k}{\sqrt{1+r_k^2}}.
\end{equation}
Thus, we obtain for $k=1$,
\[
\left\langle x\varphi_1,\varphi_1\right\rangle_X
=
\int_0^1 x|\varphi_1(x)|^2\,dx>0,
\]
and for $k\geq2$, a direct integration gives
\begin{equation}
\label{eq:explicit-coupling-x}
\left\langle x\varphi_1,\varphi_k\right\rangle_X
=
\eta_1\eta_k
\frac{
\sin r_1\sin r_k
\bigl(r_1^2+r_k^2+2\bigr)
-2r_1r_k
}{
\bigl(r_k^2-r_1^2\bigr)^2
}.
\end{equation}

We first show that these coefficients never vanish. Since
$\sin r_1>0$, if $k$ is even then $\sin r_k<0$, and therefore the
numerator in \eqref{eq:explicit-coupling-x} is strictly negative.
If $k\geq3$ is odd, then $\sin r_k>0$. Using
\eqref{eq:sin-rk}, the numerator in
\eqref{eq:explicit-coupling-x} can be written as
\[
r_1r_k
\left[
\frac{r_1^2+r_k^2+2}
{\sqrt{(1+r_1^2)(1+r_k^2)}}
-2
\right].
\]
Moreover,
\[
\bigl(r_1^2+r_k^2+2\bigr)^2
-
4(1+r_1^2)(1+r_k^2)
=
\bigl(r_k^2-r_1^2\bigr)^2>0,
\]
so the quantity in brackets is strictly positive. Consequently,
\begin{equation}
\label{eq:mu-x-nonzero}
\left\langle x\varphi_1,\varphi_k\right\rangle_X
\neq0,
\qquad k\geq1.
\end{equation}

It remains to establish the quantitative lower bound. Since
$r_k\to+\infty$,
\[
\eta_k\longrightarrow\sqrt{2},
\qquad
|\sin r_k|\longrightarrow1.
\]
Therefore, from \eqref{eq:explicit-coupling-x},
\[
\lambda_k
\left|
\left\langle x\varphi_1,\varphi_k\right\rangle_X
\right|
\longrightarrow
\sqrt{2}\,\eta_1|\sin r_1|
>0.
\]
Hence there exist $k_0\geq1$ and $c_\infty>0$ such that
\[
\lambda_k
\left|
\left\langle x\varphi_1,\varphi_k\right\rangle_X
\right|
\geq c_\infty,
\qquad k\geq k_0.
\]
Combining this estimate with the nonvanishing of the finitely many
coefficients in \eqref{eq:mu-x-nonzero}, we may set
\[
C_\mu
:=
\min
\left\{
c_\infty,\,
\min_{1\leq k<k_0}
\lambda_k
\left|
\left\langle x\varphi_1,\varphi_k\right\rangle_X
\right|
\right\}
>0.
\]
Then
\[
\left|
\left\langle x\varphi_1,\varphi_k\right\rangle_X
\right|
\geq
\frac{C_\mu}{\lambda_k},
\qquad \forall k\geq1,
\]
which proves the claim.
\end{proof}

Thus, the explicit potential \eqref{eq:mu-choice} satisfies the
infinite-dimensional nondegeneracy condition required by the
controllability theory and will be used throughout the numerical
experiments.


\subsection{The end-point map, linearization, and the moment problem}

We now recall the linearized control mechanism underlying the local
controllability result of Theorem~\ref{thm:urbani-schrodinger},
following \cite[Section~5.4.1]{urbani2018}. The construction is
based on the end-point map associated with the bilinear
Schr\"odinger dynamics and on the solution of a trigonometric moment
problem. This formulation will also provide the continuous control
equations that will later be truncated in the numerical scheme.

Let $\psi_1(t)$, given by \eqref{ground-state}, be the ground-state trajectory, and denote by
\[
\mathcal S
:=
\left\{
u\in L^2(0,1;\mathbb C):
\|u\|_{L^2}=1
\right\}
\]
the unit sphere of $L^2(0,1;\mathbb C)$. For a fixed time $T>0$,
the tangent space to $\mathcal S$ at $\psi_1(T)$ is
\begin{equation}
\label{eq:tangent-space}
T_{\psi_1(T)}\mathcal S
:=
\left\{
\xi\in L^2(0,1;\mathbb C):
\operatorname{Re}
\langle \xi,\psi_1(T)\rangle_X=0
\right\}.
\end{equation}
Since $\mathcal S$ is a real submanifold of the complex Hilbert
space $L^2(0,1;\mathbb C)$, the tangent space
$T_{\psi_1(T)}\mathcal S$ is naturally regarded as a real vector
space. As $\|\psi_1(T)\|_{L^2}=1$, the orthogonal projection onto
$T_{\psi_1(T)}\mathcal S$, with respect to the underlying real
Hilbert structure, is given by
\[
P_{T_{\psi_1(T)}\mathcal S}\xi
=
\xi
-
\operatorname{Re}
\langle \xi,\psi_1(T)\rangle_X
\,\psi_1(T).
\]

For $p\in L^2(0,T;\mathbb R)$, let $u(\cdot;p)$ denote the solution
of \eqref{schro} with fixed initial condition $u(0)=\varphi_1$. 
Following Urbani's work, we define the end-point map
\begin{equation}
\label{eq:endpoint-map}
\Theta_T:
L^2(0,T;\mathbb R)
\longrightarrow
T_{\psi_1(T)}\mathcal S
\cap
H^2_{(0)}(0,1;\mathbb C)
\end{equation}
by
\begin{equation}
\label{eq:endpoint-map-definition}
\Theta_T(p)
:=
P_{T_{\psi_1(T)}\mathcal S}u(T;p).
\end{equation}
By \cite[Proposition~5.4.5]{urbani2018}, the map $\Theta_T$ is of
class $C^1$. More precisely, for $p,q\in L^2(0,T;\mathbb R)$,
\begin{equation}
\label{eq:endpoint-differential}
d\Theta_T(p)\cdot q
=
P_{T_{\psi_1(T)}\mathcal S}U(T),
\end{equation}
where $U$ is the unique solution of the linearized system
\[
\begin{cases}
i\partial_tU
=
AU-p(t)\mu U-q(t)\mu u,
\\
U(t,0)=0,\qquad
U(t,1)+\partial_xU(t,1)=0,
\\
U(0,\cdot)=0.
\end{cases}
\]

At the reference control $p=0$, the corresponding trajectory is
$u(t)=\psi_1(t)$, and hence the linearized equation becomes
\[
\begin{cases}
i\partial_tU
=
AU-q(t)\mu\psi_1(t),
\\
U(t,0)=0,\qquad
U(t,1)+\partial_xU(t,1)=0,
\\
U(0,\cdot)=0.
\end{cases}
\]
The linearized state is tangent to the unit sphere along the
reference trajectory. 
By Duhamel's formula,
\[
U(T)
=
i\int_0^T
e^{-iA(T-s)}
q(s)\mu\psi_1(s)\,ds.
\]
Using that $\psi_1(s)=e^{-i\lambda_1s}\varphi_1$ and the spectral representation
\[
e^{-iAt}\varphi_k
=
e^{-i\lambda_kt}\varphi_k,
\]
we obtain, for every $k\geq1$, that
\begin{equation}
\label{eq:linearized-modal-coefficients}
\langle U(T),\varphi_k\rangle_X
=
i e^{-i\lambda_kT}
\langle\mu\varphi_1,\varphi_k\rangle_X
\int_0^T
q(s)e^{i(\lambda_k-\lambda_1)s}\,ds.
\end{equation}

We introduce the shifted frequencies $\omega_k:=\lambda_k-\lambda_1$, for  $k\geq1$. Notice that
\[
\omega_1=0,
\qquad
0<\omega_2<\omega_3<\cdots.
\]
Let $y\in
T_{\psi_1(T)}\mathcal S
\cap
H^2_{(0)}(0,1;\mathbb C)$.
The equation
\[
d\Theta_T(0)\cdot q=y
\]
is equivalent, by \eqref{eq:linearized-modal-coefficients}, to the
infinite family of moment conditions
\begin{equation}
\label{eq:moment}
\int_0^T
q(s)e^{i\omega_ks}\,ds
=
m_k(y),
\qquad k\geq1,
\end{equation}
where
\begin{equation}
\label{eq:moment-data}
m_k(y)
:=
-i\,
\frac{
e^{i\lambda_kT}
\langle y,\varphi_k\rangle_X
}{
\langle\mu\varphi_1,\varphi_k\rangle_X
}.
\end{equation}

For $k=1$, since $\omega_1=0$, the left-hand side of
\eqref{eq:moment} is real. This is compatible with the right-hand
side. Indeed, the tangency condition gives
\[
0
=
\operatorname{Re}
\langle y,\psi_1(T)\rangle_X
=
\operatorname{Re}
\left(
e^{i\lambda_1T}
\langle y,\varphi_1\rangle_X
\right).
\]
Thus $e^{i\lambda_1T}
\langle y,\varphi_1\rangle_X
\in i\mathbb R$, and because $\langle\mu\varphi_1,\varphi_1\rangle_X\in\mathbb R$, we conclude that $m_1(y)\in\mathbb R$. 

For $k\geq2$, since $q$ is real-valued,
\eqref{eq:moment} is equivalently written as the pair of real moment
conditions
\[
\int_0^Tq(s)\cos(\omega_ks)\,ds
=
\operatorname{Re}m_k(y),
\qquad\text{and}\qquad
\int_0^Tq(s)\sin(\omega_ks)\,ds
=
\operatorname{Im}m_k(y).
\]
Thus the relevant real control space is generated by
\[
\{1,\cos(\omega_kt),\sin(\omega_kt)\}, \quad k\geq2.
\]

The quantitative coupling condition \eqref{eq:quantitative-coupling} guarantees that the moment data \eqref{eq:moment-data} are well-defined. Moreover, if
$y\in H^2_{(0)}(0,1;\mathbb C)$, then
\[
\sum_{k\geq1}
\lambda_k^2
|\langle y,\varphi_k\rangle_X|^2
<\infty,
\]
and therefore \eqref{eq:quantitative-coupling} implies
\[
\sum_{k\geq1}|m_k(y)|^2
\leq
\frac{1}{C_\mu^2}
\sum_{k\geq1}
\lambda_k^2
|\langle y,\varphi_k\rangle_X|^2
<\infty.
\]
Hence the prescribed moment sequence belongs to $\ell^2$.

The remaining ingredient is the spectral gap property of the
frequencies $\{\omega_k\}_{k\geq1}$. Since
$\lambda_k=r_k^2$ with
\[
r_k\in
\left(
\left(k-\frac12\right)\pi,k\pi
\right),
\]
the gaps $\omega_{k+1}-\omega_k=\lambda_{k+1}-\lambda_k$ grow
linearly with $k$. In particular, the associated trigonometric
family is minimal in $L^2(0,T)$ for every $T>0$, and the classical
moment problem can be solved for square-summable data.

Precisely, under assumption
\eqref{eq:quantitative-coupling}, \cite[Proposition~5.4.6]{urbani2018} states that
\begin{equation*}
d\Theta_T(0):
L^2(0,T;\mathbb R)
\longrightarrow
T_{\psi_1(T)}\mathcal S
\cap
H^2_{(0)}(0,1;\mathbb C)
\end{equation*}
admits a continuous right inverse
\[
\mathcal R_T:
T_{\psi_1(T)}\mathcal S
\cap
H^2_{(0)}(0,1;\mathbb C)
\longrightarrow
L^2(0,T;\mathbb R),
\]
satisfying $d\Theta_T(0)\,\mathcal R_T y=y$.

This right inverse is the continuous linear control solver underlying
the local controllability argument. In the numerical scheme, the
infinite moment system \eqref{eq:moment} will be replaced by a
finite-dimensional trigonometric moment problem obtained by retaining
only the first spectral frequencies.

\subsection{Fixed-target formulation and modal dynamics}

We now turn to the formulation that will be used in the numerical
approximation. While Theorem~\ref{thm:urbani-schrodinger} concerns
the local reachability of terminal states near the ground-state
trajectory from the fixed initial state $\varphi_1$, the numerical
problem considered below is formulated in the complementary
fixed-target setting.

Precisely, given an initial datum $u_0$ sufficiently close to
$\varphi_1$, we seek a real-valued control $p\in L^2(0,T;\mathbb R)$
such that the corresponding solution of \eqref{schro} satisfies
\begin{equation}
\label{eq:fixed-target}
u(T)=\psi_1(T)
=
e^{-i\lambda_1T}\varphi_1.
\end{equation}
This formulation will be justified below from the local
controllability framework and will serve as the end-point condition
for the numerical algorithm.

Let
\[
u(t)
=
\sum_{k=1}^{\infty}u_k(t)\varphi_k,
\qquad\text{with}\quad
u_k(t):=
\langle u(t),\varphi_k\rangle_X.
\]
Projecting \eqref{schro} onto the eigenfunction $\varphi_k$ gives
\begin{equation}
\label{eq:infinite-modal-system}
i u'_k(t)
=
\lambda_k u_k(t)
-
p(t)
\sum_{j=1}^{\infty}
b_{kj}u_j(t),
\qquad k\geq1,
\end{equation}
where the coupling coefficients
\[
b_{kj}
=
\langle\mu\varphi_j,\varphi_k\rangle_X
\]
were introduced in
Section~\ref{subsec:spectral-coupling}. In the absence of control, $p\equiv0$, the modal equations decouple
and
\[
u_k(t)
=
u_k(0)e^{-i\lambda_kt}.
\]
In particular, the solution issued from the ground state
$\varphi_1$ is precisely $\psi_1(t)=e^{-i\lambda_1t}\varphi_1$.

To measure the discrepancy from this reference trajectory, we define $v(t):=u(t)-\psi_1(t)$. Its modal coefficients are
$v_k(t):=\langle v(t),\varphi_k\rangle_X$,
and hence
\[
v_k(t)
=
\begin{cases}
u_1(t)-e^{-i\lambda_1t},
& k=1,\\[1mm]
u_k(t),
& k\geq2.
\end{cases}
\]
By Parseval's identity,
\[
\|u(t)-\psi_1(t)\|_{L^2}^2
=
|v_1(t)|^2
+
\sum_{k=2}^{\infty}|v_k(t)|^2.
\]
Consequently, the fixed-target condition
\eqref{eq:fixed-target} is equivalent to $v_k(T)=0$, for all  $k\geq1$.

The local controllability result recalled above is naturally formulated
in terms of the reachability of terminal states in a neighborhood of
the reference trajectory $\psi_1(T)$, starting from the fixed initial
condition $\varphi_1$. However, the numerical procedure considered in
this work is based on the equivalent fixed-target formulation: given an
initial state close to $\varphi_1$, we seek a control that steers the
solution exactly to the reference trajectory at the final time.

This equivalence follows from the reversibility of the Schr\"odinger
dynamics. Indeed, since the equation is invariant under time reversal
combined with complex conjugation, local controllability around the
reference trajectory can be reformulated as local controllability to
the fixed terminal state $\psi_1(T)$. We record this consequence in the
following corollary.
\begin{corollary}[Equivalent fixed-target formulation]
\label{cor:fixed-target}
Let $T>0$ and let $\mu\in H^2(0,1;\mathbb R)$ satisfy the quantitative
coupling condition \eqref{eq:quantitative-coupling}. Then there exists $\delta>0$ such that, for every
$ u_0\in
\mathcal S\cap H^2_{(0)}(0,1;\mathbb C)$
satisfying $\|u_0-\varphi_1\|_{H^2_{(0)}}<\delta$,
there exists a control $p\in L^2(0,T;\mathbb R)$ such that the corresponding solution of \eqref{schro} satisfies
\[
u(T)=\psi_1(T)
=
e^{-i\lambda_1T}\varphi_1.
\]
\end{corollary}

\begin{proof}
Let $u_0\in\mathcal S\cap H^2_{(0)}(0,1;\mathbb C)$ be sufficiently
close to $\varphi_1$, and set
\[
u_f:=e^{-i\lambda_1T}\overline{u_0}.
\]
Since $\varphi_1$ is real-valued and complex conjugation is an
isometry of $H^2_{(0)}(0,1;\mathbb C)$,
\[
\|u_f-\psi_1(T)\|_{H^2_{(0)}}
=
\|u_0-\varphi_1\|_{H^2_{(0)}}.
\]
Hence, by Theorem~\ref{thm:urbani-schrodinger}, there exists
$q\in L^2(0,T;\mathbb R)$ such that the corresponding solution $z$
with initial condition $z(0)=\varphi_1$ satisfies $z(T)=u_f$.

Define
\[
u(t)
:=
e^{-i\lambda_1T}\overline{z(T-t)},
\qquad\text{and}\qquad
p(t):=q(T-t).
\]
Since the operator $A$ has real coefficients and $\mu$ is real-valued,
the function $u$ satisfies
\[
i\partial_tu
=
Au-p(t)\mu u
\]
with the same Dirichlet--Robin boundary conditions. Moreover,
\[
u(0)
=
e^{-i\lambda_1T}\overline{z(T)}
=
u_0,
\qquad \text{and}\qquad
u(T)
=
e^{-i\lambda_1T}\overline{z(0)}
=
e^{-i\lambda_1T}\varphi_1
=
\psi_1(T),
\]
showing the result.
\end{proof}

\begin{remark}We presented Corollary~\ref{cor:fixed-target} to justify the fixed-target formulation adopted in the numerical scheme. Therefore, the numerical problem consists of finding a control that satisfies $u(T)=\psi_1(T)$, for initial states belonging to a sufficiently small neighborhood of $\varphi_1$ in the unit sphere of $H^2_{(0)}(0,1;\mathbb C)$.
\end{remark}

The infinite-dimensional modal system \eqref{eq:infinite-modal-system} is the starting point for the spectral Galerkin approximation developed in the next subsection.

\section{Numerical approximation}
\label{sec:numerical-aproximation}

This section aims to develop a constructive numerical approximation of the local controllability mechanism described in the previous sections. The main objective is to approximate the control
provided by the inverse of the linearized end-point map through a finite-dimensional approximation procedure and to analyse the convergence of the resulting scheme.

The analytical controllability framework is based on the infinite
dimensional Schr\"odinger dynamics and on the solvability of the
associated moment problem. In contrast, the numerical approach requires
a finite-dimensional approximation of both the state evolution and the
control construction. The main difficulty is therefore to preserve, at
the discrete level, the spectral structure underlying the continuous
controllability argument.

More precisely, we consider the fixed-target formulation established in
Corollary~\ref{cor:fixed-target}. Given a time $T>0$, a real-valued
potential $\mu\in H^2(0,1;\mathbb R)$ satisfying \eqref{eq:quantitative-coupling}
and an initial condition $u_0\in H^2_{(0)}(0,1;\mathbb C)$ sufficiently close to $\varphi_1$, we seek a real-valued control
$p\in L^2(0,T)$ such that the solution of
\[
\begin{cases}
i\partial_tu
=
-\partial_x^2u-p(t)\mu(x)u,
&
(t,x)\in(0,T)\times(0,1),
\\
u(t,0)=0,\qquad
u(t,1)+\partial_xu(t,1)=0,
&
t\in(0,T),
\\
u(0,\cdot)=u_0,
\end{cases}
\]
satisfies $u(T)=\psi_1(T)=e^{-i\lambda_1T}\varphi_1$.

The proposed approximation is based on the spectral decomposition of
the Dirichlet--Robin Laplacian. The eigenfunctions
$\{\varphi_k\}_{k\ge1}$ provide a natural Galerkin basis, while the
frequency differences $\omega_k=\lambda_k-\lambda_1$
define the trigonometric spaces involved in the finite-dimensional
approximation of the moment problem. Thus, the discrete control
construction retains the two fundamental ingredients of the continuous
argument: the spectral structure of the generator and the coupling
between the ground state and the higher modes.

The numerical scheme and its convergence analysis are organized around
four main components. The first three constitute the convergence analysis, and the fourth pertains to the numerical implementation, namely: 
\begin{enumerate}
\item a spectral Galerkin approximation of the Schr\"odinger dynamics,
together with quantitative convergence estimates for the truncated
state;

\item a finite-dimensional approximation of the trigonometric moment
problem, including the construction of the moment space $\mathcal U$,
the projection of the continuous moment correction onto
$\mathcal U_K$, and the convergence of the truncated corrections;

\item a modified Newton procedure for the nonlinear end-point problem,
based on a right inverse with values in $\mathcal U$, together with
local convergence of the continuous and truncated iterations and their
stability with respect to small perturbations of the initial state;

\item a numerical implementation of the resulting finite-dimensional
control procedure using quadrature and time discretization.
\end{enumerate}

The analysis is organized as follows. We first introduce the finite
dimensional spectral approximation and prove its convergence. We then
study the truncated moment problem and the approximation of the
linearized control operator. Finally, we combine these ingredients in a
modified Newton scheme for the nonlinear end-point map and discuss the
additional implementation errors arising from quadrature and time
integration.

\subsection{Convergence of the Galerkin approximation}
Throughout this section, let us consider the Dirichlet--Robin
Laplacian introduced in Section~\ref{sec:preliminaries}. Remember that the eigenvalues and eigenfunctions (see subsection \ref{subsec:spectral-coupling}) are given by
\[ 
\lambda_k=r_k^2,
\qquad
\varphi_k(x)=\eta_k\sin(r_kx),
\qquad
\eta_k=\frac{\sqrt{2}r_k}{\sqrt{r_k^2+\sin^2(r_k)}},
\]
where $r_k$ is the unique solution of $r\cos r+\sin r=0$ in
$\bigl((k-\tfrac12)\pi,k\pi\bigr)$. In particular,
\begin{equation}\label{eq:lam-monotone}
\Bigl(k-\tfrac12\Bigr)^2\pi^2<\lambda_k<k^2\pi^2,
\qquad
\lambda_1<\lambda_2<\cdots\longrightarrow+\infty .
\end{equation}
The family $\{\varphi_k\}_{k\in\mathbb{N}^\ast}$ is an orthonormal basis of
$X$. 

Let $T>0$, $\mu\in H^2(0,1;\mathbb{R})$, $p\in L^2(0,T;\mathbb{R})$ and
$u_0\in H^2_{(0)}(0,1;\mathbb{C})$, and let $u$ be the mild solution of
\begin{equation}\label{eq:schrod}
\left\{
\begin{aligned}
&i\partial_t u=-\partial_x^2u-p(t)\mu(x)u,
&&(t,x)\in(0,T)\times(0,1),\\
&u(t,0)=0,\quad u(t,1)+\partial_xu(t,1)=0,\\
&u(0,\cdot)=u_0,
\end{aligned}
\right.
\end{equation}
given by Proposition~\ref{prop:wellposedness}, that is,
\begin{equation}\label{eq:mild}
u(t)=e^{-iAt}u_0+i\int_0^t e^{-iA(t-s)}p(s)\mu u(s)\,ds,
\qquad
u\in C^0\bigl([0,T];H^2_{(0)}\bigr),
\end{equation}
together with the a priori bound \eqref{eq:wellposedness-estimate}
(with $f\equiv0$):
\begin{equation}\label{eq:apriori}
\|u\|_{C^0([0,T];H^2_{(0)})}
\leq
C_0(T)\,
\|u_0\|_{H^2_{(0)}}.
\end{equation}
Since $H^2(0,1)\hookrightarrow C^1([0,1])$, we have $\|\mu\|_{L^\infty}<\infty$.

For $N\in\mathbb{N}^\ast$, set $V_N:=\operatorname{span}\{\varphi_1,\dots,\varphi_N\}$, and let $P_N:X\to V_N$
be the orthogonal projection. We also define $Q_N:=I-P_N$.
The \emph{Galerkin approximation} of \eqref{eq:schrod} is the function
\[
u^N(t)=\sum_{k=1}^{N}c_k(t)\varphi_k
\]
whose coefficient vector
$c=(c_1,\dots,c_N)^\top$ solves
\begin{equation}\label{eq:galerkin}
\begin{cases}
i c'_k(t)=\lambda_kc_k(t)-p(t)\sum_{j=1}^{N}M_{kj}c_j(t),
\\
c_k(0)=\langle u_0,\varphi_k\rangle,
\end{cases}
\end{equation}
where
\[
M_{kj}:=\int_0^1\mu(x)\varphi_j(x)\varphi_k(x)\,dx .
\]
Equivalently, in operator form,
\begin{equation}\label{eq:galerkin-op}
\begin{cases}
i\partial_tu^N=Au^N-p(t)B_Nu^N,\\
u^N(0)=P_Nu_0,
\end{cases}
\qquad
B_Nv:=P_N(\mu v),\quad v\in V_N .
\end{equation}
System \eqref{eq:galerkin} is exactly the system solved by the numerical
scheme.

We shall use repeatedly the following elementary fact about
finite-dimensional Duhamel formulas.

\begin{lemma}[Mild in $V_N$]
\label{lem:mild-ac}
Let $f\in L^1(0,T;V_N)$, $v_0\in V_N$ and
\[
v(t):=e^{-iAt}v_0+\int_0^t e^{-iA(t-s)}f(s)\,ds .
\]
Then $v\in C([0,T];V_N)$ is absolutely continuous and satisfies $v'(t)=-iAv(t)+f(t)$, 
for a.e.\ $t\in(0,T)$.
\end{lemma}

\begin{proof}
Since $A$ restricted to $V_N$ is a bounded self-adjoint operator (it is
diagonal in the basis $\{\varphi_1,\dots,\varphi_N\}$), the map
$t\mapsto e^{iAt}|_{V_N}$ is continuously differentiable on $[0,T]$
with values in $\mathcal{L}(V_N)$, and
\[
\frac{d}{dt}e^{iAt}=iAe^{iAt}.
\]
Let
\[
w(t):=e^{iAt}v(t)
=v_0+\int_0^t e^{iAs}f(s)\,ds .
\]
The integrand belongs to $L^1(0,T;V_N)$, hence $w$ is absolutely
continuous and $w'(t)=e^{iAt}f(t)$ for a.e.\ $t$. Therefore,
$v(t)=e^{-iAt}w(t)$
is the product of a continuously differentiable function and an
absolutely continuous function. Hence, $v$ is absolutely continuous, and
the Leibniz rule yields $v'=-iAv+f$, a.e. on $(0,T)$.
\end{proof}

We next record a simple estimate for the high-frequency component
discarded by the Galerkin projection. It will be used repeatedly in the
comparison between the exact solution and its finite-dimensional
approximation.
\begin{lemma}[Spectral tail estimate]\label{lem:tail}
For every $v\in H^2_{(0)}(0,1;\mathbb{C})$ and every
$N\in\mathbb{N}^*$,
\[
\|Q_Nv\|_{L^2(0,1;\mathbb C)}
\leq
\frac{1}{\lambda_{N+1}}\,\|v\|_{H^2_{(0)}} .
\]
\end{lemma}

\begin{proof}
By Parseval's identity and the monotonicity of the eigenvalues in
\eqref{eq:lam-monotone},
\[
\begin{aligned}
\|Q_Nv\|_{L^2(0,1;\mathbb C)}^2
=
\sum_{k>N}\bigl|\langle v,\varphi_k\rangle\bigr|^2
=
\sum_{k>N}\frac{1}{\lambda_k^2}
\bigl|\lambda_k\langle v,\varphi_k\rangle\bigr|^2
\leq
\frac{1}{\lambda_{N+1}^2}
\sum_{k>N}
\bigl|\lambda_k\langle v,\varphi_k\rangle\bigr|^2
\leq
\frac{1}{\lambda_{N+1}^2}
\|v\|_{H^2_{(0)}}^2.
\end{aligned}
\]
Taking square roots yields the desired estimate.
\end{proof}

The preceding lemma provides a quantitative estimate for the
high-frequency tail associated with the spectral truncation. We next
collect the basic properties of the finite-dimensional Galerkin system
that will be used in the convergence analysis.

\begin{lemma}[The Galerkin system]\label{lem:galerkin-wp}
Let $N\in\mathbb{N}^*$, $p\in L^2(0,T;\mathbb{R})$, and
$\mu\in H^2(0,1;\mathbb{R})$. Then:
\begin{enumerate}
\item[(i)] the operator $B_N:V_N\to V_N$ defined in
\eqref{eq:galerkin-op} is self-adjoint and satisfies
\[
\|B_N\|_{\mathcal{L}(V_N)}
\leq
\|\mu\|_{L^\infty};
\]
\item[(ii)] system \eqref{eq:galerkin} admits a unique absolutely
continuous solution on $[0,T]$, which satisfies the equation a.e.\ on
$(0,T)$;
\item[(iii)] the Galerkin evolution preserves the $L^2$ norm, namely,
\[
\|u^N(t)\|_{L^2(0,1;\mathbb C)}
=
\|P_Nu_0\|_{L^2(0,1;\mathbb C)},
\qquad t\in[0,T].
\]
\end{enumerate}
\end{lemma}

\begin{proof}
(i) Let $v,w\in V_N$. Since $\mu$ is real-valued and $P_N$ is the
orthogonal projection onto $V_N$, we have
\[
\begin{aligned}
\langle B_Nv,w\rangle
=\langle P_N(\mu v),w\rangle
=\langle \mu v,w\rangle
=\int_0^1\mu(x)v(x)\overline{w(x)}\,dx
=\langle v,\mu w\rangle
=\langle v,P_N(\mu w)\rangle
=\langle v,B_Nw\rangle.
\end{aligned}
\]
Hence $B_N$ is self-adjoint on $V_N$. Moreover, since $P_N$ is an
orthogonal projection and therefore a contraction,
\[
\|B_Nv\|_{L^2(0,1;\mathbb C)}
=
\|P_N(\mu v)\|_{L^2(0,1;\mathbb C)}
\leq
\|\mu v\|_{L^2(0,1;\mathbb C)}
\leq
\|\mu\|_{L^\infty(0,1)}
\|v\|_{L^2(0,1;\mathbb C)},
\qquad v\in V_N.
\]
Thus,
\[
\|B_N\|_{\mathcal{L}(V_N)}
\leq
\|\mu\|_{L^\infty(0,1)}.
\]
Equivalently, the matrix $M$ representing $B_N$ in the orthonormal
basis $\{\varphi_1,\dots,\varphi_N\}$ is real symmetric.

(ii) Writing $\Lambda:=\operatorname{diag}(\lambda_1,\dots,\lambda_N)$,
system \eqref{eq:galerkin} takes the form
\[
c'(t)=F(t)c(t),
\qquad
F(t):=-i\Lambda+ip(t)M.
\]
Since $p\in L^2(0,T;\mathbb{R})$ and $T<\infty$, we have $F\in L^2(0,T;\mathbb{C}^{N\times N})
\subset
L^1(0,T;\mathbb{C}^{N\times N})$.
Therefore, by the Carath\'eodory existence and uniqueness theorem for
linear systems with integrable coefficients, there exists a unique
absolutely continuous solution $ c\in AC([0,T];\mathbb{C}^N) $
satisfying \eqref{eq:galerkin} for a.e.\ $t\in(0,T)$. Equivalently,
$u^N\in AC([0,T];V_N)$ and satisfies \eqref{eq:galerkin-op} a.e.\ on
$(0,T)$. Here, $AC([0,T];\mathbb{C}^N)$ denotes the space of absolutely
continuous functions $c:[0,T]\to\mathbb{C}^N$ with derivative
$c'\in L^1(0,T;\mathbb{C}^N)$.

(iii) Since $u^N\in AC([0,T];V_N)$, the function
\[
t\longmapsto\|u^N(t)\|^2
\]
is absolutely continuous. Hence, for a.e.\ $t\in(0,T)$,
\[
\begin{aligned}
\frac{d}{dt}\|u^N(t)\|^2
=
2\operatorname{Re}
\bigl\langle\partial_tu^N(t),u^N(t)\bigr\rangle
=
2\operatorname{Re}
\Bigl\langle
-i\bigl(Au^N(t)-p(t)B_Nu^N(t)\bigr),
u^N(t)
\Bigr\rangle
=0.
\end{aligned}
\]
Indeed, since $A|_{V_N}$ and $B_N$ are self-adjoint,
\[
\langle Au^N(t),u^N(t)\rangle\in\mathbb{R},
\qquad
\langle B_Nu^N(t),u^N(t)\rangle\in\mathbb{R},
\]
and $p(t)\in\mathbb{R}$ for a.e.\ $t$. Thus
$t\mapsto\|u^N(t)\|^2$ is constant on $[0,T]$. Since
$u^N(0)=P_Nu_0$, we obtain
\[
\|u^N(t)\|_{L^2(0,1;\mathbb C)}
=
\|P_Nu_0\|_{L^2(0,1;\mathbb C)},
\qquad t\in[0,T],
\]
giving the result.
\end{proof}

The previous lemmas provide the main ingredients for the convergence
analysis: the spectral tail is controlled by the $H^2_{(0)}$ norm,
while the finite-dimensional Galerkin dynamics preserves the $L^2$
norm. We can now establish the convergence of the spectral Galerkin
approximation.

\begin{theorem}[Convergence of the Galerkin approximation]
\label{thm:galerkin-conv}
Let $T>0$, $\mu\in H^2(0,1;\mathbb{R})$,
$p\in L^2(0,T;\mathbb{R})$, and
$u_0\in H^2_{(0)}(0,1;\mathbb{C})$. Let $u$ be the mild solution
\eqref{eq:mild} of \eqref{eq:schrod} and, for each
$N\in\mathbb{N}^*$, let $u^N$ be the Galerkin approximation defined
by \eqref{eq:galerkin}. Then, for every $t\in[0,T]$,
\begin{equation}\label{eq:abstract-est}
\|u(t)-u^N(t)\|_{L^2(0,1;\mathbb C)}
\leq
\Bigl(
1+\|\mu\|_{L^\infty(0,1)}\|p\|_{L^1(0,t)}
\Bigr)
\sup_{s\in[0,t]}
\|Q_Nu(s)\|_{L^2(0,1;\mathbb C)}.
\end{equation}
Consequently, there exists a constant
$C=C(T,\mu,p)>0$, independent of $N$ and $u_0$, such that
\begin{equation}\label{eq:rate}
\sup_{t\in[0,T]}
\|u(t)-u^N(t)\|_{L^2(0,1;\mathbb C)}
\leq
\frac{C}{\lambda_{N+1}}
\|u_0\|_{H^2_{(0)}}
\leq
\frac{C}
{\pi^2\bigl(N+\tfrac12\bigr)^2}
\|u_0\|_{H^2_{(0)}} .
\end{equation}
In particular,
\[
\sup_{t\in[0,T]}
\|u(t)-u^N(t)\|_{L^2(0,1;\mathbb C)}
=
O(N^{-2}),
\qquad\text{as }N\to\infty,
\]
for every fixed $u_0\in H^2_{(0)}(0,1;\mathbb{C})$. Hence
\[
u^N\longrightarrow u
\qquad\text{in }
C\bigl([0,T];L^2(0,1;\mathbb{C})\bigr), \qquad\text{as }N\to\infty.
\]
\end{theorem}
\begin{proof}
We decompose the error as
\begin{equation}\label{eq:splitting}
u-u^N=Q_Nu+\theta,
\qquad
\theta:=P_Nu-u^N\in V_N.
\end{equation}
For brevity, set $w(s):=Q_Nu(s)$. Since
\[
u\in C^0\bigl([0,T];H^2_{(0)}(0,1;\mathbb{C})\bigr)
\subset C^0([0,T];X)
\]
and $Q_N\in\mathcal{L}(X)$, we have $w\in C^0([0,T];X)$. In particular,
\[
\sup_{s\in[0,t]}\|w(s)\|<\infty,
\qquad t\in[0,T].
\]
Moreover, Lemma~\ref{lem:tail} yields the quantitative estimate
\[
\|w(s)\|_{X}
=
\|Q_Nu(s)\|_{X}
\leq
\frac{1}{\lambda_{N+1}}
\|u(s)\|_{H^2_{(0)}(0,1, \mathbb{C})},
\qquad s\in[0,T].
\]

\medskip
\noindent\textbf{Step 1. The equation satisfied by $P_Nu$.}
The projection $P_N$ commutes with the free Schr\"odinger group
$e^{-iAt}$. Indeed, for every $v\in X$,
\[
\begin{aligned}
P_Ne^{-iAt}v
=
P_N\sum_{k=1}^{\infty}
e^{-i\lambda_k t}
\langle v,\varphi_k\rangle\varphi_k
=
\sum_{k=1}^{N}
e^{-i\lambda_k t}
\langle v,\varphi_k\rangle\varphi_k
=
e^{-iAt}P_Nv.
\end{aligned}
\]
Applying $P_N$ to \eqref{eq:mild}, we therefore obtain
\[
P_Nu(t)
=
e^{-iAt}P_Nu_0
+
\int_0^t e^{-iA(t-s)}g(s)\,ds,
\qquad
g(s):=
i\,p(s)\,P_N\bigl(\mu u(s)\bigr).
\]
Since $P_N$ is an orthogonal projection and hence a contraction,
\[
\begin{aligned}
\|P_N(\mu u(s))\|_{X}
\leq
\|\mu u(s)\|_{X}
\leq
\|\mu\|_{L^\infty}\|u(s)\|_{X}
\leq
\|\mu\|_{L^\infty}
\|u\|_{C^0([0,T];X)},
\end{aligned}
\]
for every $s\in[0,T]$. Consequently,
\[
g\in L^2(0,T;V_N)
\subset L^1(0,T;V_N),
\]
where the last inclusion follows from $T<\infty$.

By Lemma~\ref{lem:mild-ac}, $P_Nu$ is absolutely continuous with
values in $V_N$ and satisfies
\[
\partial_t(P_Nu)
=
-iA(P_Nu)+g
\qquad\text{for a.e.\ }t\in(0,T).
\]
Recalling the definition of $g$, this is equivalent to
\begin{equation}\label{eq:PNu-ode}
i\,\partial_t\bigl(P_Nu\bigr)(t)
=
A\,P_Nu(t)
-
p(t)\,P_N\bigl(\mu u(t)\bigr)
\qquad\text{for a.e.\ }t\in(0,T).
\end{equation}

\medskip
\noindent\textbf{Step 2. The error equation.}
By Lemma~\ref{lem:galerkin-wp}(ii), $u^N\in AC([0,T];V_N)$ and $u^N$ satisfies \eqref{eq:galerkin-op} for a.e.\
$t\in(0,T)$. Since $P_Nu\in AC([0,T];V_N)$, it follows that
\[
\theta=P_Nu-u^N\in AC([0,T];V_N).
\]
Moreover,
\[
\theta(0)
=
P_Nu_0-u^N(0)
=
P_Nu_0-P_Nu_0
=
0.
\]

Subtracting \eqref{eq:galerkin-op} from \eqref{eq:PNu-ode}, we obtain,
for a.e.\ $t\in(0,T)$,
\[
\begin{aligned}
i\,\partial_t\theta
&=
A\theta
-
p(t)
\Bigl[
P_N\bigl(\mu u\bigr)
-
P_N\bigl(\mu u^N\bigr)
\Bigr]
=
A\theta
-
p(t)\,
P_N\bigl(\mu(u-u^N)\bigr).
\end{aligned}
\]
Using the decomposition \eqref{eq:splitting}, $u-u^N=\theta+w$,
we have
\[
P_N\bigl(\mu(u-u^N)\bigr)
=
P_N(\mu\theta)+P_N(\mu w).
\]
Since $\theta\in V_N$, the definition of $B_N$ gives $P_N(\mu\theta)=B_N\theta$. Therefore, $\theta$ satisfies the \emph{error equation}
\begin{equation}\label{eq:error-ode}
\begin{cases}
i\,\partial_t\theta
=
A\theta
-
p(t)B_N\theta
-
p(t)\,P_N\bigl(\mu w(t)\bigr),\\
\theta(0)=0,
\qquad\text{a.e.\ in }(0,T).
\end{cases}
\end{equation}

The crucial structural observation is that, for a.e.\
$t\in(0,T)$,
\[
A|_{V_N}-p(t)B_N
\]
is self-adjoint on $V_N$, since both $A|_{V_N}$ and $B_N$ are
self-adjoint and $p(t)\in\mathbb{R}$. Consequently,
\[
-i\bigl(A|_{V_N}-p(t)B_N\bigr)
\]
is skew-adjoint for a.e.\ $t$. Thus, the homogeneous part of
\eqref{eq:error-ode} does not contribute to the growth of the
$L^2$ norm of $\theta$; the only source term is $-p(t)P_N\bigl(\mu w(t)\bigr)$,
which represents the interaction of the control with the spectral
tail $w=Q_Nu$.

\medskip
\noindent\textbf{Step 3. Energy estimate without a Gronwall factor.}
Since $\theta\in AC([0,T];V_N)$, the function $\phi(t):=\|\theta(t)\|^2$
is absolutely continuous and satisfies, for a.e.\ $t\in(0,T)$,
\[
\phi'(t)
=
2\operatorname{Re}
\bigl\langle\theta'(t),\theta(t)\bigr\rangle .
\]
From \eqref{eq:error-ode},
\[
\theta'
=
-iA\theta
+
ip(t)B_N\theta
+
ip(t)P_N(\mu w),
\]
and hence
\[
\begin{aligned}
\phi'(t)
&=
\underbrace{
2\operatorname{Re}
\bigl\langle-iA\theta,\theta\bigr\rangle
}_{=0}
+
\underbrace{
2\operatorname{Re}
\bigl\langle ip(t)B_N\theta,\theta\bigr\rangle
}_{=0}
+
2\operatorname{Re}
\bigl\langle
ip(t)P_N(\mu w(t)),\theta(t)
\bigr\rangle .
\end{aligned}
\]
The first term vanishes because $\langle A\theta,\theta\rangle\in\mathbb{R}$, since $A|_{V_N}$ is self-adjoint and
$\theta\in V_N\subset D(A)$. Therefore,
$\langle-iA\theta,\theta\rangle$ is purely imaginary. Similarly, the second term vanishes because $B_N$ is self-adjoint,
$p(t)\in\mathbb{R}$ for a.e.\ $t$, and $
\langle B_N\theta,\theta\rangle\in\mathbb{R}$.
More explicitly,
\[
\langle B_N\theta,\theta\rangle
=
\langle P_N(\mu\theta),\theta\rangle
=
\langle\mu\theta,\theta\rangle
=
\int_0^1\mu(x)|\theta(x)|^2\,dx
\in\mathbb{R}.
\]
For the source term, using
$\operatorname{Re}z\leq |z|$, the Cauchy--Schwarz inequality, the
contractivity of $P_N$, and $\mu\in L^\infty(0,1)$, we obtain
\[
\begin{aligned}
\phi'(t)
&\leq
2|p(t)|
\bigl\|P_N(\mu w(t))\bigr\|
\|\theta(t)\|
\leq
2|p(t)|
\|\mu w(t)\|
\|\theta(t)\|\leq
2|p(t)|
\|\mu\|_{L^\infty}
\|w(t)\|
\|\theta(t)\|.
\end{aligned}
\]
Thus,
\begin{equation}\label{eq:diff-ineq}
\phi'(t)
\leq
2h(t)\sqrt{\phi(t)},
\end{equation}
where $h(t)
:=
|p(t)|\,
\|\mu\|_{L^\infty}\,
\|w(t)\|$.
Since $w\in C([0,T];X)$ and
$p\in L^2(0,T)\subset L^1(0,T)$, we have
$h\in L^1(0,T)$.

We now show that \eqref{eq:diff-ineq}, together with
$\phi(0)=0$, implies
\[
\sqrt{\phi(t)}
\leq
\int_0^t h(s)\,ds.
\]
For $\varepsilon>0$, define
\[
\psi_\varepsilon(t)
:=
\sqrt{\phi(t)+\varepsilon^2}.
\]
Since $\phi$ is absolutely continuous and the function
\[
r\longmapsto\sqrt{r+\varepsilon^2}
\]
is $C^1$ on $[0,\infty)$ with bounded derivative,
$\psi_\varepsilon$ is absolutely continuous. Moreover, for a.e.\
$t\in(0,T)$,
\[
\begin{aligned}
\psi_\varepsilon'(t)
&=
\frac{\phi'(t)}
{2\sqrt{\phi(t)+\varepsilon^2}}
\leq
h(t)
\frac{\sqrt{\phi(t)}}
{\sqrt{\phi(t)+\varepsilon^2}}
\leq
h(t).
\end{aligned}
\]
Integrating over $(0,t)$ and using
$\phi(0)=\|\theta(0)\|^2=0$, we obtain
\[
\sqrt{\phi(t)+\varepsilon^2}
\leq
\varepsilon+\int_0^t h(s)\,ds.
\]
Letting $\varepsilon\to0^+$ gives
\[
\sqrt{\phi(t)}
\leq
\int_0^t h(s)\,ds.
\]
Since $\sqrt{\phi(t)}=\|\theta(t)\|$ and
$w(t)=Q_Nu(t)$, it follows that
\begin{equation}\label{eq:theta-bound}
\|\theta(t)\|
\leq
\|\mu\|_{L^\infty}
\int_0^t
|p(s)|\,\|Q_Nu(s)\|\,ds
\leq
\|\mu\|_{L^\infty}
\|p\|_{L^1(0,t)}
\sup_{s\in[0,t]}
\|Q_Nu(s)\|.
\end{equation}
No exponential factor appears in this estimate: the self-adjoint
homogeneous part of the finite-dimensional error equation does not
contribute to the growth of the $L^2$ norm, and the spectral tail
enters only through the source term.

\medskip
\noindent\textbf{Step 4. Conclusion.}
Combining \eqref{eq:splitting} with \eqref{eq:theta-bound}, we obtain,
for every $t\in[0,T]$,
\[
\begin{aligned}
\|u(t)-u^N(t)\|_{X}
\leq
\|Q_Nu(t)\|_{X}+\|\theta(t)\|_{X}
\leq
\Bigl(
1+\|\mu\|_{L^\infty}\|p\|_{L^1(0,t)}
\Bigr)
\sup_{s\in[0,t]}
\|Q_Nu(s)\|_{X}.
\end{aligned}
\]
This proves \eqref{eq:abstract-est}.

Next, Lemma~\ref{lem:tail} yields, for every $s\in[0,T]$,
\[
\|Q_Nu(s)\|_{X}
\leq
\frac{1}{\lambda_{N+1}}
\|u(s)\|_{H^2_{(0)}}.
\]
Taking the supremum over $s\in[0,T]$ and using the a priori estimate
\eqref{eq:apriori}, we obtain
\[
\begin{aligned}
\sup_{s\in[0,T]}
\|Q_Nu(s)\|_{X}
\leq
\frac{1}{\lambda_{N+1}}
\sup_{s\in[0,T]}
\|u(s)\|_{H^2_{(0)}}
\leq
\frac{C_0(T)}{\lambda_{N+1}}
\|u_0\|_{H^2_{(0)}}.
\end{aligned}
\]
Applying \eqref{eq:abstract-est} with $t\leq T$, we therefore obtain
\[
\sup_{t\in[0,T]}
\|u(t)-u^N(t)\|_X
\leq
\frac{
\bigl(
1+\|\mu\|_{L^\infty}\|p\|_{L^1(0,T)}
\bigr)C_0(T)
}
{\lambda_{N+1}}
\|u_0\|_{H^2_{(0)}}.
\]
Thus \eqref{eq:rate} follows with
\[
C
=
\Bigl(
1+\|\mu\|_{L^\infty}\|p\|_{L^1(0,T)}
\Bigr)C_0(T).
\]
Finally, by \eqref{eq:lam-monotone} with $k=N+1$,
\[
\lambda_{N+1}
>
\Bigl(N+\tfrac12\Bigr)^2\pi^2,
\]
and therefore
\[
\frac{1}{\lambda_{N+1}}
<
\frac{1}
{\pi^2\bigl(N+\tfrac12\bigr)^2}.
\]
Consequently,
\[
\sup_{t\in[0,T]}
\|u(t)-u^N(t)\|_X
\leq
\frac{C}
{\pi^2\bigl(N+\tfrac12\bigr)^2}
\|u_0\|_{H^2_{(0)}}.
\]
Since the right-hand side tends to zero as $N\to\infty$, we conclude
that
\[
u^N\longrightarrow u
\qquad\text{in }
C\bigl([0,T];L^2(0,1;\mathbb{C})\bigr),
\]
concluding the proof.
\end{proof}

\subsection{Approximation of the moment problem}

We now turn to the finite-dimensional approximation of the control
associated with the moment problem. In contrast with the preceding
subsection, where the state equation was truncated through a spectral
Galerkin projection, we now truncate the family of temporal frequencies
appearing in the linearized control problem.

For $k\in\mathbb{N}^*$, set $\omega_k:=\lambda_k-\lambda_1$. In particular, $\omega_1=0$.
For each $K\in\mathbb{N}^*$, define the finite-dimensional real
subspace
\[
\mathcal{U}_K
:=
\operatorname{span}_{\mathbb{R}}
\left\{
1,\,
\cos(\omega_k t),\,
\sin(\omega_k t):
2\leq k\leq K
\right\}
\subset L^2(0,T;\mathbb{R}).
\]
These spaces are nested,
\[
\mathcal{U}_1
\subseteq
\mathcal{U}_2
\subseteq
\cdots,
\]
and we define
\[
\mathcal{U}
:=
\overline{
\bigcup_{K\geq1}\mathcal{U}_K
}^{\,L^2(0,T;\mathbb{R})}.
\]
Thus, $\mathcal U$ is the closed real subspace generated by the
trigonometric functions associated with the shifted spectral
frequencies.

At each step of the modified Newton iteration, the control correction
is obtained by solving a linear moment problem. Before incorporating
this construction into the nonlinear iteration, we analyze the
convergence of its finite-dimensional truncations.

Let $\widetilde{\delta p}\in L^2(0,T;\mathbb{R})$ be a control correction provided by a continuous right inverse of the linearized end-point map, as in Proposition~5.4.6 of
\cite{urbani2018}. As established in the previous section, such a correction is characterized by a trigonometric moment problem. We therefore assume that
\begin{equation}
\label{eq:infinite-moment-correction}
\int_0^T
\widetilde{\delta p}(t)e^{i\omega_k t}\,dt
=
m_k,
\qquad
k\geq1,
\end{equation}
where $\{m_k\}_{k\geq1}$ denotes the prescribed sequence of
moments.

Let $P_{\mathcal U}$ denote the orthogonal projection of the real
Hilbert space $L^2(0,T;\mathbb R)$ onto $\mathcal U$, and define
\begin{equation}\label{eq:delta-p}
\delta p
:=
P_{\mathcal U}\widetilde{\delta p}.
\end{equation}
Then $\widetilde{\delta p}-\delta p
\in
\mathcal U^\perp$.

We shall repeatedly use the following elementary consequence of the
definition of the moment spaces. If $q\in\mathcal U^\perp$, then
\[
\int_0^T q(t)e^{i\omega_k t}\,dt=0,
\qquad k\geq1.
\]
Indeed, for $k=1$ this follows from $\omega_1=0$ and
$1\in\mathcal U$, while for $k\geq2$ it follows by taking the
real and imaginary parts and using
\[
\cos(\omega_k t),\qquad
\sin(\omega_k t)
\in\mathcal U.
\]
Similarly, if $q\in\mathcal U_K^\perp$, then
\[
\int_0^T q(t)e^{i\omega_k t}\,dt=0,
\qquad
1\leq k\leq K.
\]

Applying the first observation to
$q=\widetilde{\delta p}-\delta p$, we obtain
\[
\int_0^T
\bigl(
\widetilde{\delta p}(t)-\delta p(t)
\bigr)
e^{i\omega_k t}\,dt
=
0,
\qquad k\geq1.
\]
Hence, by \eqref{eq:infinite-moment-correction},
$\delta p\in\mathcal U$ satisfies the same infinite moment problem:
\[
\int_0^T
\delta p(t)e^{i\omega_k t}\,dt
=
m_k,
\qquad
k\geq1.
\]

For each $K\geq1$, we consider the truncated moment problem of
finding $\delta p_K\in\mathcal U_K$ such that
\begin{equation}
\label{eq:truncated-moment-correction}
\int_0^T
\delta p_K(t)e^{i\omega_k t}\,dt
=
m_k,
\qquad
1\leq k\leq K.
\end{equation}
We now show that this finite-dimensional problem has a unique solution
and that this solution is precisely the orthogonal projection of
$\delta p$ onto $\mathcal U_K$. This identification immediately yields
the convergence of the truncated moment corrections as $K\to\infty$.

\begin{proposition}[Convergence of the truncated moment corrections]
\label{prop:moment-correction-convergence}
Let $\widetilde{\delta p}\in L^2(0,T;\mathbb R)$ satisfy
the infinite moment problem
\eqref{eq:infinite-moment-correction}, and let $\delta p$ be defined by \eqref{eq:delta-p}. Then, for every $K\geq1$, the truncated moment problem
\eqref{eq:truncated-moment-correction} admits a unique solution
$\delta p_K\in\mathcal U_K$. Moreover,
\begin{equation}
\label{eq:delta-pK-projection}
\delta p_K
=
P_{\mathcal U_K}\delta p,
\end{equation}
where $P_{\mathcal U_K}$ denotes the orthogonal projection of
$L^2(0,T;\mathbb R)$ onto $\mathcal U_K$. Consequently,
\begin{equation}
\label{eq:delta-pK-convergence}
\delta p_K
\longrightarrow
\delta p
\qquad
\text{in }L^2(0,T;\mathbb R), \quad\text{as }K\to\infty.
\end{equation}
\end{proposition}

\begin{proof}
Set $q_K:=P_{\mathcal U_K}\delta p$.
By definition of the orthogonal projection,
$\delta p-q_K\in\mathcal U_K^\perp$.
Since
\[
1\in\mathcal U_K,
\qquad
\cos(\omega_k t),\ \sin(\omega_k t)\in\mathcal U_K,
\qquad
2\leq k\leq K,
\]
we have
\[
\int_0^T(\delta p-q_K)e^{i\omega_k t}\,dt=0,
\qquad 1\le k\le K .
\]
Since $\delta p$ satisfies the infinite moment problem, it follows that
\[
\int_0^T
q_K(t)e^{i\omega_k t}\,dt
=
m_k,
\qquad
1\leq k\leq K.
\]
Thus $q_K\in\mathcal U_K$ is a solution of
\eqref{eq:truncated-moment-correction}.

To prove uniqueness, suppose that
$\delta p_K^{(1)},\delta p_K^{(2)}\in\mathcal U_K$
are two solutions and set
\[
r_K
:=
\delta p_K^{(1)}-\delta p_K^{(2)}.
\]
Then $r_K\in\mathcal U_K$ and
\[
\int_0^T
r_K(t)e^{i\omega_k t}\,dt
=
0,
\qquad
1\leq k\leq K.
\]
Since $r_K$ is real-valued, the equation for $k=1$ and the real and
imaginary parts of the equations for $2\leq k\leq K$ show
that $r_K$ is orthogonal to every generator of $\mathcal U_K$.
Hence $r_K\in\mathcal U_K^\perp$.
Since also $r_K\in\mathcal U_K$, we conclude that $r_K=0$. Therefore the solution is unique, and consequently \eqref{eq:delta-pK-projection} holds.

It remains to prove \eqref{eq:delta-pK-convergence}. Since
\[
\mathcal U
=
\overline{
\bigcup_{K\geq1}\mathcal U_K
}^{\,L^2(0,T;\mathbb R)}
\]
and $\delta p\in\mathcal U$, for every $\varepsilon>0$ there exist
$K_0\geq1$ and $v_{K_0}\in\mathcal U_{K_0}$ such that
\[
\|\delta p-v_{K_0}\|_{L^2(0,T)}
<
\varepsilon.
\]
Because the spaces $\mathcal U_K$ are nested,
$v_{K_0}\in\mathcal U_K$ for every $K\geq K_0$. By the
best-approximation property of the orthogonal projection,
\[
\begin{aligned}
\|\delta p_K-\delta p\|_{L^2(0,T)}
=
\|P_{\mathcal U_K}\delta p-\delta p\|_{L^2(0,T)}
\leq
\|v_{K_0}-\delta p\|_{L^2(0,T)}
<
\varepsilon.
\end{aligned}
\]
Hence
\[
\delta p_K
\longrightarrow
\delta p
\qquad
\text{in }L^2(0,T;\mathbb R),
\]
which proves \eqref{eq:delta-pK-convergence}.
\end{proof}

\subsection{Modified Newton iteration}

We now incorporate the moment correction into the nonlinear iteration
used in the numerical scheme. Let
\[
Y_T
:=
T_{\psi_1(T)}\mathcal S
\cap
H^2_{(0)}(0,1;\mathbb{C}),
\]
where $T_{\psi_1(T)}\mathcal S$ is given in \eqref{eq:tangent-space}. We regard $Y_T$ as a real Hilbert space endowed with the norm inherited
from $H^2_{(0)}(0,1;\mathbb C)$.

Recall that the end-point map is given by \eqref{eq:endpoint-map}-\eqref{eq:endpoint-map-definition}. At the reference control $p=0$, we have $u(T;0)=\psi_1(T)$, and therefore $\Theta_T(0)=0$. Under the hypotheses of Theorem~\ref{thm:urbani-schrodinger},
the map $\Theta_T$ is of class $C^1$, and the linearized end-point map
\[
L
:=
d\Theta_T(0):
L^2(0,T;\mathbb{R})
\longrightarrow
Y_T
\]
admits a continuous right inverse
\[
\widetilde{\mathcal R}:
Y_T
\longrightarrow
L^2(0,T;\mathbb R),
\qquad
L\widetilde{\mathcal R}=I_{Y_T},
\]
where $d\Theta_T$ is given by \eqref{eq:endpoint-differential}.
The following result shows that this right inverse can be projected
onto the moment space $\mathcal U$ without changing its right-inverse
property. Moreover, on $\mathcal U$, the resulting operator is also a
left inverse of $L$.

\begin{lemma}[Right inverse in the moment space]
Assume the hypotheses of
Theorem~\ref{thm:urbani-schrodinger}. Let $L=d\Theta_T(0)$
and
\[
\widetilde{\mathcal R}:
Y_T\longrightarrow L^2(0,T;\mathbb R)
\]
be a continuous right inverse of $L$. Define $\mathcal R:= P_{\mathcal U}\widetilde{\mathcal R}$. Then
\[
\mathcal R:
Y_T\longrightarrow\mathcal U
\]
is continuous and satisfies
\begin{equation}
\label{eq:right-inverse}
L\mathcal R=I_{Y_T}.
\end{equation}
Moreover,
\begin{equation}
\label{eq:left-inverse-U}
\mathcal RLv=v,
\qquad
v\in\mathcal U.
\end{equation}
Equivalently, $\left.\mathcal RL\right|_{\mathcal U}
=
I_{\mathcal U}.$
\end{lemma}
\begin{proof}
Recall that $b_k:=
\langle\mu\varphi_1,\varphi_k\rangle_X$, with $\omega_k
:=
\lambda_k-\lambda_1$, for $k\geq1$. By the modal representation
\eqref{eq:linearized-modal-coefficients} of the linearized end-point
map, for every $q\in L^2(0,T;\mathbb R)$,
\[
\langle Lq,\varphi_k\rangle_X
=
i e^{-i\lambda_kT}b_k
\int_0^T q(t)e^{i\omega_k t}\,dt,
\qquad k\geq1.
\]

Let $q\in\mathcal U^\perp$, where the orthogonal complement is taken
in the real Hilbert space $L^2(0,T;\mathbb R)$. Since
$1\in\mathcal U$, we have
\[
\int_0^T q(t)\,dt=0.
\]
Moreover, for every $k\geq2$,
\[
1\in\mathcal U_K,
\qquad
\cos(\omega_k t),\ \sin(\omega_k t)\in\mathcal U_K,
\qquad
2\leq k\leq K,
\]
and therefore
\[
\int_0^T q(t)\cos(\omega_k t)\,dt=0
\qquad \text{and}\qquad
\int_0^T q(t)\sin(\omega_k t)\,dt=0.
\]
Since $\omega_1=0$, these identities imply
\[
\int_0^T q(t)e^{i\omega_k t}\,dt=0,
\qquad k\geq1.
\]
Hence $\langle Lq,\varphi_k\rangle_X=0$, for $k\geq1$. Since $\{\varphi_k\}_{k\geq1}$ is an orthonormal basis of $X$,
we conclude that $Lq=0$. Thus,
\[
\mathcal U^\perp\subset\ker L.
\]

Now let $v\in L^2(0,T;\mathbb R)$. Since $v-P_{\mathcal U}v\in\mathcal U^\perp$ thus
\[
L\bigl(v-P_{\mathcal U}v\bigr)=0 \iff
LP_{\mathcal U}v=Lv.
\]
Consequently, for every $y\in Y_T$,
\[
\begin{aligned}
L\mathcal R y
=
LP_{\mathcal U}\widetilde{\mathcal R}y=
L\widetilde{\mathcal R}y
=
y.
\end{aligned}
\]
This proves \eqref{eq:right-inverse}.

The continuity of $\mathcal R$ follows from the continuity of
$\widetilde{\mathcal R}$ and the boundedness of the orthogonal
projection $P_{\mathcal U}$. In fact,
\[
\|P_{\mathcal U}v\|_{L^2(0,T)}
\leq
\|v\|_{L^2(0,T)},
\qquad
v\in L^2(0,T;\mathbb R).
\]

It remains to prove \eqref{eq:left-inverse-U}. Let $v\in\mathcal U$
and set $z:=\mathcal RLv-v$. Since $\mathcal R$ takes values in $\mathcal U$ and $v\in\mathcal U$,
we have $z\in\mathcal U$.
Moreover, using \eqref{eq:right-inverse},
\[
\begin{aligned}
Lz
=
L\mathcal RLv-Lv=
Lv-Lv=
0.
\end{aligned}
\]
By the quantitative non-degeneracy condition,
\[
|b_k|
=
\left|
\langle\mu\varphi_1,\varphi_k\rangle_X
\right|
\geq
\frac{C_\mu}{\lambda_k}
>0,
\qquad k\geq1.
\]
Hence $b_k\neq0$ for every $k\geq1$. Since $Lz=0$, the modal
representation of $L$ yields
\[
\int_0^T z(t)e^{i\omega_k t}\,dt=0,
\qquad k\geq1.
\]
For $k=1$, since $\omega_1=0$, we obtain
\[
\int_0^T z(t)\,dt=0.
\]
For every $k\geq2$, taking real and imaginary parts gives
\[
\int_0^T z(t)\cos(\omega_k t)\,dt=0
\qquad \text{and}\qquad
\int_0^T z(t)\sin(\omega_k t)\,dt=0.
\]
Thus $z$ is orthogonal to every generator of
$\bigcup_{K\geq1}\mathcal U_K$. Since
\[
\mathcal U
=
\overline{
\bigcup_{K\geq1}\mathcal U_K
}^{\,L^2(0,T;\mathbb R)},
\]
it follows that $z\perp\mathcal U$. Therefore $z\in\mathcal U\cap\mathcal U^\perp$, and hence $z=0$.
We conclude that
$\mathcal RLv=v,$ for  $v\in\mathcal U$,
which proves \eqref{eq:left-inverse-U}.
\end{proof}

For $K\geq1$, define the truncated approximation of the right
inverse by
\begin{equation}
\label{eq:RK}
\mathcal R_K
:=
P_{\mathcal U_K}\mathcal R.
\end{equation}
By Proposition~\ref{prop:moment-correction-convergence}, for every
$y\in Y_T$, the element $\mathcal R_Ky$ is precisely the truncated
moment correction associated with the first $K$ moment equations.

\begin{theorem}[Local convergence of the modified Newton iteration]
\label{thm:modified-newton}
Assume the hypotheses of
Theorem~\ref{thm:urbani-schrodinger}. Then there exist
$\rho>0$, $\eta>0$, and $q\in(0,1)$ such that, for every
$y\in Y_T$ satisfying $\|y\|_{Y_T}<\eta$,
the modified Newton iteration
\[
p^{(0)}=0,
\qquad
p^{(j+1)}
=
p^{(j)}
+
\mathcal R
\bigl(
y-\Theta_T(p^{(j)})
\bigr),
\qquad j\geq0,
\]
is well defined, satisfies
\[
p^{(j)}\in\mathcal U,
\qquad
\|p^{(j)}\|_{L^2(0,T)}
\leq\rho,
\qquad
j\geq0,
\]
and converges in $L^2(0,T;\mathbb R)$ to a control
\[
p^\ast\in\mathcal U,
\qquad
\|p^\ast\|_{L^2(0,T)}
\leq\rho,
\]
satisfying $\Theta_T(p^\ast)=y$. 
\end{theorem}
\begin{proof}
For fixed $y\in Y_T$, define
$$
\mathcal N_y(p)
:=
p+\mathcal R\bigl(y-\Theta_T(p)\bigr),
\qquad p\in\mathcal U.
$$
Note that the map $\mathcal N_y$ is $C^1$ due to the fact that $\Theta_T$ is $C^1$.
For $h\in\mathcal U$, using \eqref{eq:left-inverse-U},  $h=\mathcal R Lh$,
and therefore
$$
d\mathcal N_y(p)h
=
h-\mathcal R\,d\Theta_T(p)h
=
\mathcal R
\bigl(L-d\Theta_T(p)\bigr)h.
$$
Since $d\Theta_T(p)\to L$ in operator norm as $p\to0$, there exists
$\rho>0$ such that
$$
\sup_{\substack{p\in\mathcal U\\
\|p\|_{L^2}\leq\rho}}
\|d\mathcal N_y(p)\|_{\mathcal L(\mathcal U)}
\leq q<1.$$

Taking $\eta>0$ sufficiently small, we also have
$$
\|\mathcal R y\|_{L^2}
\leq(1-q)\rho
$$
whenever $\|y\|_{Y_T}<\eta$. Indeed, since $\Theta_T(0)=0$, we have $\mathcal N_y(0)=\mathcal R y$. Hence, for every $p\in\overline B_{\mathcal U}(0,\rho)$,
$$
\|\mathcal N_y(p)\|_{L^2}
\leq
\|\mathcal N_y(p)-\mathcal N_y(0)\|_{L^2}
+
\|\mathcal N_y(0)\|_{L^2}.
$$
Using the contraction estimate and the choice of $\eta$, we obtain
$$
\|\mathcal N_y(p)\|_{L^2}
\leq
q\|p\|_{L^2}
+
\|\mathcal R y\|_{L^2}
\leq 
q\rho+(1-q)\rho
=
\rho.
$$
Therefore, $\mathcal N_y$ maps the closed ball
$$
\overline B_{\mathcal U}(0,\rho)
$$
into itself and is a contraction there. The Banach fixed-point
theorem gives a unique $p^\ast$ in this ball satisfying
$$
p^\ast=\mathcal N_y(p^\ast).
$$
Thus
$$
\mathcal R\bigl(y-\Theta_T(p^\ast)\bigr)=0.
$$
Since $L\mathcal R=I_{Y_T}$, the operator $\mathcal R$ is injective,
and consequently
$
\Theta_T(p^\ast)=y.
$
\end{proof}

We now analyze the finite-dimensional version of the modified Newton
iteration obtained by replacing $\mathcal R$ with its truncated
approximation $\mathcal R_K$ defined in \eqref{eq:RK}. The key point is
that the contraction estimates obtained above are uniform with respect
to the truncation parameter $K$.

\begin{theorem}[Convergence of the truncated modified Newton iteration]
\label{thm:modified-newton-truncated}
Assume the hypotheses of
Theorem~\ref{thm:urbani-schrodinger}, and let
$\rho>0$, $\eta>0$, and $q\in(0,1)$ be as in
Theorem~\ref{thm:modified-newton}. For every
$y\in Y_T$ satisfying $\|y\|_{Y_T}<\eta$
and every $K\geq1$, consider the truncated modified Newton
iteration
\[
p_K^{(0)}=0,
\qquad
p_K^{(j+1)}
=
p_K^{(j)}
+
\mathcal R_K
\bigl(
y-\Theta_T(p_K^{(j)})
\bigr),
\qquad j\geq0.
\]
Then the following properties hold:

\begin{enumerate}
\item[(i)]
for every $K\geq1$, the sequence
$\{p_K^{(j)}\}_{j\geq0}$ is well defined,
\[
p_K^{(j)}\in\mathcal U_K,
\qquad
\|p_K^{(j)}\|_{L^2(0,T)}
\leq\rho,
\qquad
j\geq0,
\]
and converges in $L^2(0,T;\mathbb R)$ to a unique fixed point
$p_K^\ast
\in
\overline B_{\mathcal U_K}(0,\rho)$;

\item[(ii)]
the convergence is geometric, uniformly with respect to $K$:
\begin{equation}
\label{eq:newton-rate}
\|p_K^{(j)}-p_K^\ast\|_{L^2(0,T)}
\leq
q^j\rho,
\qquad
j\geq0;
\end{equation}

\item[(iii)]
if $p^\ast\in\mathcal U$ denotes the fixed point obtained in
Theorem~\ref{thm:modified-newton}, then
\[
p_K^\ast
\longrightarrow
p^\ast
\qquad
\text{in }L^2(0,T;\mathbb R), \quad \text{as } K\to\infty;\]

\item[(iv)]
the truncated Newton iterates converge to the exact modified Newton
control in the joint limit:
\begin{equation}
\label{eq:newton-jK-limit}
\|p_K^{(j)}-p^\ast\|_{L^2(0,T)}
\longrightarrow0
\qquad
\text{as }j,K\to\infty.
\end{equation}
\end{enumerate}
\end{theorem}

\begin{proof}
For fixed $K\geq1$ and $y\in Y_T$, define
\[
\mathcal N_{K,y}(p)
:=
p+
\mathcal R_K
\bigl(
y-\Theta_T(p)
\bigr),
\qquad
p\in\mathcal U_K.
\]
Since $\mathcal R_K
=
P_{\mathcal U_K}\mathcal R$,
the operator $\mathcal R_K$ takes values in $\mathcal U_K$, and
therefore
\[
\mathcal N_{K,y}:\mathcal U_K\longrightarrow\mathcal U_K.
\]
Moreover, since $\Theta_T$ is of class $C^1$ and
$\mathcal R_K$ is bounded and linear,
$\mathcal N_{K,y}$ is of class $C^1$.

Let $p,h\in\mathcal U_K$. Since $\mathcal U_K\subset\mathcal U,$ the identity \eqref{eq:left-inverse-U} yields
\[
\mathcal RLh=h.
\]
Applying $P_{\mathcal U_K}$ and using $h\in\mathcal U_K$, we obtain
\[
P_{\mathcal U_K}\mathcal RLh
=
P_{\mathcal U_K}h
=
h.
\]
Hence
\[
\begin{aligned}
d\mathcal N_{K,y}(p)h
=
h-
P_{\mathcal U_K}
\mathcal R\,d\Theta_T(p)h
=
P_{\mathcal U_K}\mathcal RLh
-
P_{\mathcal U_K}
\mathcal R\,d\Theta_T(p)h
=
P_{\mathcal U_K}\mathcal R
\bigl(
L-d\Theta_T(p)
\bigr)h.
\end{aligned}
\]
Since $P_{\mathcal U_K}$ is an orthogonal projection,
\[
\|P_{\mathcal U_K}\|_{\mathcal L(L^2(0,T;\mathbb R))}
\leq1.
\]
Therefore,
\[
\begin{aligned}
\|d\mathcal N_{K,y}(p)h\|_{L^2(0,T)}
&\leq
\|\mathcal R\|_{\mathcal L(Y_T,\mathcal U)}
\,
\|L-d\Theta_T(p)\|_
{\mathcal L(L^2(0,T;\mathbb R),Y_T)}
\,
\|h\|_{L^2(0,T)}.
\end{aligned}
\]
Consequently,
\[
\|d\mathcal N_{K,y}(p)\|_{\mathcal L(\mathcal U_K)}
\leq
\|\mathcal R\|_{\mathcal L(Y_T,\mathcal U)}
\,
\|L-d\Theta_T(p)\|_
{\mathcal L(L^2(0,T;\mathbb R),Y_T)}.
\]
By the choice of $\rho$ and $q$ in
Theorem~\ref{thm:modified-newton}, it follows that
\[
\sup_{\substack{
p\in\mathcal U_K\\
\|p\|_{L^2(0,T)}\leq\rho}}
\|d\mathcal N_{K,y}(p)\|_{\mathcal L(\mathcal U_K)}
\leq q<1,
\]
and, crucially, the constant $q$ is independent of $K$.

Next, since $\Theta_T(0)=0$,
\[
\mathcal N_{K,y}(0)
=
\mathcal R_Ky
=
P_{\mathcal U_K}\mathcal Ry.
\]
By the contractivity of the orthogonal projection,
\[
\|\mathcal N_{K,y}(0)\|_{L^2(0,T)}
\leq
\|\mathcal Ry\|_{L^2(0,T)}
\leq
(1-q)\rho,
\]
where the last inequality follows from the choice of $\eta$ in
Theorem~\ref{thm:modified-newton}.

Let $p\in
\overline B_{\mathcal U_K}(0,\rho)$. 
Since this ball is convex, the bound on
$d\mathcal N_{K,y}$ gives
\[
\|\mathcal N_{K,y}(p)-\mathcal N_{K,y}(0)\|_{L^2(0,T)}
\leq
q\|p\|_{L^2(0,T)}.
\]
Therefore,
\[
\begin{aligned}
\|\mathcal N_{K,y}(p)\|_{L^2(0,T)}
&\leq
\|\mathcal N_{K,y}(p)-\mathcal N_{K,y}(0)\|_{L^2(0,T)}
+
\|\mathcal N_{K,y}(0)\|_{L^2(0,T)}\\
&\leq
q\|p\|_{L^2(0,T)}
+
(1-q)\rho\\
&\leq
q\rho+(1-q)\rho=
\rho.
\end{aligned}
\]
Hence
\[
\mathcal N_{K,y}
\left(
\overline B_{\mathcal U_K}(0,\rho)
\right)
\subset
\overline B_{\mathcal U_K}(0,\rho).
\]

Similarly, for every
$p_1,p_2\in\overline B_{\mathcal U_K}(0,\rho)$,
\[
\|\mathcal N_{K,y}(p_1)-\mathcal N_{K,y}(p_2)\|_{L^2(0,T)}
\leq
q\|p_1-p_2\|_{L^2(0,T)}.
\]
Thus $\mathcal N_{K,y}$ is a contraction on
$\overline B_{\mathcal U_K}(0,\rho)$ with contraction constant $q$
independent of $K$.

Since $\mathcal U_K$ is finite-dimensional, it is closed in
$L^2(0,T;\mathbb R)$, and therefore
$\overline B_{\mathcal U_K}(0,\rho)$ is complete. By the Banach
fixed-point theorem, there exists a unique
\[
p_K^\ast
\in
\overline B_{\mathcal U_K}(0,\rho)
\]
such that
\[
p_K^\ast
=
\mathcal N_{K,y}(p_K^\ast).
\]
Equivalently,
\[
P_{\mathcal U_K}\mathcal R
\bigl(
y-\Theta_T(p_K^\ast)
\bigr)
=
0.
\]
Notice that, for fixed $K$, this identity does not in general imply
$\Theta_T(p_K^\ast)=y$, since $\mathcal R_K$ is not necessarily a
right inverse of $L$ on the whole space $Y_T$.

The sequence generated by
\[
p_K^{(j+1)}
=
\mathcal N_{K,y}(p_K^{(j)}),
\qquad
p_K^{(0)}=0,
\]
remains in
$\overline B_{\mathcal U_K}(0,\rho)$ and converges to $p_K^\ast$.
Moreover,
\[
\begin{aligned}
\|p_K^{(j)}-p_K^\ast\|_{L^2(0,T)}
=
\|\mathcal N_{K,y}^{\,j}(p_K^{(0)})
-
\mathcal N_{K,y}^{\,j}(p_K^\ast)\|_{L^2(0,T)}
\leq
q^j
\|p_K^{(0)}-p_K^\ast\|_{L^2(0,T)}
\leq
q^j\rho.
\end{aligned}
\]
This proves \eqref{eq:newton-rate}.

We now compare the fixed points $p_K^\ast$ with the control
$p^\ast$ obtained in Theorem~\ref{thm:modified-newton}. Recall that
\[
p^\ast\in\mathcal U,
\qquad
\|p^\ast\|_{L^2(0,T)}
\leq\rho,
\qquad
\Theta_T(p^\ast)=y.
\]
Since $P_{\mathcal U_K}$ is an orthogonal projection,
\[
\|P_{\mathcal U_K}p^\ast\|_{L^2(0,T)}
\leq
\|p^\ast\|_{L^2(0,T)}
\leq
\rho.
\]
Thus
\[
P_{\mathcal U_K}p^\ast
\in
\overline B_{\mathcal U_K}(0,\rho).
\]
Moreover, because
\[
p^\ast\in\mathcal U
=
\overline{
\bigcup_{K\geq1}\mathcal U_K
}^{\,L^2(0,T;\mathbb R)},
\]
the orthogonal projections satisfy
\[
P_{\mathcal U_K}p^\ast
\longrightarrow
p^\ast
\qquad
\text{in }L^2(0,T;\mathbb R).
\]

Using the fixed-point identity
\[
p_K^\ast
=
\mathcal N_{K,y}(p_K^\ast),
\]
we obtain
\[
\begin{aligned}
\|p_K^\ast-P_{\mathcal U_K}p^\ast\|_{L^2(0,T)}
&\leq
\|\mathcal N_{K,y}(p_K^\ast)
-
\mathcal N_{K,y}(P_{\mathcal U_K}p^\ast)\|_{L^2(0,T)}
+
\|\mathcal N_{K,y}(P_{\mathcal U_K}p^\ast)
-
P_{\mathcal U_K}p^\ast\|_{L^2(0,T)}.
\end{aligned}
\]
By the contraction property,
\[
\begin{aligned}
\|p_K^\ast-P_{\mathcal U_K}p^\ast\|_{L^2(0,T)}
&\leq
q\,
\|p_K^\ast-P_{\mathcal U_K}p^\ast\|_{L^2(0,T)}
+
\|\mathcal N_{K,y}(P_{\mathcal U_K}p^\ast)
-
P_{\mathcal U_K}p^\ast\|_{L^2(0,T)}.
\end{aligned}
\]
Hence
\[
\begin{aligned}
(1-q)
\|p_K^\ast-P_{\mathcal U_K}p^\ast\|_{L^2(0,T)}
\leq
\|\mathcal N_{K,y}(P_{\mathcal U_K}p^\ast)
-
P_{\mathcal U_K}p^\ast\|_{L^2(0,T)}.
\end{aligned}
\]

By the definition of $\mathcal N_{K,y}$,
\[
\begin{aligned}
\mathcal N_{K,y}(P_{\mathcal U_K}p^\ast)
-
P_{\mathcal U_K}p^\ast
&=
P_{\mathcal U_K}\mathcal R
\left(
y-\Theta_T(P_{\mathcal U_K}p^\ast)
\right).
\end{aligned}
\]
Since $y=\Theta_T(p^\ast)$, we obtain
\[
\mathcal N_{K,y}(P_{\mathcal U_K}p^\ast)
-
P_{\mathcal U_K}p^\ast
=
P_{\mathcal U_K}\mathcal R
\left[
\Theta_T(p^\ast)
-
\Theta_T(P_{\mathcal U_K}p^\ast)
\right].
\]
Therefore,
\[
\begin{aligned}
&
\|\mathcal N_{K,y}(P_{\mathcal U_K}p^\ast)
-
P_{\mathcal U_K}p^\ast\|_{L^2(0,T)}
\leq
\|\mathcal R\|_{\mathcal L(Y_T,\mathcal U)}
\,
\|\Theta_T(p^\ast)
-
\Theta_T(P_{\mathcal U_K}p^\ast)\|_{Y_T}.
\end{aligned}
\]
Since $\Theta_T$ is continuous and
\[
P_{\mathcal U_K}p^\ast
\longrightarrow
p^\ast
\qquad
\text{in }L^2(0,T;\mathbb R),
\]
we have
\[
\|\Theta_T(p^\ast)
-
\Theta_T(P_{\mathcal U_K}p^\ast)\|_{Y_T}
\longrightarrow0.
\]
Consequently,
\[
\|\mathcal N_{K,y}(P_{\mathcal U_K}p^\ast)
-
P_{\mathcal U_K}p^\ast\|_{L^2(0,T)}
\longrightarrow0.
\]
Since $1-q>0$, it follows that
\[
\|p_K^\ast-P_{\mathcal U_K}p^\ast\|_{L^2(0,T)}
\longrightarrow0.
\]
Combining this with
\[
P_{\mathcal U_K}p^\ast
\longrightarrow
p^\ast
\qquad
\text{in }L^2(0,T;\mathbb R),
\]
we conclude that
\[
p_K^\ast
\longrightarrow
p^\ast
\qquad
\text{in }L^2(0,T;\mathbb R).
\]

Finally, by the triangle inequality and \eqref{eq:newton-rate},
\[
\begin{aligned}
\|p_K^{(j)}-p^\ast\|_{L^2(0,T)}
&\leq
\|p_K^{(j)}-p_K^\ast\|_{L^2(0,T)}
+
\|p_K^\ast-p^\ast\|_{L^2(0,T)}
\leq
q^j\rho
+
\|p_K^\ast-p^\ast\|_{L^2(0,T)}.
\end{aligned}
\]
The first term tends to zero as $j\to\infty$, uniformly with respect
to $K$, while the second tends to zero as $K\to\infty$. Hence
\[
\|p_K^{(j)}-p^\ast\|_{L^2(0,T)}
\longrightarrow0
\qquad
\text{as }j,K\to\infty,
\]
which proves \eqref{eq:newton-jK-limit}.
\end{proof}

The previous results establish the local convergence of the modified
Newton iteration around the reference initial state $\varphi_1$.
For the numerical procedure, however, it is natural to allow small
perturbations of the initial condition. We therefore show that the same
fixed right inverse $\mathcal R$, constructed at the reference pair
$(\varphi_1,0)$, still yields a locally convergent modified Newton
iteration for initial data sufficiently close to $\varphi_1$ in
$H^2_{(0)}(0,1;\mathbb C)$.

\begin{proposition}[Modified Newton iteration for nearby initial data]
\label{prop:newton-nearby-u0}
Assume the hypotheses of Theorem~\ref{thm:modified-newton}. For $u_0\in
\mathcal S\cap H^2_{(0)}(0,1;\mathbb C)$, define
\[
\Theta_{T,u_0}:
L^2(0,T;\mathbb R)
\longrightarrow
Y_T
\]
by
\[
\Theta_{T,u_0}(p)
:=
P_{T_{\psi_1(T)}\mathcal S}
u(T;u_0,p),
\]
where $u(\cdot;u_0,p)$ denotes the solution of \eqref{schro} with
initial condition $u(0)=u_0$. At the reference pair $(\varphi_1,0)$, $\Theta_{T,\varphi_1}(0)=0$, and $d_p\Theta_{T,\varphi_1}(0)=L$. There exist $\delta>0$, $\rho>0$, and $q\in(0,1)$ such that, for every $u_0\in
\mathcal S\cap H^2_{(0)}(0,1;\mathbb C)$
satisfying $\|u_0-\varphi_1\|_{H^2_{(0)}}<\delta$,
the modified Newton iteration
\begin{equation}
\label{eq:newton-u0}
p^{(0)}(u_0)=0,
\qquad
p^{(j+1)}(u_0)
=
p^{(j)}(u_0)
-
\mathcal R
\Theta_{T,u_0}
\bigl(p^{(j)}(u_0)\bigr),
\qquad
j\geq0,
\end{equation}
is well defined and satisfies
\[
p^{(j)}(u_0)\in\mathcal U,
\qquad
\|p^{(j)}(u_0)\|_{L^2(0,T)}
\leq\rho,
\qquad
j\geq0.
\]
Moreover, the sequence $\{p^{(j)}(u_0)\}_{j\geq0}$ converges in
$L^2(0,T;\mathbb R)$ to a control
\[
p^\ast(u_0)\in\mathcal U,
\qquad
\|p^\ast(u_0)\|_{L^2(0,T)}
\leq\rho,
\]
such that
\begin{equation}
\label{eq:target-u0}
\Theta_{T,u_0}
\bigl(p^\ast(u_0)\bigr)
=
0.
\end{equation}
The convergence is geometric:
\[
\|p^{(j)}(u_0)-p^\ast(u_0)\|_{L^2(0,T)}
\leq
q^j\rho,
\qquad
j\geq0,
\]
with the same contraction constant $q$ for every initial datum
satisfying the above smallness condition.
\end{proposition}
\begin{proof}
We first record the dependence of the end-point map on the initial
condition. By Proposition~\ref{prop:wellposedness} and the corresponding
continuous-dependence estimates for the mild solution, the map
\[
(u_0,p)
\longmapsto
u(\cdot;u_0,p)
\]
is continuous from a neighbourhood of $(\varphi_1,0)$ in
$H^2_{(0)}(0,1;\mathbb C)
\times
L^2(0,T;\mathbb R)$
into $C\bigl([0,T];H^2_{(0)}(0,1;\mathbb C)\bigr)$.
Moreover, the differential of $\Theta_{T,u_0}$ with respect to the
control variable is given by
\[
d_p\Theta_{T,u_0}(p)\cdot h
=
P_{T_{\psi_1(T)}\mathcal S}U(T),
\]
where, for $h\in L^2(0,T;\mathbb R)$, $U$ is the unique mild solution
of the linearized equation
\[
\begin{cases}
i\partial_t U
=
AU-p(t)\mu U-h(t)\mu u(t;u_0,p),
\\
U(0)=0.
\end{cases}
\]

We claim that
\[
(u_0,p)
\longmapsto
d_p\Theta_{T,u_0}(p)
\]
is continuous, in a neighbourhood of $(\varphi_1,0)$, with values in 
$\mathcal L\bigl(
L^2(0,T;\mathbb R),Y_T
\bigr)$.
Indeed, let $(u_0,p)$ and $(\widetilde u_0,\widetilde p)$ be close to
$(\varphi_1,0)$, and denote by $u$ and $\widetilde u$ the corresponding
solutions. For a fixed
$h\in L^2(0,T;\mathbb R)$, let $U$ and $\widetilde U$ be the
corresponding solutions of the linearized equations. Then $W:=U-\widetilde U$
satisfies
\[
\begin{cases}
i\partial_t W
=
AW-p(t)\mu W
-\bigl(p(t)-\widetilde p(t)\bigr)\mu\widetilde U
-h(t)\mu\bigl(u-\widetilde u\bigr),
\\
W(0)=0.
\end{cases}
\]
The well-posedness estimate applied to this equation, together with
the uniform bounds for $u$, $\widetilde u$, and $\widetilde U$ in a
sufficiently small neighbourhood of $(\varphi_1,0)$, yields
\[
\|W\|_{C([0,T];H^2_{(0)})}
\leq
C
\left(
\|p-\widetilde p\|_{L^2(0,T)}
+
\|u_0-\widetilde u_0\|_{H^2_{(0)}}
\right)
\|h\|_{L^2(0,T)},
\]
where $C>0$ is uniform in that neighbourhood. Consequently,
\[
\begin{aligned}
&
\left\|
d_p\Theta_{T,u_0}(p)
-
d_p\Theta_{T,\widetilde u_0}(\widetilde p)
\right\|_
{\mathcal L(L^2(0,T;\mathbb R),Y_T)}
\leq
C
\left(
\|p-\widetilde p\|_{L^2(0,T)}
+
\|u_0-\widetilde u_0\|_{H^2_{(0)}}
\right).
\end{aligned}
\]
In particular, $d_p\Theta_{T,\varphi_1}(0)=L$.

For a fixed initial condition $u_0$, define
\[
\mathcal N_{u_0}(p)
:=
p-\mathcal R\Theta_{T,u_0}(p),
\qquad
p\in\mathcal U.
\]
Since $\Theta_{T,u_0}$ is of class $C^1$ with respect to $p$,
the map $\mathcal N_{u_0}$ is also of class $C^1$. For
$h\in\mathcal U$, using \eqref{eq:left-inverse-U}, we have
$\mathcal RLh=h$,
and therefore
\[
\begin{aligned}
d\mathcal N_{u_0}(p)h
=
h-
\mathcal R\,d_p\Theta_{T,u_0}(p)h
=
\mathcal RLh
-
\mathcal R\,d_p\Theta_{T,u_0}(p)h
=
\mathcal R
\left(
L-d_p\Theta_{T,u_0}(p)
\right)h.
\end{aligned}
\]
Hence
\[
\|d\mathcal N_{u_0}(p)\|_{\mathcal L(\mathcal U)}
\leq
\|\mathcal R\|_{\mathcal L(Y_T,\mathcal U)}
\,
\left\|
L-d_p\Theta_{T,u_0}(p)
\right\|_
{\mathcal L(L^2(0,T;\mathbb R),Y_T)}.
\]
By the continuity established above, there exist
$\delta>0$, $\rho>0$, and $q\in(0,1)$ such that
\[
\sup_{\substack{
\|u_0-\varphi_1\|_{H^2_{(0)}}<\delta\\
p\in\mathcal U,\,
\|p\|_{L^2(0,T)}\leq\rho}}
\|d\mathcal N_{u_0}(p)\|_{\mathcal L(\mathcal U)}
\leq q.
\]

We next control the value of $\mathcal N_{u_0}$ at the origin. Since
the control vanishes when $p=0$,
\[
u(T;u_0,0)=e^{-iAT}u_0.
\]
Moreover,
\[
e^{-iAT}\varphi_1=\psi_1(T)
\]
and
\[
P_{T_{\psi_1(T)}\mathcal S}\psi_1(T)=0.
\]
Therefore,
\[
\begin{aligned}
\Theta_{T,u_0}(0)
=
P_{T_{\psi_1(T)}\mathcal S}
e^{-iAT}u_0
=
P_{T_{\psi_1(T)}\mathcal S}
e^{-iAT}(u_0-\varphi_1).
\end{aligned}
\]
Since $e^{-iAT}$ is bounded on $H^2_{(0)}$ and
$P_{T_{\psi_1(T)}\mathcal S}$ is bounded on $H^2_{(0)}$, there exists
$C_T>0$ such that
\[
\|\Theta_{T,u_0}(0)\|_{Y_T}
\leq
C_T
\|u_0-\varphi_1\|_{H^2_{(0)}}.
\]
Consequently,
\[
\|\mathcal R\Theta_{T,u_0}(0)\|_{L^2(0,T)}
\leq
C_T
\|\mathcal R\|_{\mathcal L(Y_T,\mathcal U)}
\|u_0-\varphi_1\|_{H^2_{(0)}}.
\]
After decreasing $\delta$ if necessary, we may therefore assume that
\[
\|\mathcal R\Theta_{T,u_0}(0)\|_{L^2(0,T)}
\leq
(1-q)\rho
\]
whenever $\|u_0-\varphi_1\|_{H^2_{(0)}}<\delta$.  Since
\[
\mathcal N_{u_0}(0)
=
-\mathcal R\Theta_{T,u_0}(0),
\]
let
\[
p\in\overline B_{\mathcal U}(0,\rho).
\]
The ball $\overline B_{\mathcal U}(0,\rho)$ is convex, and the bound
on $d\mathcal N_{u_0}$ implies
\[
\|\mathcal N_{u_0}(p)-\mathcal N_{u_0}(0)\|_{L^2(0,T)}
\leq
q\|p\|_{L^2(0,T)}.
\]
Hence, as done in the previous result, we get
\[
\begin{aligned}
\|\mathcal N_{u_0}(p)\|_{L^2(0,T)}
&\leq
\|\mathcal N_{u_0}(p)-\mathcal N_{u_0}(0)\|_{L^2(0,T)}
+
\|\mathcal N_{u_0}(0)\|_{L^2(0,T)}
\\
&\leq
q\|p\|_{L^2(0,T)}
+
\|\mathcal R\Theta_{T,u_0}(0)\|_{L^2(0,T)}
\\
&\leq
q\rho+(1-q)\rho=\rho.
\end{aligned}
\]
Thus,
\[
\mathcal N_{u_0}
\left(
\overline B_{\mathcal U}(0,\rho)
\right)
\subset
\overline B_{\mathcal U}(0,\rho).
\]

Similarly, for every
$p_1,p_2\in\overline B_{\mathcal U}(0,\rho)$,
\[
\|\mathcal N_{u_0}(p_1)-\mathcal N_{u_0}(p_2)\|_{L^2(0,T)}
\leq
q
\|p_1-p_2\|_{L^2(0,T)}.
\]
Therefore, $\mathcal N_{u_0}$ is a contraction on the complete metric
space $\overline B_{\mathcal U}(0,\rho)$.

By the Banach fixed-point theorem, there exists a unique $p^\ast(u_0)
\in
\overline B_{\mathcal U}(0,\rho)$
such that
\[
p^\ast(u_0)
=
\mathcal N_{u_0}\bigl(p^\ast(u_0)\bigr).
\]
Equivalently,
\[
\mathcal R
\Theta_{T,u_0}\bigl(p^\ast(u_0)\bigr)
=
0.
\]
Applying $L$ and using \eqref{eq:right-inverse}, we obtain
\[
\begin{aligned}
\Theta_{T,u_0}\bigl(p^\ast(u_0)\bigr)
=
L\mathcal R
\Theta_{T,u_0}\bigl(p^\ast(u_0)\bigr)
=
0.
\end{aligned}
\]
This proves \eqref{eq:target-u0}.

Finally, the iteration \eqref{eq:newton-u0} can be written as
\[
p^{(j+1)}(u_0)
=
\mathcal N_{u_0}
\bigl(p^{(j)}(u_0)\bigr).
\]
Since $\mathcal N_{u_0}$ is a contraction with constant $q$,
\[
\begin{aligned}
\|p^{(j)}(u_0)-p^\ast(u_0)\|_{L^2(0,T)}
\leq
q^j
\|p^{(0)}(u_0)-p^\ast(u_0)\|_{L^2(0,T)}
\leq
q^j\rho.
\end{aligned}
\]
Thus,
\[
p^{(j)}(u_0)
\longrightarrow
p^\ast(u_0)
\qquad
\text{in }L^2(0,T;\mathbb R),
\]
with geometric rate uniform for
$\|u_0-\varphi_1\|_{H^2_{(0)}}<\delta$.
\end{proof}

The previous proposition extends the continuous modified Newton
iteration to initial data close to the reference state $\varphi_1$.
Combining this stability property with the uniform truncation argument
of Theorem~\ref{thm:modified-newton-truncated}, we obtain the
corresponding convergence of the truncated controls.

\begin{corollary}[Truncated convergence for nearby initial data]
Let $\delta>0$, $\rho>0$, and $q\in(0,1)$ be as in
Proposition~\ref{prop:newton-nearby-u0}. For every $u_0\in
\mathcal S\cap H^2_{(0)}(0,1;\mathbb C)$ satisfying $\|u_0-\varphi_1\|_{H^2_{(0)}}<\delta$
and every $K\geq1$, consider the truncated modified Newton
iteration
\begin{equation}
\label{eq:newton-u0-K}
p_K^{(0)}(u_0)=0,
\qquad
p_K^{(j+1)}(u_0)
=
p_K^{(j)}(u_0)
-
\mathcal R_K
\Theta_{T,u_0}
\bigl(p_K^{(j)}(u_0)\bigr),
\qquad j\geq0.
\end{equation}
Then, for every $K\geq1$, the sequence
$\{p_K^{(j)}(u_0)\}_{j\geq0}$ converges in
$L^2(0,T;\mathbb R)$ to a unique fixed point
\[
p_K^\ast(u_0)
\in
\overline B_{\mathcal U_K}(0,\rho).
\]
Moreover,
\[
\|p_K^{(j)}(u_0)-p_K^\ast(u_0)\|_{L^2(0,T)}
\leq
q^j\rho,
\qquad j\geq0,
\]
where $q\in(0,1)$ is independent of $K$, and
\begin{equation}
\label{eq:u0-K-convergence}
p_K^\ast(u_0)
\longrightarrow
p^\ast(u_0)
\qquad
\text{in }L^2(0,T;\mathbb R)
\end{equation}
as $K\to\infty$, where $p^\ast(u_0)$ is the control obtained in
Proposition~\ref{prop:newton-nearby-u0}.
\end{corollary}

\begin{proof}
For fixed $u_0$ and $K\geq1$, define
\[
\mathcal N_{K,u_0}(p)
:=
p-\mathcal R_K\Theta_{T,u_0}(p),
\qquad
p\in\mathcal U_K.
\]
Since $\mathcal R_K=P_{\mathcal U_K}\mathcal R$,
for $h\in\mathcal U_K\subset\mathcal U$, using
\eqref{eq:left-inverse-U}, we obtain
\[
P_{\mathcal U_K}\mathcal RLh
=
P_{\mathcal U_K}h
=
h.
\]
Therefore,
\[
\begin{aligned}
d\mathcal N_{K,u_0}(p)h
=
h-
P_{\mathcal U_K}\mathcal R
d_p\Theta_{T,u_0}(p)h
=
P_{\mathcal U_K}\mathcal R
\left(
L-d_p\Theta_{T,u_0}(p)
\right)h.
\end{aligned}
\]
Since $P_{\mathcal U_K}$ is an orthogonal projection,
\[
\|P_{\mathcal U_K}\|_{\mathcal L(L^2(0,T;\mathbb R))}
\leq1.
\]
Hence
\[
\|d\mathcal N_{K,u_0}(p)\|_{\mathcal L(\mathcal U_K)}
\leq
\|\mathcal R\|_{\mathcal L(Y_T,\mathcal U)}
\left\|
L-d_p\Theta_{T,u_0}(p)
\right\|_
{\mathcal L(L^2(0,T;\mathbb R),Y_T)}.
\]
By the choice of $\delta$, $\rho$, and $q$ in
Proposition~\ref{prop:newton-nearby-u0},
\[
\sup_{\substack{
\|u_0-\varphi_1\|_{H^2_{(0)}}<\delta\\
p\in\mathcal U_K,\,
\|p\|_{L^2(0,T)}\leq\rho}}
\|d\mathcal N_{K,u_0}(p)\|_{\mathcal L(\mathcal U_K)}
\leq q<1,
\]
uniformly with respect to $K$.

Moreover,
\[
\mathcal N_{K,u_0}(0)
=
-
P_{\mathcal U_K}\mathcal R
\Theta_{T,u_0}(0),
\]
and therefore
\[
\|\mathcal N_{K,u_0}(0)\|_{L^2(0,T)}
\leq
\|\mathcal R\Theta_{T,u_0}(0)\|_{L^2(0,T)}
\leq
(1-q)\rho.
\]
Exactly as in the proof of
Proposition~\ref{prop:newton-nearby-u0}, it follows that
$\mathcal N_{K,u_0}$ maps $\overline B_{\mathcal U_K}(0,\rho)$
into itself and is a contraction there with contraction constant
$q$, independently of $K$. Hence the Banach fixed-point theorem yields a unique
\[
p_K^\ast(u_0)
\in
\overline B_{\mathcal U_K}(0,\rho),
\]
and the iterates defined by \eqref{eq:newton-u0-K} satisfy
\[
\|p_K^{(j)}(u_0)-p_K^\ast(u_0)\|_{L^2(0,T)}
\leq
q^j\rho.
\]

It remains to prove \eqref{eq:u0-K-convergence}. Since
$p^\ast(u_0)\in\mathcal U$, we have
\[
P_{\mathcal U_K}p^\ast(u_0)
\longrightarrow
p^\ast(u_0)
\qquad
\text{in }L^2(0,T;\mathbb R).
\]
Furthermore,
\[
\|P_{\mathcal U_K}p^\ast(u_0)\|_{L^2(0,T)}
\leq
\|p^\ast(u_0)\|_{L^2(0,T)}
\leq
\rho,
\]
so that
\[
P_{\mathcal U_K}p^\ast(u_0)
\in
\overline B_{\mathcal U_K}(0,\rho).
\]

Using the fixed-point identity for $p_K^\ast(u_0)$ and the
contraction property of $\mathcal N_{K,u_0}$, we obtain
\[
\begin{aligned}
\|p_K^\ast(u_0)
-
P_{\mathcal U_K}p^\ast(u_0)\|_{L^2(0,T)}
\leq
&q
\|p_K^\ast(u_0)
-
P_{\mathcal U_K}p^\ast(u_0)\|_{L^2(0,T)}
\\
&+
\|\mathcal N_{K,u_0}
(P_{\mathcal U_K}p^\ast(u_0))
-
P_{\mathcal U_K}p^\ast(u_0)\|_{L^2(0,T)}.
\end{aligned}
\]
Since $\Theta_{T,u_0}\bigl(p^\ast(u_0)\bigr)=0,$ we have
\[
\begin{aligned}
&
\mathcal N_{K,u_0}
(P_{\mathcal U_K}p^\ast(u_0))
-
P_{\mathcal U_K}p^\ast(u_0)
=
P_{\mathcal U_K}\mathcal R
\left[
\Theta_{T,u_0}\bigl(p^\ast(u_0)\bigr)
-
\Theta_{T,u_0}
\bigl(P_{\mathcal U_K}p^\ast(u_0)\bigr)
\right].
\end{aligned}
\]
Consequently,
\[
\begin{aligned}
&(1-q)
\|p_K^\ast(u_0)
-
P_{\mathcal U_K}p^\ast(u_0)\|_{L^2(0,T)}
\leq
\|\mathcal R\|_{\mathcal L(Y_T,\mathcal U)}
\left\|
\Theta_{T,u_0}\bigl(p^\ast(u_0)\bigr)
-
\Theta_{T,u_0}
\bigl(P_{\mathcal U_K}p^\ast(u_0)\bigr)
\right\|_{Y_T}.
\end{aligned}
\]
Since $\Theta_{T,u_0}$ is continuous and
\[
P_{\mathcal U_K}p^\ast(u_0)
\longrightarrow
p^\ast(u_0)
\qquad
\text{in }L^2(0,T;\mathbb R),
\]
the right-hand side tends to zero. Therefore,
\[
\|p_K^\ast(u_0)
-
P_{\mathcal U_K}p^\ast(u_0)\|_{L^2(0,T)}
\longrightarrow0.
\]
Together with
\[
P_{\mathcal U_K}p^\ast(u_0)
\longrightarrow
p^\ast(u_0),
\]
this proves
\eqref{eq:u0-K-convergence}.
\end{proof}

The preceding results show that the modified Newton procedure is stable
with respect to both the truncation of the moment problem and small
perturbations of the initial state. 
This provides the analytical basis
for the Galerkin-moment control procedure considered below.

\subsection{Galerkin approximation of the end-point map}

The modified Newton iteration used in the numerical scheme does not
evaluate the exact end-point map $\Theta_{T,u_0}$, but rather an
approximation obtained by replacing the Schr\"odinger dynamics with its
spectral Galerkin approximation. For $N\geq1$, define
\begin{equation}
\label{eq:ThetaN}
\Theta_{T,u_0}^N(p)
:=
P_{T_{\psi_1(T)}\mathcal S}
u^N(T;u_0,p),
\end{equation}
where $u^N(\cdot;u_0,p)$ denotes the Galerkin solution associated with
the control $p$ and the initial condition $u^N(0)=P_Nu_0$. Since $u^N(T;u_0,p)\in V_N\subset H^2_{(0)}(0,1;\mathbb C)$, we have
\[
\Theta_{T,u_0}^N:
L^2(0,T;\mathbb R)
\longrightarrow
Y_T.
\]
Thus, $\Theta_{T,u_0}^N$ is the Galerkin approximation of the exact
end-point map
\[
\Theta_{T,u_0}(p)
=
P_{T_{\psi_1(T)}\mathcal S}
u(T;u_0,p).
\]

We first establish the consistency of this approximation. In view of
the truncated modified Newton iteration, it is sufficient at this stage
to work on a fixed moment space $\mathcal U_K$. The result below shows
that, uniformly on bounded subsets of $\mathcal U_K$, both the
end-point map and its differential with respect to the control are
consistently approximated as $N\to\infty$.

\begin{lemma}[Consistency of the Galerkin end-point map]
\label{lem:endpoint-galerkin}
Let $u_0$ satisfy the assumptions of
Proposition~\ref{prop:newton-nearby-u0}, and let $K\geq1$ be
fixed. Then, for every $R>0$,
\begin{equation}
\label{eq:endpoint-consistency}
\sup_{\substack{
p\in\mathcal U_K\\
\|p\|_{L^2(0,T)}\leq R
}}
\left\|
\mathcal R_K
\left(
\Theta_{T,u_0}^N(p)
-
\Theta_{T,u_0}(p)
\right)
\right\|_{L^2(0,T)}
\longrightarrow0, \text{as } N\to\infty.
\end{equation}
 Moreover,
\begin{equation}
\label{eq:endpoint-derivative-consistency}
\sup_{\substack{
p\in\mathcal U_K\\
\|p\|_{L^2(0,T)}\leq R
}}
\left\|
\left.
\mathcal R_K
\left(
d_p\Theta_{T,u_0}^N(p)
-
d_p\Theta_{T,u_0}(p)
\right)
\right|_{\mathcal U_K}
\right\|_{\mathcal L(\mathcal U_K)}
\longrightarrow0, \text{as } N\to\infty.
\end{equation}
\end{lemma}

\begin{proof}
Let $R>0$ be fixed. By Proposition~\ref{prop:wellposedness}, uniformly for $p\in\mathcal U_K$, with
$\|p\|_{L^2(0,T)}\leq R$,
we have
\[
\|u(\cdot;u_0,p)\|_{C([0,T];H^2_{(0)})}
\leq
C_R\|u_0\|_{H^2_{(0)}},
\]
where $C_R>0$ is independent of $p$ and $N$. Moreover,
\[
\|p\|_{L^1(0,T)}
\leq
\sqrt{T}\,
\|p\|_{L^2(0,T)}
\leq
\sqrt{T}\,R.
\]
Hence, by Theorem~\ref{thm:galerkin-conv}, there exists
$C_R'>0$, independent of $p$ and $N$, such that
\[
\sup_{\substack{
p\in\mathcal U_K\\
\|p\|_{L^2(0,T)}\leq R}}
\|u^N(\cdot;u_0,p)-u(\cdot;u_0,p)\|_{C([0,T];L^2(0,1))}
\leq
\frac{C_R'}{\lambda_{N+1}}
\|u_0\|_{H^2_{(0)}}.
\]
In particular,
\[
\sup_{\substack{
p\in\mathcal U_K\\
\|p\|_{L^2(0,T)}\leq R}}
\|u^N(T;u_0,p)-u(T;u_0,p)\|_{L^2(0,1)}
\longrightarrow0, \quad \text{as } N\to\infty.
\]

Since $P_{T_{\psi_1(T)}\mathcal S}$ is the orthogonal projection onto
$T_{\psi_1(T)}\mathcal S$ in the underlying real Hilbert structure of
$L^2(0,1;\mathbb C)$, it is bounded on $L^2(0,1;\mathbb C)$. Therefore,
\[
\sup_{\substack{
p\in\mathcal U_K\\
\|p\|_{L^2(0,T)}\leq R}}
\|
\Theta_{T,u_0}^N(p)-\Theta_{T,u_0}(p)
\|_{L^2(0,1)}
\longrightarrow0.
\]

We next record an estimate for $\mathcal R_K$ that will be used in
both parts of the proof. Let $y\in Y_T$. Since $L\mathcal Ry=y$, the modal representation of $L$ gives
\[
\int_0^T
\mathcal Ry(t)e^{i\omega_k t}\,dt
=
\frac{\langle y,\varphi_k\rangle}
{i e^{-i\lambda_kT}b_k},
\qquad k\geq1,
\]
where $b_k=\langle\mu\varphi_1,\varphi_k\rangle
\neq0$. By Proposition~\ref{prop:moment-correction-convergence},
\[
\mathcal R_Ky
=
P_{\mathcal U_K}\mathcal Ry
\]
is the unique truncated moment correction associated with the first
$K$ moment equations. Hence
\[
\int_0^T
\mathcal R_Ky(t)e^{i\omega_k t}\,dt
=
\frac{\langle y,\varphi_k\rangle}
{i e^{-i\lambda_kT}b_k},
\qquad
1\leq k\leq K.
\]
Since $\mathcal U_K$ is finite-dimensional and the homogeneous
truncated moment problem has only the zero solution, the corresponding
finite-dimensional moment operator has a bounded inverse on its range.
Consequently, there exists a constant $C_K>0$ such that
\begin{equation}\label{eq:RK-L2-bound}
\|\mathcal R_Ky\|_{L^2(0,T)}
\leq
C_K\|y\|_{L^2(0,1)},
\qquad
y\in Y_T.
\end{equation}
Here we have also used
\[
|\langle y,\varphi_k\rangle|
\leq
\|y\|_{L^2(0,1)},
\qquad
1\leq k\leq K.
\]

Applying \eqref{eq:RK-L2-bound} to
\[
y=
\Theta_{T,u_0}^N(p)-\Theta_{T,u_0}(p),
\]
we obtain
\[
\begin{aligned}
\sup_{\substack{
p\in\mathcal U_K
\|p\|_{L^2(0,T)}\leq R}}
\left\|
\mathcal R_K
\left(
\Theta_{T,u_0}^N(p)-\Theta_{T,u_0}(p)
\right)
\right\|_{L^2(0,T)}
\leq
C_K
\sup_{\substack{
p\in\mathcal U_K\\
\|p\|_{L^2(0,T)}\leq R}}
\|
\Theta_{T,u_0}^N(p)-\Theta_{T,u_0}(p)
\|_{L^2(0,1)}.
\end{aligned}
\]
The right-hand side tends to zero as $N\to\infty$, which proves
\eqref{eq:endpoint-consistency}.

We now turn to the differentials. Let $p,q\in\mathcal U_K$, with $\|p\|_{L^2(0,T)}\leq R$. The differential of the exact end-point map is given by
\[
d_p\Theta_{T,u_0}(p)\cdot q
=
P_{T_{\psi_1(T)}\mathcal S}U(T;p,q),
\]
where $U=U(\cdot;p,q)$ is the mild solution of
\[
\begin{cases}
i\partial_tU
=
AU-p(t)\mu U-q(t)\mu u(t;u_0,p),
\\
U(0)=0.
\end{cases}
\]
Similarly,
\[
d_p\Theta_{T,u_0}^N(p)\cdot q
=
P_{T_{\psi_1(T)}\mathcal S}U^N(T;p,q),
\]
where $U^N=U^N(\cdot;p,q)\in V_N$ satisfies
\[
\begin{cases}
i\partial_tU^N
=
AU^N-p(t)B_NU^N
-q(t)P_N\bigl(\mu u^N(t;u_0,p)\bigr),
\\
U^N(0)=0.
\end{cases}
\]
For $\|q\|_{L^2(0,T)}\leq1$, the source term in the equation for $U$ satisfies
\[
\|q\,\mu\,u(\cdot;u_0,p)\|_
{L^2(0,T;H^2\cap H^1_{(0)})}
\leq
C_\mu
\|q\|_{L^2(0,T)}
\|u(\cdot;u_0,p)\|_{C([0,T];H^2_{(0)})}.
\]
Using the uniform estimate for $u$ obtained above and the
well-posedness estimate for the corresponding nonhomogeneous equation,
together with the same subdivision argument used for controls bounded
in $L^2(0,T)$, there exists a constant $C_R''>0$ such that
\[
\sup_{\substack{
p\in\mathcal U_K,\,
\|p\|_{L^2(0,T)}\leq R\\
q\in\mathcal U_K,\,
\|q\|_{L^2(0,T)}\leq1}}
\|U(\cdot;p,q)\|_{C([0,T];H^2_{(0)})}
\leq
C_R''.
\]

Set $W:=Q_NU$  and $\vartheta:=P_NU-U^N.$ Then
\[
U-U^N=W+\vartheta,
\qquad
\vartheta(0)=0.
\]
Projecting the equation for $U$ onto $V_N$ and subtracting the
equation for $U^N$, we obtain
\[
\begin{aligned}
i\partial_t\vartheta
&=
A\vartheta
-p(t)B_N\vartheta
-p(t)P_N(\mu W)
-q(t)P_N
\left(
\mu
\bigl(
u(\cdot;u_0,p)-u^N(\cdot;u_0,p)
\bigr)
\right).
\end{aligned}
\]
Arguing as in the proof of Theorem~\ref{thm:galerkin-conv}, the
self-adjoint homogeneous part does not contribute to the growth of the
$L^2$ norm, and therefore
\[
\begin{aligned}
\|\vartheta(t)\|_{L^2(0,1)}
&\leq
\|\mu\|_{L^\infty(0,1)}
\int_0^t
|p(s)|
\|Q_NU(s)\|_{L^2(0,1)}
\,ds
\\
&\quad+
\|\mu\|_{L^\infty(0,1)}
\int_0^t
|q(s)|
\|u(s;u_0,p)-u^N(s;u_0,p)\|_{L^2(0,1)}
\,ds .
\end{aligned}
\]
Hence
\[
\begin{aligned}
\|U-U^N\|_{C([0,T];L^2(0,1))}
&\leq
\left(
1+
\|\mu\|_{L^\infty(0,1)}
\|p\|_{L^1(0,T)}
\right)
\|Q_NU\|_{C([0,T];L^2(0,1))}
\\
&\quad+
\|\mu\|_{L^\infty(0,1)}
\|q\|_{L^1(0,T)}
\|u-u^N\|_{C([0,T];L^2(0,1))}.
\end{aligned}
\]
By Lemma~\ref{lem:tail},
\[
\|Q_NU\|_{C([0,T];L^2(0,1))}
\leq
\frac{1}{\lambda_{N+1}}
\|U\|_{C([0,T];H^2_{(0)})}.
\]
Moreover,
\[
\|p\|_{L^1(0,T)}
\leq
\sqrt{T}\,R,
\qquad
\|q\|_{L^1(0,T)}
\leq
\sqrt{T}.
\]
Together with the uniform bounds established above and the already
proved convergence of $u^N$ to $u$, this yields
\[
\sup_{\substack{
p\in\mathcal U_K,\,
\|p\|_{L^2(0,T)}\leq R\\
q\in\mathcal U_K,\,
\|q\|_{L^2(0,T)}\leq1}}
\|U^N(\cdot;p,q)-U(\cdot;p,q)\|_
{C([0,T];L^2(0,1))}
\longrightarrow0, \quad \text{as } N\to\infty.
\]
Since
\[
\begin{aligned}
\left(
d_p\Theta_{T,u_0}^N(p)
-
d_p\Theta_{T,u_0}(p)
\right)\cdot q
=
P_{T_{\psi_1(T)}\mathcal S}
\bigl(
U^N(T;p,q)-U(T;p,q)
\bigr),
\end{aligned}
\]
the boundedness of $P_{T_{\psi_1(T)}\mathcal S}$ gives
\[
\sup_{\substack{
p\in\mathcal U_K,\,
\|p\|_{L^2(0,T)}\leq R\\
q\in\mathcal U_K,\,
\|q\|_{L^2(0,T)}\leq1}}
\left\|
\left(
d_p\Theta_{T,u_0}^N(p)
-
d_p\Theta_{T,u_0}(p)
\right)\cdot q
\right\|_{L^2(0,1)}
\longrightarrow0.
\]
Finally, applying \eqref{eq:RK-L2-bound}, we obtain
\[
\begin{aligned}
&
\sup_{\substack{
p\in\mathcal U_K\\
\|p\|_{L^2(0,T)}\leq R}}
\left\|
\left.
\mathcal R_K
\left(
d_p\Theta_{T,u_0}^N(p)
-
d_p\Theta_{T,u_0}(p)
\right)
\right|_{\mathcal U_K}
\right\|_{\mathcal L(\mathcal U_K)}
\\
&\qquad\leq
C_K
\sup_{\substack{
p\in\mathcal U_K,\,
\|p\|_{L^2(0,T)}\leq R\\
q\in\mathcal U_K,\,
\|q\|_{L^2(0,T)}\leq1}}
\left\|
\left(
d_p\Theta_{T,u_0}^N(p)
-
d_p\Theta_{T,u_0}(p)
\right)\cdot q
\right\|_{L^2(0,1)}.
\end{aligned}
\]
The right-hand side tends to zero as $N\to\infty$. This proves
\eqref{eq:endpoint-derivative-consistency}.
\end{proof}

We now combine the two approximation procedures introduced above:
the truncation of the moment problem and the spectral Galerkin
approximation of the Schr\"odinger dynamics. Replacing the exact
end-point map $\Theta_{T,u_0}$ in the truncated modified Newton
iteration by its Galerkin approximation $\Theta_{T,u_0}^N$ leads to
the fully approximated control iteration considered in the numerical
scheme.

For $N\geq K$, define
\begin{equation}
\label{eq:newton-NK}
p_{N,K}^{(0)}(u_0)=0,
\qquad
p_{N,K}^{(j+1)}(u_0)
=
p_{N,K}^{(j)}(u_0)
-
\mathcal R_K
\Theta_{T,u_0}^N
\bigl(p_{N,K}^{(j)}(u_0)\bigr),
\qquad j\geq0.
\end{equation}

\begin{theorem}[Convergence of the Galerkin--Newton iteration]
\label{thm:galerkin-newton}
Assume the hypotheses of
Proposition~\ref{prop:newton-nearby-u0}, and let
$\delta>0$ and $\rho>0$ be as in that proposition. Let $u_0\in
\mathcal S\cap H^2_{(0)}(0,1;\mathbb C)$ satisfy
$\|u_0-\varphi_1\|_{H^2_{(0)}}<\delta$.
Then, for every fixed $K\geq1$, there exist
$N_0=N_0(K,u_0)\geq K$ and $\widehat q\in(0,1)$ such that, for
every $N\geq N_0$, the Galerkin--Newton iteration
\eqref{eq:newton-NK} is well defined,
\[
p_{N,K}^{(j)}(u_0)\in\mathcal U_K,
\qquad
\|p_{N,K}^{(j)}(u_0)\|_{L^2(0,T)}
\leq\rho,
\qquad j\geq0,
\]
and converges geometrically in $L^2(0,T;\mathbb R)$ to a unique
fixed point $p_{N,K}^\ast(u_0)
\in
\overline B_{\mathcal U_K}(0,\rho)$.
More precisely,
\[
\|p_{N,K}^{(j)}(u_0)-p_{N,K}^\ast(u_0)\|_{L^2(0,T)}
\leq
\widehat q^{\,j}\rho,
\qquad j\geq0.
\]
Moreover,
\begin{equation}
\label{eq:N-limit-control}
p_{N,K}^\ast(u_0)
\longrightarrow
p_K^\ast(u_0)
\qquad
\text{in }L^2(0,T;\mathbb R), \quad \text{as }N\to\infty,
\end{equation}
where $p_K^\ast(u_0)$ is the fixed point of the
truncated modified Newton iteration \eqref{eq:newton-u0-K}. Consequently, by \eqref{eq:u0-K-convergence},
\begin{equation}
\label{eq:N-K-limit-control}
\lim_{K\to\infty}
\left(
\lim_{N\to\infty}
p_{N,K}^\ast(u_0)
\right)
=
p^\ast(u_0)
\qquad
\text{in }L^2(0,T;\mathbb R).
\end{equation}
\end{theorem}
\begin{proof}
Fix $K\geq1$ and define
\[
\mathcal N_{N,K,u_0}(p)
:=
p-\mathcal R_K\Theta_{T,u_0}^N(p),
\qquad
p\in\mathcal U_K.
\]
We also recall the exact truncated map
\[
\mathcal N_{K,u_0}(p)
:=
p-\mathcal R_K\Theta_{T,u_0}(p),
\qquad
p\in\mathcal U_K.
\]
By the truncated convergence result for nearby initial data,
there exist $\rho>0$ and $q\in(0,1)$ such that
$\mathcal N_{K,u_0}$ is a contraction on 
$\overline B_{\mathcal U_K}(0,\rho)$
with contraction constant $q$. Moreover, these constants may be
chosen independently of $K$.

We first introduce a strict margin in the invariance of the ball.
Since
\[
\mathcal R\Theta_{T,u_0}(0)
\longrightarrow0
\qquad
\text{in }L^2(0,T;\mathbb R)
\]
as
\[
u_0\longrightarrow\varphi_1
\qquad
\text{in }H^2_{(0)}(0,1;\mathbb C),
\]
we may decrease, if necessary, the constant $\delta$ defining the
neighbourhood of $\varphi_1$ so that
\[
\|\mathcal R\Theta_{T,u_0}(0)\|_{L^2(0,T)}
\leq
\frac{1-q}{2}\rho.
\]
Since
\[
\mathcal R_K
=
P_{\mathcal U_K}\mathcal R
\]
and $P_{\mathcal U_K}$ is an orthogonal projection, we also have
\[
\|\mathcal R_K\Theta_{T,u_0}(0)\|_{L^2(0,T)}
\leq
\frac{1-q}{2}\rho.
\]

Hence, for every $p\in\overline B_{\mathcal U_K}(0,\rho)$,
the contraction estimate gives
\[
\begin{aligned}
\|\mathcal N_{K,u_0}(p)\|_{L^2(0,T)}
&\leq
\|\mathcal N_{K,u_0}(p)
-\mathcal N_{K,u_0}(0)\|_{L^2(0,T)}
+
\|\mathcal N_{K,u_0}(0)\|_{L^2(0,T)}
\\
&\leq
q\|p\|_{L^2(0,T)}
+
\|\mathcal R_K\Theta_{T,u_0}(0)\|_{L^2(0,T)}
\\
&\leq
q\rho+\frac{1-q}{2}\rho=
\frac{1+q}{2}\rho.
\end{aligned}
\]
Set
\[
\varepsilon
:=
\frac{1-q}{2}\rho>0.
\]
Since
\[
\rho-\varepsilon
=
\frac{1+q}{2}\rho,
\]
we obtain
\[
\mathcal N_{K,u_0}
\left(
\overline B_{\mathcal U_K}(0,\rho)
\right)
\subset
\overline B_{\mathcal U_K}(0,\rho-\varepsilon).
\]

We now compare $\mathcal N_{N,K,u_0}$ with
$\mathcal N_{K,u_0}$. For every $p\in\mathcal U_K$,
\[
\mathcal N_{N,K,u_0}(p)
-
\mathcal N_{K,u_0}(p)
=
-\mathcal R_K
\left(
\Theta_{T,u_0}^N(p)
-
\Theta_{T,u_0}(p)
\right).
\]
Therefore, by \eqref{eq:endpoint-consistency},
\[
\sup_{\substack{
p\in\mathcal U_K\\
\|p\|_{L^2(0,T)}\leq\rho
}}
\|
\mathcal N_{N,K,u_0}(p)
-
\mathcal N_{K,u_0}(p)
\|_{L^2(0,T)}
\longrightarrow0, \quad \text{as }N\to\infty.
\]
Consequently, there exists $N_1=N_1(K,u_0)$ such that, for every
$N\geq N_1$,
\[
\sup_{\substack{
p\in\mathcal U_K\\
\|p\|_{L^2(0,T)}\leq\rho
}}
\|
\mathcal N_{N,K,u_0}(p)
-
\mathcal N_{K,u_0}(p)
\|_{L^2(0,T)}
\leq
\varepsilon.
\]
Thus, for
$p\in\overline B_{\mathcal U_K}(0,\rho)$,
\[
\begin{aligned}
\|\mathcal N_{N,K,u_0}(p)\|_{L^2(0,T)}
\leq
\|\mathcal N_{K,u_0}(p)\|_{L^2(0,T)}
+
\|\mathcal N_{N,K,u_0}(p)
-
\mathcal N_{K,u_0}(p)\|_{L^2(0,T)}
\leq
(\rho-\varepsilon)+\varepsilon=
\rho.
\end{aligned}
\]
Hence
\[
\mathcal N_{N,K,u_0}
\left(
\overline B_{\mathcal U_K}(0,\rho)
\right)
\subset
\overline B_{\mathcal U_K}(0,\rho)
\]
for every $N\geq N_1$.

We next establish the contraction property. For
$p,h\in\mathcal U_K$,
\[
d\mathcal N_{N,K,u_0}(p)h
=
h-
\mathcal R_K
d_p\Theta_{T,u_0}^N(p)h,
\]
whereas
\[
d\mathcal N_{K,u_0}(p)h
=
h-
\mathcal R_K
d_p\Theta_{T,u_0}(p)h.
\]
Hence
\[
d\mathcal N_{N,K,u_0}(p)
-
d\mathcal N_{K,u_0}(p)
=
-
\left.
\mathcal R_K
\left(
d_p\Theta_{T,u_0}^N(p)
-
d_p\Theta_{T,u_0}(p)
\right)
\right|_{\mathcal U_K}.
\]
By \eqref{eq:endpoint-derivative-consistency},
\[
\sup_{\substack{
p\in\mathcal U_K\\
\|p\|_{L^2(0,T)}\leq\rho
}}
\|
d\mathcal N_{N,K,u_0}(p)
-
d\mathcal N_{K,u_0}(p)
\|_{\mathcal L(\mathcal U_K)}
\longrightarrow0, \quad \text{as }N\to\infty.
\]
Since
\[
\sup_{\substack{
p\in\mathcal U_K\\
\|p\|_{L^2(0,T)}\leq\rho
}}
\|d\mathcal N_{K,u_0}(p)\|_{\mathcal L(\mathcal U_K)}
\leq q,
\]
there exists $N_2=N_2(K,u_0)$ such that, for every
$N\geq N_2$,
\[
\sup_{\substack{
p\in\mathcal U_K\\
\|p\|_{L^2(0,T)}\leq\rho
}}
\|d\mathcal N_{N,K,u_0}(p)\|_{\mathcal L(\mathcal U_K)}
\leq
\widehat q,
\]
where
\[
\widehat q
:=
\frac{1+q}{2}
<1.
\]
Since the ball
$\overline B_{\mathcal U_K}(0,\rho)$ is convex, it follows that
\[
\|\mathcal N_{N,K,u_0}(p_1)
-
\mathcal N_{N,K,u_0}(p_2)\|_{L^2(0,T)}
\leq
\widehat q
\|p_1-p_2\|_{L^2(0,T)}
\]
for every
$p_1,p_2\in\overline B_{\mathcal U_K}(0,\rho)$.

Let
\[
N_0
:=
\max\{K,N_1,N_2\}.
\]
For every $N\geq N_0$,
$\mathcal N_{N,K,u_0}$ is therefore a contraction of
$\overline B_{\mathcal U_K}(0,\rho)$ into itself. Since
$\mathcal U_K$ is finite-dimensional, this closed ball is complete.
The Banach fixed-point theorem yields a unique $p_{N,K}^\ast(u_0)
\in
\overline B_{\mathcal U_K}(0,\rho)$
such that
\[
p_{N,K}^\ast(u_0)
=
\mathcal N_{N,K,u_0}
\bigl(p_{N,K}^\ast(u_0)\bigr).
\]

Moreover, the iterates defined by \eqref{eq:newton-NK} satisfy
\[
p_{N,K}^{(j+1)}(u_0)
=
\mathcal N_{N,K,u_0}
\bigl(p_{N,K}^{(j)}(u_0)\bigr).
\]
Hence
\[
\begin{aligned}
\|p_{N,K}^{(j)}(u_0)
-
p_{N,K}^\ast(u_0)\|_{L^2(0,T)}
\leq
\widehat q^{\,j}
\|p_{N,K}^{(0)}(u_0)
-
p_{N,K}^\ast(u_0)\|_{L^2(0,T)}
\leq
\widehat q^{\,j}\rho,
\end{aligned}
\]
which proves the geometric convergence of the Galerkin--Newton
iteration.

We now prove \eqref{eq:N-limit-control}. Recall that $p_K^\ast(u_0)$ is the fixed point of the exact truncated map:
\[
p_K^\ast(u_0)
=
\mathcal N_{K,u_0}
\bigl(p_K^\ast(u_0)\bigr).
\]
Since
\[
p_K^\ast(u_0)
\in
\overline B_{\mathcal U_K}(0,\rho),
\]
we obtain
\[
\begin{aligned}
\|p_{N,K}^\ast(u_0)
-
p_K^\ast(u_0)\|_{L^2(0,T)}
\leq&
\|
\mathcal N_{N,K,u_0}
(p_{N,K}^\ast(u_0))
-
\mathcal N_{N,K,u_0}
(p_K^\ast(u_0))
\|_{L^2(0,T)}
\\
&+
\|
\mathcal N_{N,K,u_0}
(p_K^\ast(u_0))
-
\mathcal N_{K,u_0}
(p_K^\ast(u_0))
\|_{L^2(0,T)}
\\
\leq&
\widehat q
\|p_{N,K}^\ast(u_0)
-
p_K^\ast(u_0)\|_{L^2(0,T)}
\\
&+
\left\|
\mathcal R_K
\left(
\Theta_{T,u_0}^N(p_K^\ast(u_0))
-
\Theta_{T,u_0}(p_K^\ast(u_0))
\right)
\right\|_{L^2(0,T)}.
\end{aligned}
\]
Therefore,
\[
\begin{aligned}
(1-\widehat q)
\|p_{N,K}^\ast(u_0)
-
p_K^\ast(u_0)\|_{L^2(0,T)}
\leq
\left\|
\mathcal R_K
\left(
\Theta_{T,u_0}^N(p_K^\ast(u_0))
-
\Theta_{T,u_0}(p_K^\ast(u_0))
\right)
\right\|_{L^2(0,T)}.
\end{aligned}
\]
By \eqref{eq:endpoint-consistency}, the right-hand side tends to zero
as $N\to\infty$. Since $1-\widehat q>0$, we conclude that
\[
p_{N,K}^\ast(u_0)
\longrightarrow
p_K^\ast(u_0)
\qquad
\text{in }L^2(0,T;\mathbb R)
\]
as $N\to\infty$, which proves \eqref{eq:N-limit-control}.

Finally, by \eqref{eq:u0-K-convergence},
\[
p_K^\ast(u_0)
\longrightarrow
p^\ast(u_0)
\qquad
\text{in }L^2(0,T;\mathbb R)
\]
as $K\to\infty$. Combining this convergence with
\eqref{eq:N-limit-control}, we obtain
\[
\lim_{K\to\infty}
\left(
\lim_{N\to\infty}
p_{N,K}^\ast(u_0)
\right)
=
p^\ast(u_0)
\qquad
\text{in }L^2(0,T;\mathbb R),
\]
which proves \eqref{eq:N-K-limit-control}.
\end{proof}

\begin{corollary}[Convergence of the numerical state]
Let $u_0$ satisfy the assumptions of
Theorem~\ref{thm:galerkin-newton}, and define
\[
u_{N,K}^{(j)}(t;u_0)
:=
u^N\bigl(
t;u_0,p_{N,K}^{(j)}(u_0)
\bigr).
\]
Then
\begin{equation}
\label{eq:full-convergence}
\lim_{K\to\infty}
\left(
\lim_{N\to\infty}
\left(
\lim_{j\to\infty}
\left\|
u_{N,K}^{(j)}(\cdot;u_0)
-
u(\cdot;u_0,p^\ast(u_0))
\right\|_{C([0,T];L^2(0,1;\mathbb C))}
\right)
\right)
=
0.
\end{equation}
Moreover, after possibly reducing the neighbourhood of
$\varphi_1$ considered in
Proposition~\ref{prop:newton-nearby-u0}, one has
\[
u\bigl(T;u_0,p^\ast(u_0)\bigr)
=
\psi_1(T).
\]
Consequently,
\begin{equation}
\label{eq:terminal-convergence}
\lim_{K\to\infty}
\left(
\lim_{N\to\infty}
\left(
\lim_{j\to\infty}
\left\|
u_{N,K}^{(j)}(T;u_0)
-
\psi_1(T)
\right\|_{L^2(0,1;\mathbb C)}
\right)
\right)
=
0.
\end{equation}
\end{corollary}
\begin{proof}
Fix $K\geq1$. For every
$N\geq N_0(K,u_0)$, Theorem~\ref{thm:galerkin-newton} yields
\[
p_{N,K}^{(j)}(u_0)
\longrightarrow
p_{N,K}^\ast(u_0)
\qquad
\text{in }L^2(0,T;\mathbb R),
\]
as $j\to\infty$. Since the finite-dimensional Galerkin system depends
continuously on the control, it follows that
\[
u^N\bigl(
\cdot;u_0,p_{N,K}^{(j)}(u_0)
\bigr)
\longrightarrow
u^N\bigl(
\cdot;u_0,p_{N,K}^\ast(u_0)
\bigr)\quad\text{in }
C\bigl([0,T];L^2(0,1;\mathbb C)\bigr),
\]
as $j\to\infty$. Hence
\[
u_{N,K}^{(j)}(\cdot;u_0)
\longrightarrow
u^N\bigl(
\cdot;u_0,p_{N,K}^\ast(u_0)
\bigr), \quad \text{in }C([0,T];L^2(0,1;\mathbb C)).
\]

We next let $N\to\infty$, with $K$ fixed. By
\eqref{eq:N-limit-control},
\[
p_{N,K}^\ast(u_0)
\longrightarrow
p_K^\ast(u_0)
\qquad
\text{in }L^2(0,T;\mathbb R).
\]
Moreover, by Theorem~\ref{thm:galerkin-newton},
\[
\|p_{N,K}^\ast(u_0)\|_{L^2(0,T)}
\leq
\rho
\]
for every sufficiently large $N$. Thus the family of controls
$\{p_{N,K}^\ast(u_0)\}_N$ remains in a bounded subset of
$L^2(0,T;\mathbb R)$.

As in the proof of Lemma~\ref{lem:endpoint-galerkin}, the convergence
estimate of Theorem~\ref{thm:galerkin-conv} is uniform for controls in
bounded subsets of $L^2(0,T;\mathbb R)$. Therefore,
\[
\left\|
u^N\bigl(
\cdot;u_0,p_{N,K}^\ast(u_0)
\bigr)
-
u\bigl(
\cdot;u_0,p_{N,K}^\ast(u_0)
\bigr)
\right\|_{C([0,T];L^2(0,1;\mathbb C))}
\longrightarrow0, \quad \text{as } N\to\infty.
\]

On the other hand, the continuous dependence of the exact solution on
the control and \eqref{eq:N-limit-control} imply that
\[
u\bigl(
\cdot;u_0,p_{N,K}^\ast(u_0)
\bigr)
\longrightarrow
u\bigl(
\cdot;u_0,p_K^\ast(u_0)
\bigr)\quad \text{in }C([0,T];L^2(0,1;\mathbb C)).
\]
Hence, by the triangle inequality,
\[
u^N\bigl(
\cdot;u_0,p_{N,K}^\ast(u_0)
\bigr)
\longrightarrow
u\bigl(
\cdot;u_0,p_K^\ast(u_0)
\bigr)\quad \text{in } C([0,T];L^2(0,1;\mathbb C)),\]
as $N\to\infty$.

Finally, by \eqref{eq:u0-K-convergence},
\[
p_K^\ast(u_0)
\longrightarrow
p^\ast(u_0)
\qquad
\text{in }L^2(0,T;\mathbb R)
\]
as $K\to\infty$. The continuous dependence of the exact solution on
the control therefore gives
\[
u\bigl(
\cdot;u_0,p_K^\ast(u_0)
\bigr)
\longrightarrow
u\bigl(
\cdot;u_0,p^\ast(u_0)
\bigr)\quad \text{in }C([0,T];L^2(0,1;\mathbb C)).
\]
Combining the three successive convergence results proves
\eqref{eq:full-convergence}.

It remains to identify the terminal state associated with the limiting
control. By \eqref{eq:target-u0},
\[
\Theta_{T,u_0}\bigl(p^\ast(u_0)\bigr)=0.
\]
By the definition of the end-point map, this means that
\[
P_{T_{\psi_1(T)}\mathcal S}
u\bigl(T;u_0,p^\ast(u_0)\bigr)
=
0,
\]
with  $T_{\psi_1(T)}\mathcal S
=
\left\{
\xi\in L^2(0,1;\mathbb C):
\operatorname{Re}
\langle\xi,\psi_1(T)\rangle=0
\right\}$.
Hence, with respect to the underlying real Hilbert structure,
\[
\ker P_{T_{\psi_1(T)}\mathcal S}
=
\operatorname{span}_{\mathbb R}\{\psi_1(T)\}.
\]
Therefore, there exists $\alpha\in\mathbb R$ such that
\[
u\bigl(T;u_0,p^\ast(u_0)\bigr)
=
\alpha\psi_1(T).
\]

The Schr\"odinger dynamics preserves the $L^2$ norm. Since $u_0$
belongs to the unit sphere and $\|\psi_1(T)\|_{L^2(0,1)}=1$,
we have
\[
1
=
\left\|
u\bigl(T;u_0,p^\ast(u_0)\bigr)
\right\|_{L^2(0,1)}
=
|\alpha|.
\]
Thus $\alpha\in\{-1,1\}$.

It remains to verify that $\alpha\neq -1$. By the continuous dependence of
the solution on $(u_0,p)$ at the reference pair $(\varphi_1,0)$, and
since
\[
u(T;\varphi_1,0)=\psi_1(T),
\]
the neighbourhood of $\varphi_1$ and the radius $\rho$ in the preceding
local results may be chosen sufficiently small so that
\[
\left\|
u(T;u_0,p)-\psi_1(T)
\right\|_{L^2(0,1)}
<1
\]
whenever
\[
\|u_0-\varphi_1\|_{H^2_{(0)}}<\delta,
\qquad
\|p\|_{L^2(0,T)}\leq\rho.
\]
Since $p^\ast(u_0)\in
\overline B_{\mathcal U}(0,\rho)$,
this estimate applies to $p=p^\ast(u_0)$. If $\alpha=-1$, then
\[
\begin{aligned}
\left\|
u\bigl(T;u_0,p^\ast(u_0)\bigr)
-
\psi_1(T)
\right\|_{L^2(0,1)}
=
\|-\psi_1(T)-\psi_1(T)\|_{L^2(0,1)}
=
2,
\end{aligned}
\]
which is a contradiction. Hence $\alpha=1$, and therefore
\[
u\bigl(T;u_0,p^\ast(u_0)\bigr)
=
\psi_1(T).
\]
 
 Finally, evaluating the convergence in \eqref{eq:full-convergence} at $t=T$
now gives \eqref{eq:terminal-convergence}.
\end{proof}

\begin{remark}[Approximation errors and observed convergence]
\label{rem:observed-rate}
The preceding results separate the three approximation mechanisms
covered by the convergence analysis. At the control level,
\[
\begin{aligned}
\|p_{N,K}^{(j)}(u_0)-p^\ast(u_0)\|_{L^2(0,T)}
&\leq
\|p_{N,K}^{(j)}(u_0)-p_{N,K}^\ast(u_0)\|_{L^2(0,T)}
+
\|p_{N,K}^\ast(u_0)-p_K^\ast(u_0)\|_{L^2(0,T)}
\\
&\quad+
\|p_K^\ast(u_0)-p^\ast(u_0)\|_{L^2(0,T)}.
\end{aligned}
\]
The first term is the modified Newton iteration error and, for fixed
$K$ and sufficiently large $N$, satisfies
\[
\|p_{N,K}^{(j)}(u_0)-p_{N,K}^\ast(u_0)\|_{L^2(0,T)}
\leq
\widehat q^{\,j}\rho,
\qquad
0<\widehat q<1.
\]
The second term tends to zero as $N\to\infty$ for fixed $K$, by
\eqref{eq:N-limit-control}, whereas the third tends to zero as
$K\to\infty$, by \eqref{eq:u0-K-convergence}. Thus the parameters
$j$, $N$, and $K$ correspond, respectively, to the Newton iteration,
the Galerkin approximation of the Schr\"odinger dynamics, and the
truncation of the moment problem.

At the state level, Theorem~\ref{thm:galerkin-conv} provides the
rigorous spatial estimate
\[
\sup_{t\in[0,T]}
\|u(t)-u^N(t)\|_{L^2(0,1;\mathbb C)}
\leq
\frac{C}{\lambda_{N+1}}
\|u_0\|_{H^2_{(0)}}
=
O(N^{-2}).
\]
This rate is the one retained throughout the analytical convergence
results. Faster decay may nevertheless be observed numerically for
particular trajectories, especially near the ground state, before the
error reaches the accuracy threshold imposed by the remaining
discretizations. Such behaviour is regarded here as an empirical
effect and is not used in the analysis.

Finally, the actual implementation introduces two additional sources
of error that are not included in the results above: the numerical
quadrature used to compute the coupling coefficients $M_{kj}$ and the
time discretization of the finite-dimensional Schr\"odinger system.
Their influence, together with the convergence behaviour described
above, is examined in the numerical experiments of the next section.
\end{remark}



\section{Experimental Results}
\label{sec:num}
\label{red:experimental-results}

In this section we test the results of Section~\ref{sec:numerical-aproximation}
with two implementations of the Galerkin--Newton iteration
\eqref{eq:newton-NK} that differ only in how the coupling matrix $M_{kj}$ of
\eqref{eq:galerkin} is assembled: by the composite trapezoidal rule
(Algorithm~1) or in closed form (Algorithm~2). Both run with the same
parameters and to convergence. The comparison therefore isolates the
quadrature of the coupling coefficients, which is the only error source
besides the time discretization that Remark~\ref{rem:observed-rate} leaves
outside the analysis. The main outcome is that this error sets a floor on the
terminal accuracy that the residual of the iteration does not detect
(\S\ref{subsec:num-impl}). Secondary experiments and details are in the
Supplementary Material (\S S1--\S S9).
\subsection{Data of the experiments}
\label{subsec:num-data}
Now, remember that the problem solved is \eqref{eq:schrod} on the
space--time domain
$\displaystyle (t,x)\in
\underbrace{(0,2)}_{\text{time}}
\times
\underbrace{(0,1)}_{\text{space}},$
with the Dirichlet--Robin conditions and the potential:\vspace{.2cm}

$ \qquad \qquad \qquad $  $ u(t,0)=0,\qquad \partial_xu(t,1)+u(t,1)=0, \quad \mbox{and} \qquad  \mu(x)=x .$\vspace{.2cm}\\
The initial datum is a perturbation of the ground state on the first four
eigenmodes, with \\
$\widetilde c(0)=\bigl(1,\ 0.01,\ -0.005,\ 0.003,\ 0,\dots,0\bigr)^{\top},
\quad \displaystyle
c(0)=\frac{\widetilde c(0)}{\|\widetilde c(0)\|_{\ell^2}} \quad
 \mbox{and} \quad 
u_0(x)=\displaystyle \sum_{k=1}^{4}c_k(0)\,\varphi_k(x).$

Since $\{\varphi_k\}$ is an orthonormal basis of $L^2(0,1;\mathbb C)$,
$\|u_0\|_{L^2(0,1)}=1$. Moreover $u_0\in V_N$ for every $N\ge4$, so that
$P_Nu_0=u_0$ in all the Galerkin computations below
$\|u_0-\varphi_1\|_{H^2_{(0)}}=5.435614\times10^{-1},$ and $
\|u_0-\varphi_1\|_{L^2(0,1)}=1.157526\times10^{-2}.$
These two numbers describe the size of the perturbation; since the constants
of Proposition~\ref{prop:newton-nearby-u0} are not computed, \nv{no claim is
made that $u_0$ lies in the neighbourhood of $\varphi_1$ given by that
proposition}. The target is the ground-state trajectory \eqref{ground-state}
at the final time $T$, using
$\psi_1(T)=e^{-i\lambda_1T}\varphi_1,$ $ \lambda_1T=8.231717 .$\\
Table~\ref{tab:num-data} collects the data and the norms that enter the
statements of Sections~\ref{sec:preliminaries}
and~\ref{sec:numerical-aproximation}. The theory fixes none of $T$, $u_0$, $N$,
$K$, $N_x$; they are choices of the experiments. The norm of
$H^2_{(0)}(0,1;\mathbb C)$ is computed in its spectral form,
$\|v\|_{H^2_{(0)}}=(\sum_k\lambda_k^2|\langle v,\varphi_k\rangle|^2)^{1/2}=\|Av\|_{L^2}$,
which is the quantity used in Lemma~\ref{lem:tail}; with the full graph norm
$(\|v\|^2+\|Av\|^2)^{1/2}$ the value for $u_0$ would be $4.2701$ in place of
$4.1513$. In all line plots, Algorithm~1 is drawn with red dotted lines and
squares and Algorithm~2 with blue solid lines and circles; black dashed lines
are references. The markers are the computed values and the lines joining them
are monotone piecewise cubic interpolants in the scale of the axes, drawn for
readability; series with more than $60$ points are fixed as lines only.

\begin{table}[H]
\centering\small
\caption{Data of the experiments: operator, potential, initial datum and
target.}\vskip-0.2cm
\label{tab:num-data}
\begin{tabular}{@{}p{3.7cm}p{5.5cm}p{7cm}@{}}
\toprule
\multicolumn{3}{l}{\emph{\textbf{Boundary conditions, operator, potential}}}\\
\midrule
boundary conditions & $u(t,0)=0$,\quad $\partial_xu(t,1)+u(t,1)=0$ & Dirichlet--Robin \vspace{.2cm}\\
potential & $\mu(x)=x$ & $\|\mu\|_{L^\infty}\!=\!1$,\! $\|\mu\|_{L^2}=0.57735$,\! $\|\mu\|_{H^2}=1.15470$ \vspace{.1cm}\\
first root, normalization & $r_1=2.028758$,\quad $\eta_1=1.293438$ & $\varphi_1=\eta_1\sin(r_1x)$\vspace{.2cm}\\
eigenvalues & $\lambda_1,\dots,\lambda_4$ & $4.115858$,\ $24.13934$,\ $63.65911$,\ $122.8892$\\
 & $\lambda_{30}$,\ $\lambda_{90}$ & $8.591023\times10^{3}$,\ $7.906000\times10^{4}$ \vspace{.2cm}\\
frequencies $\omega_k=\lambda_k-\lambda_1$ & $\omega_2$,\ $\omega_{30}$ & $20.02348$,\ $8586.907$\vspace{.2cm}\\
smallest gap, $k\le30$ & $\min_k(\lambda_{k+1}-\lambda_k)$ & $20.02348$ (at $k=1$)\\
\midrule
\multicolumn{3}{l}{\emph{\textbf{Initial datum and target}}}\\
\midrule
coefficients of $u_0$ & $\langle u_0,\varphi_k\rangle$, $k=1,\dots,4$ & $0.9999330$,\ $9.999330\times10^{-3}$,\ $-4.999665\times10^{-3}$,\ $2.999799\times10^{-3}$\vspace{.2cm}\\
norms of $u_0$ & $\|u_0\|_{L^2}$,\ $\|u_0\|_{H^2_{(0)}}$ & $1$,\ $4.151323$\vspace{.2cm}\\
distance to $\varphi_1$ & $\|u_0-\varphi_1\|_{L^2}$,\ $\|u_0-\varphi_1\|_{H^2_{(0)}}$ & $1.157526\times10^{-2}$,\ $5.435614\times10^{-1}$\vspace{.2cm}\\
target at $T$ & $\max_x|\Real\psi_1(T)|$,\ $\max_x|\Imag\psi_1(T)|$ & $|\cos\lambda_1T|\eta_1=0.4770$,\ $|\sin\lambda_1T|\eta_1=1.2023$\\
\bottomrule
\end{tabular}
\end{table}

\subsection{Discrete problem and the two algorithms}
\label{subsec:num-setting}

The quantities computed are those of Section~\ref{sec:numerical-aproximation}.
The eigenpairs are $\lambda_k=r_k^2$, $\varphi_k=\eta_k\sin(r_kx)$,
$\eta_k=\sqrt2\,r_k/\sqrt{r_k^2+\sin^2r_k}$, with $r_k$ the root of
\eqref{eq:DR-root} in $((k-\frac12)\pi,k\pi)$, obtained by bracketed root
finding on that interval. The state is the Galerkin solution
$u^N(t)=\sum_{k\le N}c_k(t)\varphi_k$ of \eqref{eq:galerkin}, that is,
\[
c'(t)=-i\Lambda c(t)+i\,p(t)\,Mc(t),\qquad c(0)=\bigl(\langle u_0,\varphi_k\rangle\bigr)_{k\le N},
\qquad \Lambda=\operatorname{diag}(\lambda_1,\dots,\lambda_N).
\]
The end-point map is $\Theta^N_{T,u_0}$ of \eqref{eq:ThetaN}, and the control is
updated by \eqref{eq:newton-NK}, where $\mathcal R_Ky$ is the solution in
$\mathcal U_K$ of the truncated moment problem
\eqref{eq:truncated-moment-correction} with the data \eqref{eq:moment-data}. In
the basis $g_1=1$, $g_{2l}=\cos(\omega_{l+1}t)$, $g_{2l+1}=\sin(\omega_{l+1}t)$,
$1\le l\le K-1$, this is the real linear system
\begin{equation}\label{eq:num-GR}
G_R\,\alpha=\bigl(\Real m_1,\dots,\Real m_K,\Imag m_2,\dots,\Imag m_K\bigr)^{\top},
\qquad
(G_R)_{kq}\ \text{from}\ \int_0^Tg_q(t)e^{i\omega_kt}\,dt,
\end{equation}
of order $2K-1$, whose entries are elementary integrals evaluated exactly.
Norms of controls are computed exactly in $L^2(0,T)$ through the Gram matrix of
$\{g_q\}$.

\paragraph{The two assemblies.}
Algorithm~1 replaces $M_{kj}$ by
\begin{equation}\label{eq:num-trap}
M^{h}_{kj}=\sum_{i=0}^{N_x-1}w_i\,x_i\,\varphi_k(x_i)\varphi_j(x_i),
\qquad x_i=ih,\quad h=\frac1{N_x-1},\quad w_0=w_{N_x-1}=\frac h2,\ w_i=h\ \text{otherwise},
\end{equation}
and uses $b^h_k=M^h_{k1}$ in the moment data \eqref{eq:moment-data}. Algorithm~2
uses \eqref{eq:explicit-coupling-x} for $M_{k1}=M_{1k}$, $k\ge2$. The article
gives no closed form for $M_{11}$ nor for $M_{kj}$ with $k,j\ge2$; for these
entries Algorithm~2 uses the following elementary identity, which is not part
of Section~\ref{sec:numerical-aproximation}.

\begin{lemma}\label{lem:num-closed}
Let $\mathcal I(c)=\int_0^1x\cos(cx)\,dx$, that is,
$\mathcal I(c)=\dfrac{\cos c-1}{c^2}+\dfrac{\sin c}{c}$ for $c\neq0$ and
$\mathcal I(0)=\frac12$. Then, for all $k,j\ge1$,
\begin{equation}\label{eq:num-closed}
M_{kj}=\frac{\eta_k\eta_j}{2}\Bigl[\mathcal I(r_k-r_j)-\mathcal I(r_k+r_j)\Bigr].
\end{equation}
For $j=1$ and $k\ge2$, \eqref{eq:num-closed} coincides with
\eqref{eq:explicit-coupling-x}.
\end{lemma}

\begin{proof}
The formula for $\mathcal I$ follows by integration by parts, and
\eqref{eq:num-closed} from $\sin a\sin b=\frac12[\cos(a-b)-\cos(a+b)]$. Let
$a=r_1$, $b=r_k$, $s_a=\sin a$, $s_b=\sin b$. By \eqref{eq:DR-root},
$\cos a=-s_a/a$ and $\cos b=-s_b/b$, whence
\[
\sin(b\mp a)=-\frac{s_as_b}{ab}\,(b\mp a),\qquad
\cos(b\mp a)=\frac{s_as_b}{ab}\,(1\pm ab).
\]
Hence $\sin(b-a)/(b-a)=\sin(b+a)/(b+a)$, and these terms cancel in
$\mathcal I(b-a)-\mathcal I(b+a)$. With $\sigma=s_as_b/(ab)$,
\[
\mathcal I(b-a)-\mathcal I(b+a)
=\frac{(\sigma(1+ab)-1)(b+a)^2-(\sigma(1-ab)-1)(b-a)^2}{(b^2-a^2)^2}
=\frac{2s_as_b(a^2+b^2+2)-4ab}{(b^2-a^2)^2},
\]
since $(b+a)^2-(b-a)^2=4ab$ and
$(1+ab)(b+a)^2-(1-ab)(b-a)^2=2ab(a^2+b^2+2)$. Multiplying by
$\eta_1\eta_k/2$ gives \eqref{eq:explicit-coupling-x}.
\end{proof}
\begin{algorithm}[H]
\caption{Galerkin--Newton iteration with trapezoidal}\label{alg:A}
\begin{algorithmic}[1]
\small
\Require $T$, $K$, $N\ge K$, $u_0$, $N_x$; tolerance $\tau=10^{-12}$, $j_{\max}=50$
\State \textbf{Spectrum.} For $k\le N$: $r_k\in((k-\frac12)\pi,k\pi)$ with $r_k\cos r_k+\sin r_k=0$; $\lambda_k=r_k^2$; $\eta_k=\sqrt2r_k/\sqrt{r_k^2+\sin^2r_k}$; $\omega_k=\lambda_k-\lambda_1$; $c^0_k=\langle u_0,\varphi_k\rangle$
\State \textbf{Assembly.} $x_i=ih$, $h=1/(N_x-1)$; $M_{kj}\gets\sum_iw_ix_i\varphi_k(x_i)\varphi_j(x_i)$ by \eqref{eq:num-trap};\ $M\gets\frac12(M+M^{\top})$;\ $b_k\gets M_{k1}$
\State \textbf{Propagator.} $M=QDQ^{\top}$;\ $n_{\mathrm{st}}=\max\{5\times10^4,\lceil\lambda_NT/1.5\rceil\}$
\State \textbf{Moment matrix.} $G_R$ by \eqref{eq:num-GR};\ $\alpha^{(0)}\gets0$
\For{$j=0,1,\dots,j_{\max}$}
  \State $p^{(j)}\gets\sum_q\alpha^{(j)}_qg_q$;\ $c_T\gets\frac13\bigl(4c_{\Delta t/2}(T)-c_{\Delta t}(T)\bigr)$, each computed by \eqref{eq:num-strang}
  \State $y\gets c_T-\Real\langle c_T,\psi_1(T)\rangle\,\psi_1(T)$;\quad $\rho^{(j)}\gets\|(y_k)_{k\le K}\|$
  \If{$\rho^{(j)}\le\tau$, or $\rho^{(j)}<10^{-10}$ and $\rho^{(j)}>\rho^{(j-1)}/2$} \Return the iterate of smallest $\rho$ \EndIf
  \State $m_k\gets-i\,e^{i\lambda_kT}y_k/b_k$, $k\le K$;\quad $m_1\gets\Real m_1$
  \State solve $G_R\,\delta=(\Real m_1,\dots,\Real m_K,\Imag m_2,\dots,\Imag m_K)^{\top}$;\quad $\alpha^{(j+1)}\gets\alpha^{(j)}-\delta$
\EndFor
\end{algorithmic}
\end{algorithm}

\begin{algorithm}[H]
\caption{Galerkin--Newton iteration with closed-form}\label{alg:B}
\begin{algorithmic}[1]
\small
\Require $T$, $K$, $N\ge K$, $u_0$; tolerance $\tau=10^{-12}$, $j_{\max}=50$
\State \textbf{Spectrum.} As in line~1 of Algorithm~\ref{alg:A}
\State \textbf{Assembly.} $M_{k1}=M_{1k}\gets$ \eqref{eq:explicit-coupling-x} for $2\le k\le N$; all other entries $\gets\frac12\eta_k\eta_j[\mathcal I(r_k-r_j)-\mathcal I(r_k+r_j)]$ by \eqref{eq:num-closed};\ $M\gets\frac12(M+M^{\top})$;\ $b_k\gets M_{k1}$
\State \textbf{Propagator, moment matrix, iteration.} Lines~3--12 of Algorithm~\ref{alg:A}, unchanged
\end{algorithmic}
\end{algorithm}

In Algorithm~\ref{alg:A}, line~7 is $\Theta^N_{T,u_0}(p^{(j)})$, line~10 the data
\eqref{eq:moment-data} of $y$, and line~11 the update \eqref{eq:newton-NK}. The
two algorithms differ in line~2 only: roots, frequencies, initial datum, time
integrator, moment matrix and stopping rule are the same. Both matrices are
symmetric by construction, and $\frac12(M+M^{\top})$ removes rounding only. The
difference in line~2 has three consequences, examined in turn below.
\begin{itemize}
\item \emph{Accuracy of $M$.} Algorithm~2 is exact up to rounding. Algorithm~1
carries the quadrature error, of size $h^2/6$ per entry at leading order
(\S\ref{subsec:num-coupling}, \S\ref{subsec:num-impl}).
\item \emph{Moment data.} The division by $b_k$ in line~10 uses $b^h_k=M^h_{k1}$
in Algorithm~1 and the exact $b_k$ in Algorithm~2. Since $|b_k|$ decays like
$\lambda_k^{-1}$ while the absolute error of $b^h_k$ does not decay, the
relative error of $b^h_k$ grows with $k$ (\S\ref{subsec:num-coupling}).
\item \emph{Cost.} Line~2 takes $O(N^2N_x)$ operations in Algorithm~1 and
$O(N^2)$ in Algorithm~2. Each pass through line~6 takes $3n_{\mathrm{st}}$
steps of \eqref{eq:num-strang}, each with two products by $Q$ or $Q^{\top}$,
that is $O(n_{\mathrm{st}}N^2)$ operations in both algorithms, which dominates.
At $N=90$ the assembly takes less than $2\times10^{-2}$\,s for either algorithm,
against $9$ to $86$\,s for the Newton loop (\S S2).
\end{itemize}
Algorithm~1 therefore solves, to the tolerance $\tau$, the fixed-point problem
of the system assembled with $M^h$, and Algorithm~2 that of the system
\eqref{eq:galerkin} itself.

\paragraph{Time integration.}
The Galerkin system is integrated by the Strang splitting
\begin{equation}\label{eq:num-strang}
c_{n+1}=e^{-i\Lambda\Delta t/2}\,e^{\,i p(t_{n+1/2})M\Delta t}\,e^{-i\Lambda\Delta t/2}c_n,
\qquad \Delta t=T/n_{\mathrm{st}},
\end{equation}
with $e^{ipM\Delta t}$ applied through the eigendecomposition $M=QDQ^{\top}$,
followed by one Richardson extrapolation $c=\frac13(4c_{\Delta t/2}-c_{\Delta t})$. The
number of steps is $n_{\mathrm{st}}=\max\{5\times10^4,\lceil\lambda_NT/1.5\rceil\}$.
The scheme was validated against two independent integrators, a product of
matrix exponentials for piecewise constant controls and a fourth-order Magnus
method for the computed controls, which bound its contribution to the terminal
state by about $10^{-11}$ (\S S3, \S S7); Lemma~\ref{lem:mild-ac} and the
solvability statement of Lemma~\ref{lem:galerkin-wp}(ii) are tested there as
well.

\paragraph{Convergence and measured quantities.}
For a control $p$ produced by either algorithm, $\rho^{(j)}$ denotes the norm of
the first $K$ components of $\Theta^N_{T,u_0}(p^{(j)})$, computed in the system
that the algorithm assembled. A fixed point of \eqref{eq:newton-NK} is
characterized by $\rho=0$. The iteration stops at the first $j$ with
$\rho^{(j)}\le10^{-12}$; if instead $\rho^{(j)}<10^{-10}$ and
$\rho^{(j)}>\rho^{(j-1)}/2$, the round-off level has been reached and the
iterate of smallest $\rho$ is returned; $j_{\max}=50$. The rule that fired is
recorded for every run, and all $69$ runs reported in this section stopped by
the tolerance rule. The error of a control is measured outside the algorithm by
\begin{equation}\label{eq:num-E}
\mathcal E(p)=\bigl\|\Theta^N_{T,u_0}(p)\bigr\|_{L^2(0,1)}
\quad\text{computed with the matrix of Algorithm~2,}
\end{equation}
which for Algorithm~2 is its own residual. Distances between controls are
$L^2(0,T)$ norms. The norms of the discrete operators and of the computed controls are
listed in Table~\ref{tab:num-discrete}.

\begin{table}[H]
\centering\small
\caption{Discretization and stopping parameters, to algorithms
unless stated.}\vskip-0.2cm
\label{tab:num-param}
\begin{tabular}{ll}
\toprule
moment truncation & $K\in\{5,10,15,20,25,30\}$; $K=N$ in \S\ref{subsec:num-newton}; $2\le K\le30$ in \S S4 \vspace{.2cm}\\
Galerkin dimension & $N=3K$; $N\in\{10,12,15,20,30,45,60,90\}$ at $K=10$ in \S\ref{subsec:num-newton}\vspace{.2cm}\\
trapezoidal nodes (Algorithm~1) & $N_x=500$; $N_x$ up to $8000$ in \S\ref{subsec:num-impl}\vspace{.2cm}\\
time integration & Strang splitting \eqref{eq:num-strang} and one Richardson step\vspace{.2cm}\\
time steps & $n_{\mathrm{st}}=\max\{5\times10^4,\lceil\lambda_NT/1.5\rceil\}$\vspace{.2cm}\\
initial control & $p^{(0)}=0$\vspace{.2cm}\\
stopping & $\rho^{(j)}\le10^{-12}$, or round-off rule below $10^{-10}$; $j_{\max}=50$\vspace{.2cm}\\
reference matrix & composite Gauss--Legendre, $30$ nodes per quarter period of $\sin(2r_Nx)$\vspace{.2cm}\vspace{.1cm}\\
software & GNU Octave 11.1.0.\\
\bottomrule
\end{tabular}
\end{table}
\begin{table}[H]
\centering\small
\caption{Discrete operators and computed controls (fixed points at $K=30$,
$N=90$). Norms $L^1$, $L^\infty$ over $400001$ instants; $L^2$ exact.}\vskip-0.2cm
\label{tab:num-discrete}
\begin{tabular}{@{}p{3.7cm}p{6.cm}p{6cm}@{}}
\toprule
\multicolumn{3}{l}{\emph{\textbf{Discrete operators}, $N=90$}}\\
\midrule
$\|M\|_2$ & Algorithm~1,\ Algorithm~2 (bound: $1$) & $0.995848$,\ $0.995902$ \vspace{.1cm}\\
$M^h-M$ & $\|\cdot\|_2$,\ $\max_{k,j}|\cdot|$ & $6.012\times10^{-5}$,\ $6.98\times10^{-7}$ \vspace{.1cm}\\
$\operatorname{cond}(G_R)$, $2\le K\le30$ & & between $2.045$ and $2.111$\vspace{.1cm}\\
time steps $n_{\mathrm{st}}$ & $N\le30$,\ $N=90$ & $50000$,\ $105414$\\
\midrule
\multicolumn{3}{l}{\emph{\textbf{Computed controls and state}, $K=30$}}\\
\midrule
$\|p^*\|_{L^2(0,T)}$ & Algorithm~1,\ Algorithm~2 & $0.360590$,\ $0.360578$\vspace{.1cm}\\
$\|p^*\|_{L^1(0,T)}$ & Algorithm~1,\ Algorithm~2 & $0.425167$,\ $0.425153$\vspace{.1cm}\\
$\|p^*\|_{L^\infty(0,T)}$ & Algorithm~1,\ Algorithm~2 & $0.476638$,\ $0.476623$\vspace{.1cm}\\
$\sup_t\|u(t)\|_{H^2_{(0)}}$ & Algorithm~2 & $4.151323$ (at $t=0$)\vspace{.1cm}\\
$\sup_t\|u(t)-\psi_1(t)\|_{L^2}$ & Algorithm~2 & $1.489\times10^{-2}$ (at $t=0.16$)\\
\bottomrule
\end{tabular}
\end{table}
\subsection{Coupling coefficients: Proposition~\ref{prop:mu-x}}
\label{subsec:num-coupling}

We computed the roots of \eqref{eq:DR-root} for $k\le90$: all lie in
$\displaystyle ((k-\frac12)\pi,k\pi)$, the largest residual $|r_k\cos r_k+\sin r_k|$ is
$4.5\times10^{-11}$, corresponding to a relative error in $r_k$ below
$8.1\times10^{-16}$, and \eqref{eq:lam-monotone} holds. Identity
\eqref{eq:sin-rk} holds to $8.9\times10^{-16}$, and orthonormality of
$\{\varphi_k\}_{k\le90}$ to $1.1\times10^{-13}$, a level set by the accuracy of
the roots through $\eta_k$.

\begin{figure}[H]
\centering
\includegraphics[width=0.97\textwidth]{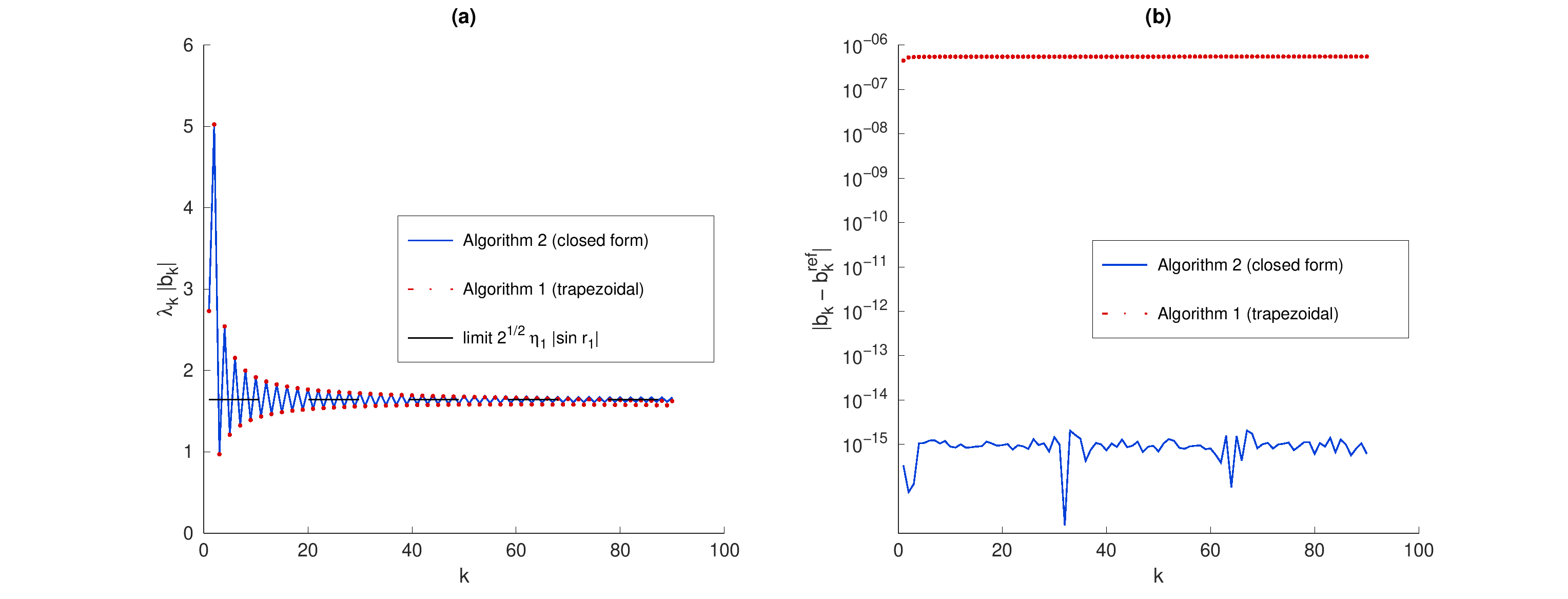}\vskip-0.1cm
\caption{Coupling coefficients, $N=90$. Figure (a) $\lambda_k|b_k|$ and the limit
$\sqrt2\,\eta_1|\sin r_1|$ of Proposition~\ref{prop:mu-x} (dashed),
(b) Error in $b_k$ against the reference.}
\label{fig:num-coupling}
\end{figure}

We compare both matrices with a reference $M^{\mathrm{ref}}$ computed by
composite Gauss--Legendre quadrature, whose difference from the 20-node rule
is $2.9\times10^{-15}$ (Figure~\ref{fig:num-coupling}; entrywise detail in
\S S2). For Algorithm~2 the error is at rounding level, $2.3\times10^{-15}$;
on column $j=1$, formula \eqref{eq:explicit-coupling-x} and
Lemma~\ref{lem:num-closed} differ by $1.2\times10^{-15}$, and an independent
evaluation of nine entries in 30-digit arithmetic agrees with $M$ to
$9.6\times10^{-16}$. 

For Algorithm~1 the absolute error in $b_k$ lies between
$4.50\times10^{-7}$ and $5.52\times10^{-7}$ for all $k\le90$; since $|b_k|$
decreases like $\lambda_k^{-1}$, the relative error grows from
$6.8\times10^{-7}$ at $k=1$ to $2.6\times10^{-2}$ at $k=90$.
The statements of Proposition~\ref{prop:mu-x} hold for both matrices on
$k\le90$: $b_k<0$ for even $k$ and $b_k>0$ for odd $k\ge3$ without exception,
$b_1>0$, and $0.9688\le\lambda_k|b_k|\le5.03$, the minimum attained at $k=3$,
so \eqref{eq:quantitative-coupling} holds there with $C_\mu=0.9688$. We checked the limit
$$\lambda_k|b_k|\to\sqrt2\,\eta_1|\sin r_1|=1.640709 \, ,$$ with
\eqref{eq:explicit-coupling-x} at $k=10,10^2,10^3,10^4$, where the distance to
the limit is $2.75\times10^{-1}$, $2.40\times10^{-2}$, $2.37\times10^{-3}$ and
$2.36\times10^{-4}$; Algorithm~1 cannot be used at these $k$ without
$N_x\gg k$. 
\\

The spectrum of either matrix lies in $(0,1)$, so
$\|B_N\|\le\|\mu\|_{L^\infty}=1$ as in Lemma~\ref{lem:galerkin-wp}(i).
\subsection{Galerkin approximation: Theorem~\ref{thm:galerkin-conv}}
\label{subsec:num-galerkin}

Theorem~\ref{thm:galerkin-conv} concerns a fixed control. We take
$p=p^*_{N,K}$ computed by Algorithm~2 with $K=10$, $N=30$
(\S\ref{subsec:num-newton}), for which $\|p\|_{L^1(0,T)}=0.42515$, and the
datum of Table~\ref{tab:num-data}. \nv{The exact solution $u$ is not
available;} the reference is the Galerkin solution with
$N_{\mathrm{ref}}=128$ modes and the matrix of Algorithm~2, the approximations
use $N\in\{4,\dots,32\}$ and the matrix of each algorithm, all on the same
time grid, and suprema in $t$ are taken over $201$ instants. The error of the
reference itself, estimated against a solution with $256$ modes, is
$1.3\times10^{-10}$ on the modes $k\ge2$, that is, smallest
error measured below (\S S3).

\begin{figure}[H]
\centering
\includegraphics[width=1.01\textwidth]{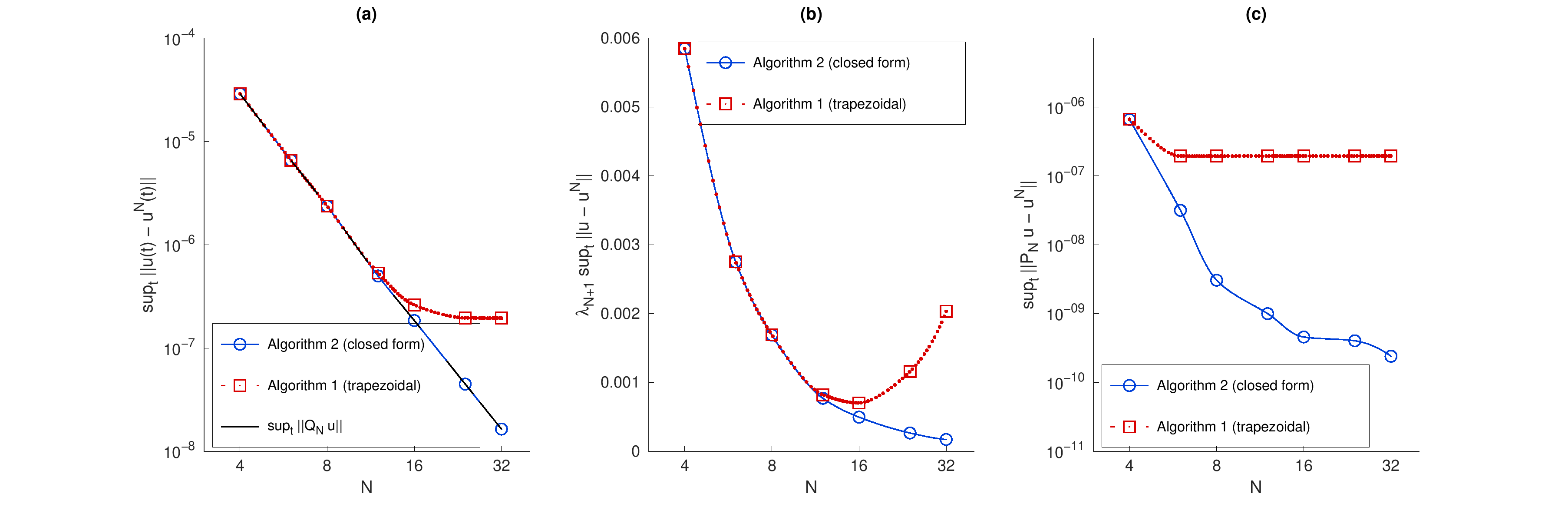}
\caption{Theorem~\ref{thm:galerkin-conv}, datum of Table~\ref{tab:num-data}.
(a) $\sup_t\|u-u^N\|$ and $\sup_t\|Q_Nu\|$. (b) $\lambda_{N+1}\sup_t\|u-u^N\|$.
(c) $\sup_t\|P_Nu-u^N\|$; for Algorithm~1 it is bounded below by the
quadrature error.}
\label{fig:num-galerkin}
\end{figure}

For Algorithm~2, $\sup_t\|u-u^N\|$ decreases from $2.90\times10^{-5}$ at $N=4$
to $1.64\times10^{-8}$ at $N=32$, and $\lambda_{N+1}\sup_t\|u-u^N\|$ decreases
from $5.8\times10^{-3}$ to $1.7\times10^{-4}$: the rate is faster than the
$O(N^{-2})$ of \eqref{eq:rate}, as Remark~\ref{rem:observed-rate} allows near
the ground state. The error is carried by the discarded modes:
$\sup_t\|P_Nu-u^N\|$ is smaller than $\sup_t\|Q_Nu\|$ by factors between $44$
and $773$ (Figure~\ref{fig:num-galerkin}). Inequality \eqref{eq:abstract-est}
holds at every sampled instant, with largest ratio $0.9983$ at the first
sample, where the prefactor equals $1+\|p\|_{L^1(0,0.01)}$; this value
reflects the structure of the bound and is not a test of its sharpness. The
tail bound of Lemma~\ref{lem:tail} holds for every $N$ and every sampled $t$
along the reference trajectory, on which also
$\sup_t\|u(t)\|_{H^2_{(0)}}/\|u_0\|_{H^2_{(0)}}=1.0000$, attained at $t=0$
(Proposition~\ref{prop:wellposedness}), and $\|u^N(t)\|$ deviates from
$\|P_Nu_0\|$ by at most $6.2\times10^{-10}$, an effect of the time integration
(Lemma~\ref{lem:galerkin-wp}(iii), \S S7).

Up to $N=8$, the errors of Algorithm~1 are nearly identical to those of
Algorithm~2. At $N=24$ and $32$ its error levels off at
$1.96\times10^{-7}$ and $1.95\times10^{-7}$, almost entirely due to
$\sup_t\|P_Nu-u^N\|$, the effect of the quadrature on the retained modes,
and \eqref{eq:abstract-est} fails from $N=16$ on (ratio $8.34$ at $N=32$).
This is consistent with the theory, since Algorithm~1 integrates the system
with $M^h$, to which Theorem~\ref{thm:galerkin-conv} does not apply.
We probed the sharpness of the order in \eqref{eq:rate} with the data
$\langle u_0,\varphi_k\rangle\propto k^{-\alpha}$, $k\le128$,
$\alpha\in\{2.3,2.6,3.0\}$, for which $\|u_0\|_{H^2_{(0)}}$ is bounded in the
truncation if and only if $\alpha>5/2$. The observed orders in $N$ are
$-1.775$, $-2.065$ and $-2.455$, close to $\frac12-\alpha$; as
$\alpha\downarrow5/2$ they tend to $-2$, the exponent of \eqref{eq:rate}, so
within the class of data for which \eqref{eq:rate} is uniform its order
cannot be improved (tables and figures in \S S3).

\subsection{Newton iteration: Theorems~\ref{thm:modified-newton-truncated},
\ref{thm:galerkin-newton} and~\ref{thm:modified-newton}}
\label{subsec:num-newton}

\begin{figure}[H]
\centering
\includegraphics[width=0.9\textwidth]{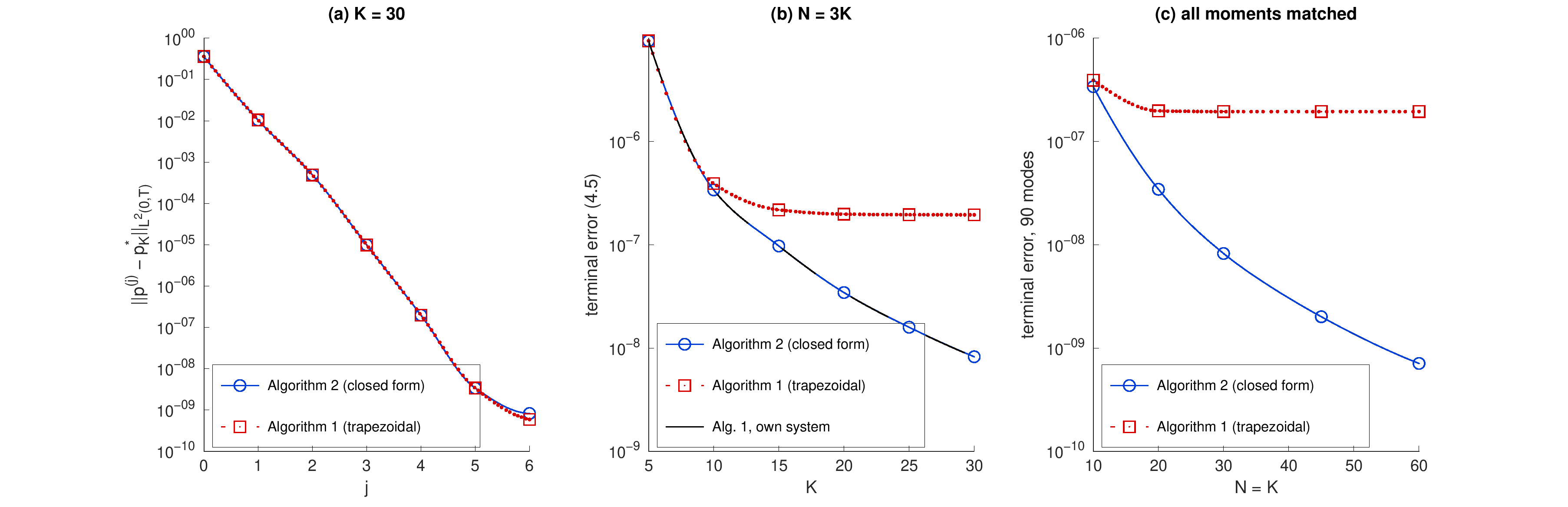}
\caption{Newton iteration. Figure (a) presente the control error along the iteration at $K=30$,
$N=90$; the curves at the other $K$ coincide with these to plotting accuracy.
Figure (b) informs the terminal error \eqref{eq:num-E} against $K$, $N=3K$; dashed: the residual
of Algorithm~1 in its own system and Figure (c) showed the iteration with all moments matched,
$K=N$: terminal error measured with $90$ modes.}
\label{fig:num-newton}
\end{figure}

We ran both algorithms for $K\in\{5,10,15,20,25,30\}$ with $N=3K$
(Table~\ref{tab:num-E4}, Figure~\ref{fig:num-newton}), after first examining
the truncated moment problem itself for $2\le K\le30$: $G_R$ has
condition number at most $2.111$, identity \eqref{eq:delta-pK-projection}
holds to $2.0\times10^{-15}$, and the corrections $\delta p_K$ converge as in
\eqref{eq:delta-pK-convergence}, while the right-inverse identities of
Lemma~3.6 hold to $1.2\times10^{-14}$ for Algorithm~2 and only up to the
relative quadrature error of $b^h_k$, which reaches $2.8\times10^{-3}$ at
$K=30$, for Algorithm~1 (\S S4).

\paragraph{Theorem~\ref{thm:modified-newton-truncated} and Corollary~3.10.}
All twelve runs stopped by the tolerance rule after six or seven corrections,
with final $\rho^{(j)}$ between $8.1\times10^{-14}$ and $9.8\times10^{-13}$.
(i) The iterates are bounded: $\max_j\|p^{(j)}\|_{L^2(0,T)}=0.3632$ for every
run. (ii) The ratios $\|p^{(j+1)}-p^*\|/\|p^{(j)}-p^*\|$, taken while
$\rho^{(j+1)}\ge10^{-11}$, lie between $0.017$ and $0.047$, and the smallest
$q$ with $$\|p^{(j)}-p^*\|\le q^j\max_i\|p^{(i)}\| \quad \mbox{is} \quad 0.0367, \quad \mbox{for every} \ \ K \, ,$$
and both algorithms, which agree to four significant digits: the convergence
is geometric with a rate independent of $K$, as in \eqref{eq:newton-rate}, and
not quadratic, as expected for a fixed right inverse. \nv{These are observed
rates and do not determine the constants $q$ and $\rho$ of the theorem.}
(iii) The controls converge in $K$: $\|p^*_K-p^*_{30}\|/\|p^*_{30}\|$
decreases from $4.24\times10^{-3}$ at $K=5$ to $1.63\times10^{-4}$ at $K=25$,
identically for both algorithms to three digits.

Measured by \eqref{eq:num-E}, the terminal error of Algorithm~2 decreases from
$9.415\times10^{-6}$ at $K=5$ to $8.226\times10^{-9}$ at $K=30$, as
\eqref{eq:terminal-convergence} requires. The error of Algorithm~1 agrees with it to $3\times10^{-4}$ in relative
terms at $K=5$, is $3.91\times10^{-7}$ against $3.39\times10^{-7}$ at
$K=10$, and stays near $1.95\times10^{-7}$ from $K=20$ on. The residual that
Algorithm~1 computes in its own system, however, follows Algorithm~2, ending
at $8.19\times10^{-9}$ (Figure~\ref{fig:num-newton}(b)). The two controls
differ by $3.337\times10^{-5}$ in relative $L^2(0,T)$ norm at every $K$, and
the values at $K=10,20,30$ agree to $7.6\times10^{-6}$ or better with an
earlier, independently written implementation. Both algorithms have the
same cost per iteration, and their iteration counts differ by at most one
(timings in \S S5).

We now fix $K=10$ and let the Galerkin dimension vary, with
$N\in\{10,12,15,20,30,45,60,90\}$. All sixteen runs converged in six or
seven corrections, including $N=K$, so no lower threshold on $N$ appeared in
this range, \nv{although the experiments do not determine the value $N_0(K)$
of Theorem~\ref{thm:galerkin-newton}}. As $N$ grows, the relative distance of
$p^*_{N,10}$ to $p^*_{90,10}$ decreases from $9.4\times10^{-8}$ at $N=10$ to
$5\times10^{-10}$ or less from $N=30$ on, the rounding level of the fixed
point; this is \eqref{eq:N-limit-control}.
The relative distance of $p^*_{N,10}$ to
$p^*_{90,10}$ decreases from $9.4\times10^{-8}$ at $N=10$ to $5\times10^{-10}$ or less from
$N=30$ on, the rounding level of the fixed point; this is
\eqref{eq:N-limit-control}. We tested the consistency bound
\eqref{eq:endpoint-consistency} of Lemma~\ref{lem:endpoint-galerkin} on $13$
controls sampled from the ball of radius $0.3632$ in $L^2(0,T)$, the largest
iterate norm: the sampled maximum decreases from
$1.93\times10^{-5}$ at $N=10$ to $9.41\times10^{-11}$ at $N=60$ for
Algorithm~2, and stagnates at $5.93\times10^{-5}$ from $N=20$ on for
Algorithm~1 (\S S5); \nv{the supremum over the whole ball is not computed; the
sample gives a lower bound.}

The untruncated iteration of Theorem~\ref{thm:modified-newton} matches every
moment; in $V_N$ it is the iteration with $K=N$, run for
$N=K\in\{10,20,30,45,60\}$, with $\rho^{(j)}$ now the norm of all $N$
components. All ten runs converged in six or seven corrections with the same
rate $0.0367$, the fixed points converge as $N$ grows
$$ \displaystyle \|p^*_{N,N}-p^*_{60,60}\|/\|p^*_{60,60}\|=9.35\times10^{-4} \quad \mbox{down to} \quad
7.89\times10^{-5} \quad \mbox{at} \quad N=45 \ ,$$ and the terminal error of Algorithm~2 measured
with $90$ modes decreases from $3.395\times10^{-7}$ at $N=10$ to
$7.081\times10^{-10}$ at $N=60$ (Figure~\ref{fig:num-newton}(c), \S S5). For
Algorithm~1 this error does not fall below $1.947\times10^{-7}$ at any $N$;
the cause is identified in \S\ref{subsec:num-impl}. \nv{The limit
$K=N\to\infty$ itself is not reached.}

\begin{table}[H]
\centering\small
\caption{Newton iteration, $N=3K$. $j_\star$: number of corrections;
$\rho$: final value of $\rho^{(j)}$ in the algorithm's own system;
$\mathcal E$: error \eqref{eq:num-E}, at dimension $N$ and $2N$; $q_{\max}$:
largest ratio $\|p^{(j+1)}-p^*\|/\|p^{(j)}-p^*\|$ above rounding;
$\max\|p^{(j)}\|$ in $L^2(0,T)$; time of the Newton loop.}\vskip-0.2cm
\label{tab:num-E4}
\begin{tabular}{rrcrllllll}
\toprule
$K$ & $N$ & alg. & $j_\star$ & $\rho$ & $\mathcal E$ ($N$) & $\mathcal E$ ($2N$) & $q_{\max}$ & $\max\|p^{(j)}\|$ & time [s]\\
\midrule
5 & 15 & 1 & 7 & $8.1\times10^{-14}$ & $9.417\times10^{-6}$ & --- & $4.7\times10^{-2}$ & $0.363$ & $9$\\
   &    & 2 & 7 & $1.2\times10^{-13}$ & $9.415\times10^{-6}$ & --- & $4.7\times10^{-2}$ & $0.363$ & $9$\\
10 & 30 & 1 & 7 & $1.2\times10^{-13}$ & $3.913\times10^{-7}$ & $3.914\times10^{-7}$ & $4.7\times10^{-2}$ & $0.363$ & $12$\\
   &    & 2 & 7 & $1.1\times10^{-13}$ & $3.394\times10^{-7}$ & $3.395\times10^{-7}$ & $4.7\times10^{-2}$ & $0.363$ & $12$\\
15 & 45 & 1 & 7 & $1.6\times10^{-13}$ & $2.176\times10^{-7}$ & --- & $4.7\times10^{-2}$ & $0.363$ & $16$\\
   &    & 2 & 6 & $9.6\times10^{-13}$ & $9.716\times10^{-8}$ & --- & $4.7\times10^{-2}$ & $0.363$ & $14$\\
20 & 60 & 1 & 6 & $9.8\times10^{-13}$ & $1.977\times10^{-7}$ & $1.977\times10^{-7}$ & $4.7\times10^{-2}$ & $0.363$ & $19$\\
   &    & 2 & 6 & $9.8\times10^{-13}$ & $3.442\times10^{-8}$ & $3.443\times10^{-8}$ & $4.7\times10^{-2}$ & $0.363$ & $19$\\
25 & 75 & 1 & 7 & $2.3\times10^{-13}$ & $1.953\times10^{-7}$ & --- & $4.7\times10^{-2}$ & $0.363$ & $49$\\
   &    & 2 & 6 & $9.7\times10^{-13}$ & $1.588\times10^{-8}$ & --- & $4.7\times10^{-2}$ & $0.363$ & $43$\\
30 & 90 & 1 & 7 & $3.0\times10^{-13}$ & $1.949\times10^{-7}$ & $1.949\times10^{-7}$ & $4.7\times10^{-2}$ & $0.363$ & $85$\\
   &    & 2 & 7 & $2.5\times10^{-13}$ & $8.226\times10^{-9}$ & $8.228\times10^{-9}$ & $4.7\times10^{-2}$ & $0.363$ & $86$\\
\bottomrule
\end{tabular}
\end{table}

\subsection{Nearby data, time reversal and reachability}
\label{subsec:num-nearby}

\begin{figure}[H]
\centering
\includegraphics[width=0.9\textwidth]{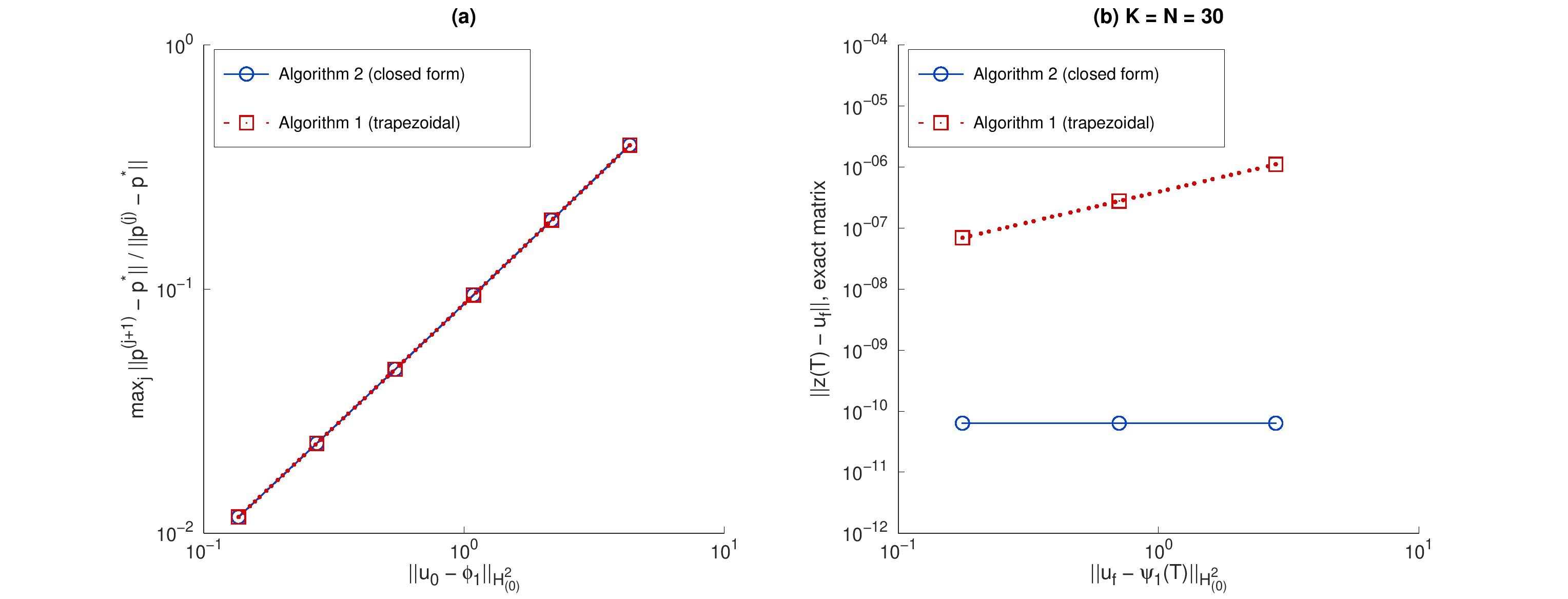}
\caption{Figure (a) nearby initial data, $K=10$, $N=30$: largest successive ratio
$\|p^{(j+1)}-p^*\|/\|p^{(j)}-p^*\|$ against
$\|u_0^\varepsilon-\varphi_1\|_{H^2_{(0)}}$. In figure (b) are presented the reachability, $K=N=30$:
error at $T$ of the transfer $\varphi_1\to u_f$ against the distance of $u_f$
to $\psi_1(T)$.}
\label{fig:num-reach}
\end{figure}

We tested Proposition~\ref{prop:newton-nearby-u0} with
$u_0^\varepsilon\propto\varphi_1+\varepsilon(10^{-2}\varphi_2-5\times10^{-3}\varphi_3+3\times10^{-3}\varphi_4)$,
$\varepsilon\in\{0.25,0.5,1,2,4,8\}$, so that
$\|u_0^\varepsilon-\varphi_1\|_{H^2_{(0)}}$ ranges from $0.136$ to $4.33$, with
$K=10$, $N=30$. Both algorithms converged for every $\varepsilon$, in $5$ to
$15$ corrections. The observed rate $q$ grows from $0.0092$ to $0.284$,
approximately in proportion to $\varepsilon$
(Figure~\ref{fig:num-reach}(a)), and the terminal error of Algorithm~2 grows
approximately linearly, with $\mathcal E/\varepsilon$ between
$3.36\times10^{-7}$ and $3.57\times10^{-7}$ (\S S6). \nv{The constant $q$
asserted by the proposition is not computed;} the observed rate depends on the
distance to $\varphi_1$.

Corollary~\ref{cor:fixed-target} rests on time reversal combined with complex
conjugation. For the controls of \S\ref{subsec:num-newton} at $K=30$, the
reflected control $q(t)=p(T-t)$ is again an element of $\mathcal U_{30}$, and
the Galerkin solution of dimension $90$ started from $\varphi_1$ with control
$q$ reaches $e^{-i\lambda_1T}\overline{u_0}$ with the same error as the
forward problem, to $1.5\times10^{-6}$ in relative terms for Algorithm~2
(\S S6): the discrete scheme reproduces the reversibility on which the
corollary rests.

We tested the reachability of targets other than $\psi_1(T)$, the content of
Theorem~\ref{thm:urbani-schrodinger} and Remark~1, through the fixed-target
form. For
\begin{align*}
u_f&=\frac{\psi_1(T)+\varepsilon w}{\|\psi_1(T)+\varepsilon w\|_{L^2}},\\
w&=(0.01{+}0.004i)\varphi_2+({-}0.005{+}0.002i)\varphi_3+(0.003{-}0.001i)\varphi_4+0.002i\,\varphi_5,
\end{align*}
with $\varepsilon\in\{0.25,1,4\}$, Corollary~\ref{cor:fixed-target} reduces
the transfer $\varphi_1\to u_f$ to the steering of
$u_0=e^{-i\lambda_1T}\overline{u_f}$ to $\psi_1(T)$, done with $N=K=30$ and
the reflected control. For Algorithm~2 the state $z$ obtained from $\varphi_1$
satisfies $\|z(T)-u_f\|_{L^2}=6.3\times10^{-11}$ and
$\|z(T)-u_f\|_{H^2_{(0)}}\le6.7\times10^{-10}$ for all three targets, whose
distances to $\psi_1(T)$ in $H^2_{(0)}$ are $0.177$, $0.706$ and $2.82$
(Figure~\ref{fig:num-reach}(b)); for Algorithm~1 the error with the exact
matrix grows from $7.0\times10^{-8}$ to $1.1\times10^{-6}$, in proportion to
the size of the control. \nv{The radius $\delta$ of
Theorem~\ref{thm:urbani-schrodinger} is not computed, and reachability is
tested in the Galerkin system only.}

\subsection{Error stagnation due to quadrature}
\label{subsec:num-impl}

\begin{figure}[H]
\centering
\includegraphics[width=0.9\textwidth]{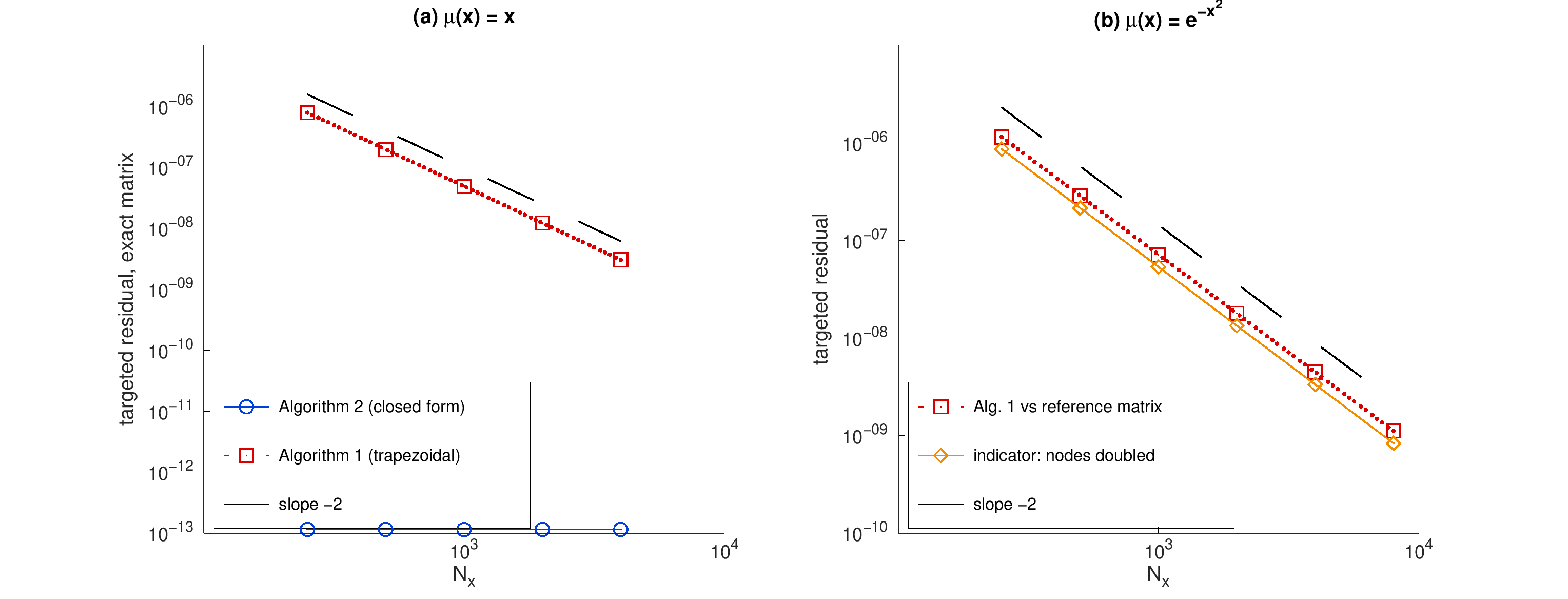}\vskip-0.2cm
\caption{Error stagnation due to quadrature, $K=10$, $N=30$.Figure (a)
$\mu(x)=x$: residual of the control of Algorithm~1 with the exact matrix,
against $N_x$; Algorithm~2 stays at the stopping tolerance, in (b)
$\mu(x)=e^{-x^2}$: residual with the reference matrix and the indicator
computed on $2N_x-1$ nodes.}
\label{fig:num-quad}
\end{figure}

The experiments above show one systematic difference between the
algorithms. Its source is the quadrature error, which
Remark~\ref{rem:observed-rate} places outside the convergence analysis, and
we now isolate its mechanism. With $K=10$ and $N=30$, we ran Algorithm~1
with $N_x\in\{250,500,1000,2000,4000\}$. For $f=\mu\varphi_k\varphi_j$ we
have $f'(0)=0$ and, by the Robin condition,
$$f'(1)=-\varphi_k(1)\varphi_j(1) \quad \mbox{with} \quad |\varphi_k(1)|\to\sqrt2 \, ,$$ so the
Euler--Maclaurin expansion predicts a leading entrywise error
$\displaystyle\frac{h^2}{12}|f'(1)|$ and successive residuals in the ratios
$((N_x'-1)/(N_x-1))^2$, that is, $4.016$, $4.008$, $4.004$, $4.002$. The
residual of the control of Algorithm~1, evaluated with the exact matrix,
decreases from $7.8193\times10^{-7}$ to $3.0301\times10^{-9}$ with ratios
$4.0165$, $4.0081$, $4.0043$, $4.0031$ (Figure~\ref{fig:num-quad}(a)).
Algorithm~1 therefore converges at the rate $h^2$ to the solution of the
exact discrete problem, and at $N_x=500$ its error stagnates at
$1.9468\times10^{-7}$, the same value at $K=10$, $20$ and $30$.

Decomposed mode by mode, the stagnation level is concentrated on the modes
$k=2,3,4$ of $u_0$, with components $2.51\times10^{-8}$,
$1.72\times10^{-7}$ and $8.79\times10^{-8}$ independent of $K$ (\S S7), so
matching more moments cannot remove it. Yet the residual $\rho^{(j)}$ that
Algorithm~1 computes in its own system falls below $10^{-12}$ in every run.
The stagnation is thus undetected by the only error indicator the iteration
provides. The time discretization, by contrast, contributes about
$10^{-11}$ to the terminal state and is negligible at every tested
resolution (\S S7).

In the closed form, 
we reppeated the experiment, now for $\mu(x)=e^{-x^2}$, for which no closed form of
$M$ is available and which satisfies the condition $\mu'(1)\neq0$ of
the discussion preceding \eqref{eq:nonzero-all-modes} ($\mu'(1)=-2/e$). The
reference matrix is the composite Gauss--Legendre rule of
Table~\ref{tab:num-param}, with estimated accuracy $8.7\times10^{-15}$; the
coefficients again alternate in sign from $k=2$ on, and
$\lambda_k|b_k|\in[1.207,3.934]$ for $k\le90$, approaching
$|\mu'(1)|\sqrt2\,\eta_1|\sin r_1|=1.2072$, so the quantitative coupling
\eqref{eq:quantitative-coupling} holds also for this potential on the computed
range. We ran Algorithm~1 with $N_x$ from $250$ to $8000$ at $K=10$, $N=30$
(Table~\ref{tab:num-E16}, Figure~\ref{fig:num-quad}(b)). All seven runs
converged, the residual against the reference decreases at the rate $h^2$,
from $1.148\times10^{-6}$ to $1.113\times10^{-9}$, and the practical indicator
available without a reference, the residual of the control evaluated in the
system assembled with $2N_x-1$ nodes, tracks the true value within a factor
$1.34$ at every $N_x$. Doubling the nodes until this indicator stabilizes is
therefore a workable substitute for the closed form, at the cost of one extra
assembly per check.
\begin{table}[H]
\centering\small
\caption{Algorithm~1 for $\mu(x)=e^{-x^2}$, $K=10$, $N=30$. Residuals of the
returned control with the Gauss--Legendre reference matrix and with the
trapezoidal matrix on $2N_x-1$ nodes; distance to the reference control.}\vskip-0.2cm
\label{tab:num-E16}
\begin{tabular}{rrllll}
\toprule
$N_x$ & $j_\star$ & $\rho$ (own) & residual, reference & indicator, $2N_x-1$ & $\|p-p^{\mathrm{ref}}\|/\|p^{\mathrm{ref}}\|$\\
\midrule
250 & 6 & $1.1\times10^{-13}$ & $1.148\times10^{-6}$ & $8.610\times10^{-7}$ & $2.46\times10^{-4}$\\
500 & 6 & $1.2\times10^{-13}$ & $2.859\times10^{-7}$ & $2.144\times10^{-7}$ & $6.12\times10^{-5}$\\
1000 & 6 & $1.2\times10^{-13}$ & $7.133\times10^{-8}$ & $5.350\times10^{-8}$ & $1.53\times10^{-5}$\\
2000 & 6 & $1.5\times10^{-13}$ & $1.781\times10^{-8}$ & $1.336\times10^{-8}$ & $3.81\times10^{-6}$\\
4000 & 6 & $1.0\times10^{-13}$ & $4.452\times10^{-9}$ & $3.339\times10^{-9}$ & $9.53\times10^{-7}$\\
8000 & 6 & $1.3\times10^{-13}$ & $1.113\times10^{-9}$ & $8.336\times10^{-10}$ & $2.38\times10^{-7}$\\
\bottomrule
\end{tabular}
\end{table}

\subsection{Controlled state and control}
\label{subsec:num-state}

\begin{figure}[H]
\centering
\captionsetup{margin=0pt,font=small}
\begin{minipage}[t]{0.48\textwidth}
\centering
\includegraphics[width=0.95\linewidth]{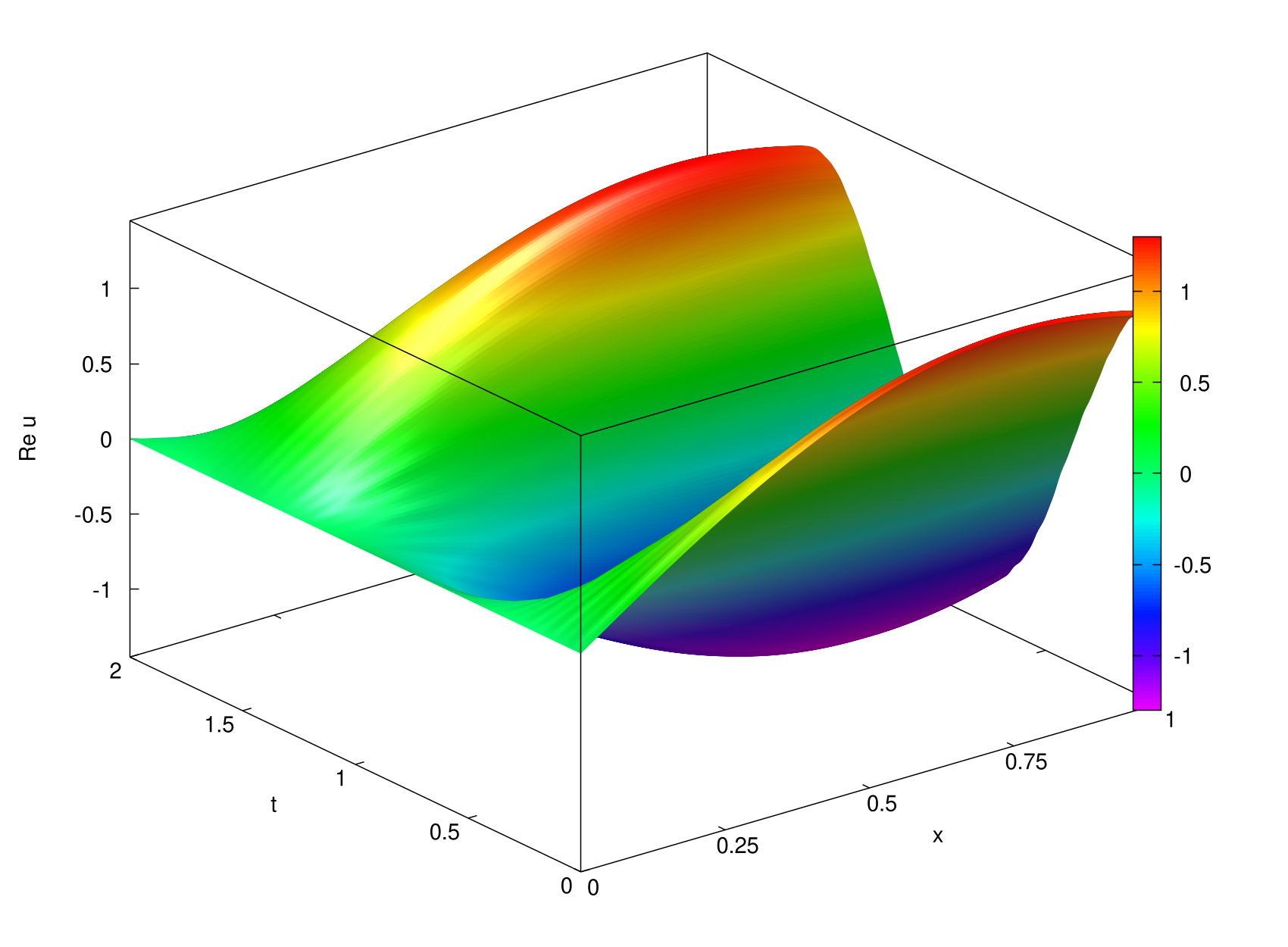}\vskip-0.35cm
\caption{Real part of the controlled state $u^N(t,x)$ computed by
Algorithm~2 with $K=30$ and $N=90$.}
\label{fig:num-real}
\end{minipage}\hfill
\begin{minipage}[t]{0.48\textwidth}
\centering
\includegraphics[width=0.95\linewidth]{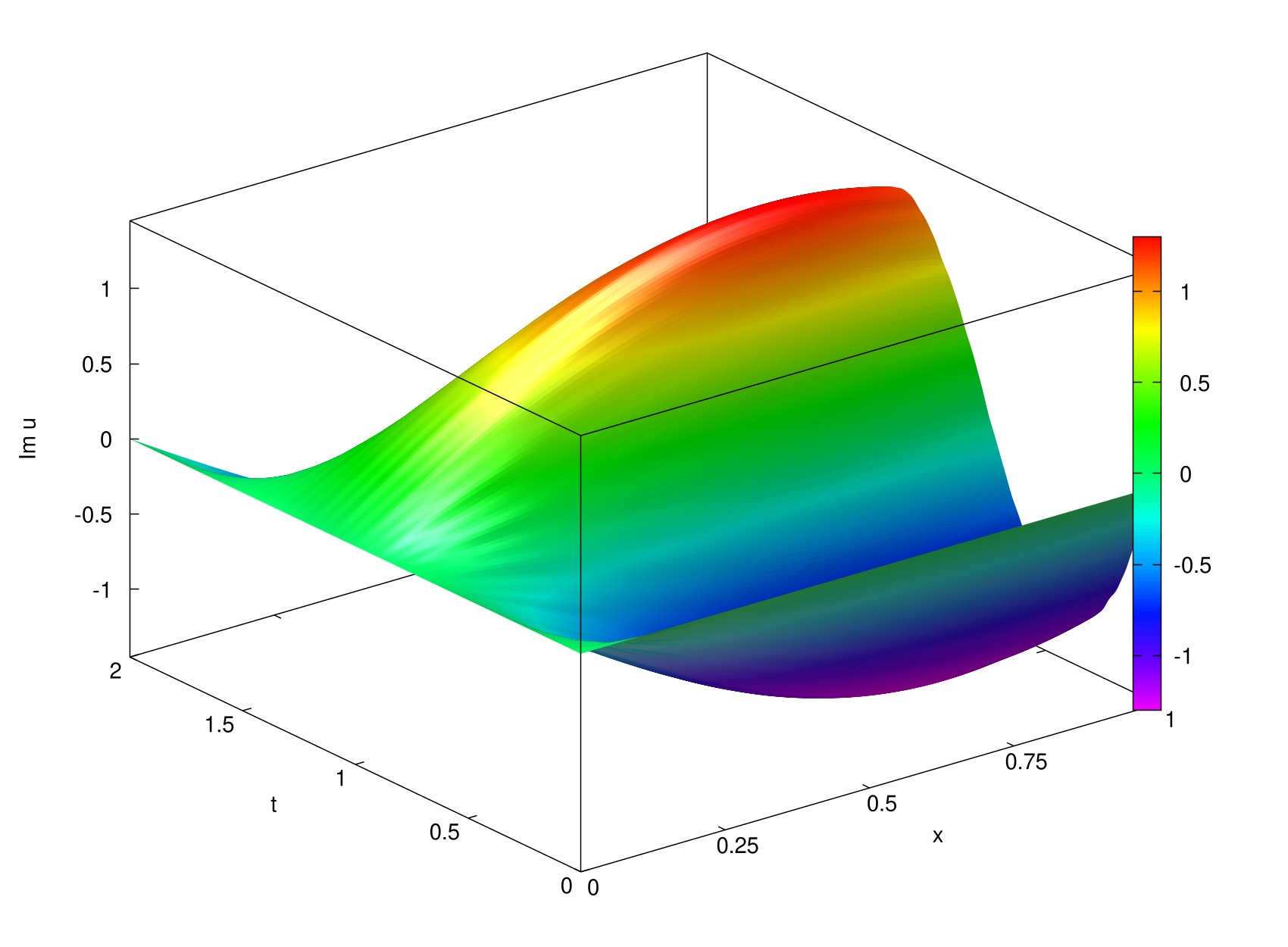}\vskip-0.35cm
\caption{Imaginary part of the controlled state $u^N(t,x)$ computed by
Algorithm~2 with $K=30$ and $N=90$.}
\label{fig:num-imag}
\end{minipage}
\end{figure}

Figures~\ref{fig:num-real} and~\ref{fig:num-imag} show the real and imaginary
parts of the controlled state $u^N(t,x)$ computed by Algorithm~2 at $K=30$ and
propagated in the system with $N=90$. We display only these two surfaces, to avoid redundancy: the state of Algorithm~1 differs from the one shown by at
most $5.5\times10^{-7}$ pointwise, with
$$\displaystyle \sup_t\|u_1(t)-u_2(t)\|=3.1\times10^{-7} \, $$ and the states at $K=10$ and $K=20$
differ from it by $$\sup_t\|u_K(t)-u_{30}(t)\|=6.04\times10^{-7} \ \  \mbox{and} \ \ 
6.22\times10^{-8}  ,$$ for both algorithms. On the scale of the figures, of order
one, none of these differences is visible, so further surfaces would repeat
the same picture. Algorithm~2 is the one displayed because it has the smaller
terminal error (\S\ref{subsec:num-newton}).

At $t=0$ the state is real, with $\max_x|\Real u|=1.2905$ ($\eta_1=1.2934$).
Along the evolution it follows the rotation $e^{-i\lambda_1t}$ of the ground
state, which exchanges the real and imaginary parts. At $t=T$ it reaches
$\psi_1(T)=e^{-i\lambda_1T}\varphi_1$: the amplitudes
$|\cos\lambda_1T|\,\eta_1=0.4770$ and $|\sin\lambda_1T|\,\eta_1=1.2023$ of
Table~\ref{tab:num-data} are reproduced to four digits by both algorithms.
Along the trajectory, $\|u(t)-\psi_1(t)\|$ starts at
$\|u_0-\varphi_1\|=1.1575\times10^{-2}$, peaks at $1.489\times10^{-2}$ at
$t=0.16$, and ends at the terminal values of
Table~\ref{tab:num-E4}; the curves of the two algorithms separate only at the
last instants, where the error of Algorithm~1 is limited by the consistency
error of the quadrature, and the convergence of the states in $K$ is the
content of \eqref{eq:full-convergence} (diagnostics in \S S8).

\begin{figure}[H]
\centering
\includegraphics[width=1.05\textwidth]{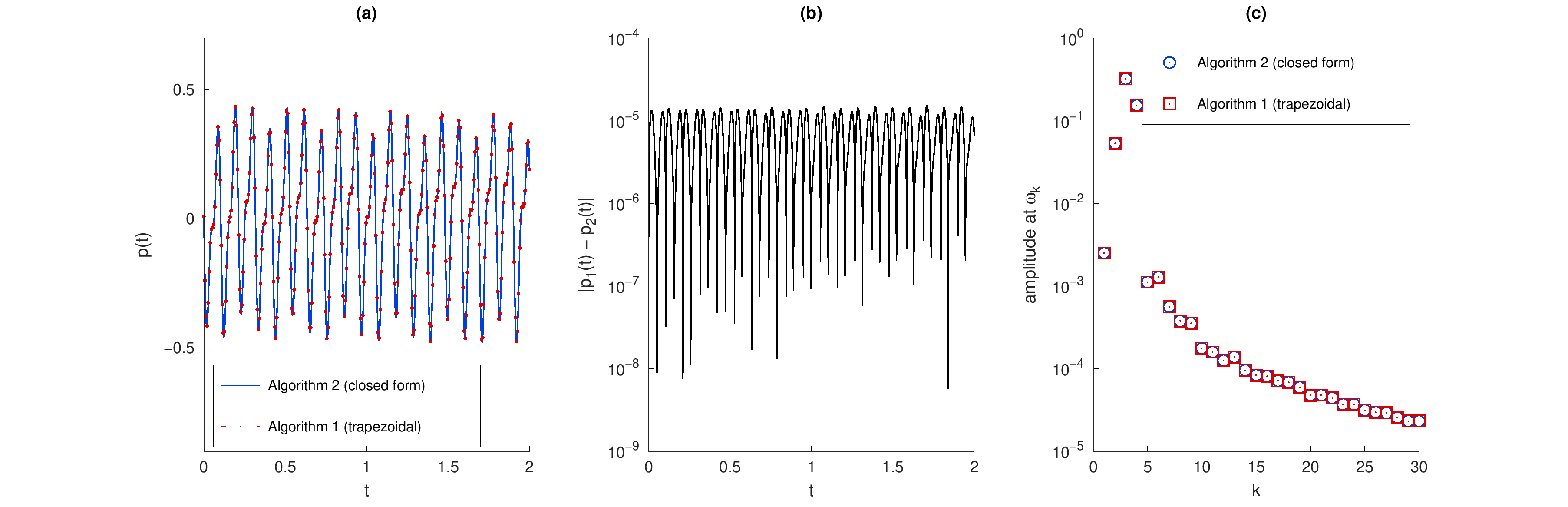}\vskip-0.35cm
\caption{Controls at $K=30$. Fig. (a) present $p(t)$ for both algorithms, Fig (b) compute 
$|p_1(t)-p_2(t)|$ and Fig (c) present the amplitude at frequency $\omega_k$ (constant term at
$k=1$).}
\label{fig:num-control}
\end{figure}

The controls of Algorithm~2 (Figure~\ref{fig:num-control}) satisfy
$\max_t|p|=0.4762$, $0.4765$, $0.4766$, over $20001$ instants, and
$\|p\|_{L^2(0,T)}=0.3606$ at $K=10,20,30$. Their amplitudes at the frequencies
$\omega_k$ are concentrated on $k\le4$, the modes of $u_0$ ($0.053$, $0.323$
and $0.154$ at $k=2,3,4$), and are below $1.3\times10^{-3}$ for $k\ge5$,
decreasing to $2.3\times10^{-5}$ at $k=30$. For $K=10,20,30$,\vspace{.1cm}\\
$$ \displaystyle \max_{0\le i\le 20000}\bigl|p_1(t_i)-p_2(t_i)\bigr|=1.51\times10^{-5},
\qquad t_i=\frac{iT}{20000},
\qquad
\max_{1\le k\le K}\bigl|A_k^{(1)}-A_k^{(2)}\bigr|\le1.2\times10^{-5},$$
where 

$A_k^{(\ell)}=\bigl(\alpha_k^{(\ell)2}+\beta_k^{(\ell)2}\bigr)^{1/2}$ is
the amplitude of $p_\ell$ at the frequency $\omega_k$, with
$$\displaystyle p_\ell(t)=\sum_{k=1}^K\bigl(\alpha_k^{(\ell)}\cos\omega_kt
+\beta_k^{(\ell)}\sin\omega_kt\bigr)\,.$$

\subsection{Concluding remarks and reproducibility}
\label{subsec:num-conclusion}

All Newton runs, for both algorithms, stopped by the tolerance rule. The
computations are consistent with the statements of
Sections~\ref{sec:preliminaries}--\ref{sec:numerical-aproximation} that can be
tested in the Galerkin system: the properties of $b_k$ in
Proposition~\ref{prop:mu-x}, for $\mu(x)=x$ and for $\mu(x)=e^{-x^2}$;
estimate \eqref{eq:abstract-est}, with the order of \eqref{eq:rate}
approached as $\alpha$ decreases to $5/2$; identity
\eqref{eq:delta-pK-projection} and the convergence
\eqref{eq:delta-pK-convergence} of the moment corrections; the geometric
convergence of the Newton iteration, truncated or with all moments matched,
at an observed rate $0.0367$ independent of $K$ and approximately
proportional to the distance of $u_0$ to $\varphi_1$; the convergence of the
controls in $N$ and in $K$; and the transfer from $\varphi_1$ to targets near
$\psi_1(T)$ through the fixed-target form. In \S S1 each result is mapped to
the experiments that test it, and the scope of these tests is stated.

The comparison of the two assemblies adds an observation outside the scope
of the convergence analysis (Remark~\ref{rem:observed-rate}). The quadrature
error of the coupling matrix acts as a systematic perturbation of the
discrete problem: the iteration converges and its internal residual reaches
the tolerance, yet the error of the computed control stagnates, here at
$1.9\times10^{-7}$ for $N_x=500$, a level that no choice of $K$ or $N$
lowers. Since this error is not reflected in the algorithm's own residual,
it must be measured against a more accurate assembly. The indicator of
\S\ref{subsec:num-impl}, which re-evaluates the residual with $2N_x-1$
nodes, does so at negligible cost and does not require a closed form. For
$\mu(x)=x$ the closed form removes this error at equal cost per iteration.

We performed the computations in GNU Octave 11.1.0,
which writes every table and figure of this section and of the
Supplementary Material from the data it produces. The spectral data, the
closed-form matrix, the norms in Tables~\ref{tab:num-data}
and~\ref{tab:num-discrete}, and the terminal errors at $K=10,20,30$ were
recomputed independently, and the time integrator was checked against two
integrators of different construction (\S S1, \S S3).

\section{Comments and conclusions}
\label{sec:conclusions}

This work provides a convergent numerical scheme for the bilinear
control of a one-dimensional Schr\"odinger equation with
Dirichlet--Robin boundary conditions, based on the local controllability
setting developed by Urbani. The numerical construction combines a
spectral Galerkin approximation of the state equation, a truncation of
the associated trigonometric moment problem, and a modified Newton
iteration for the nonlinear end-point map. The analysis shows that the
three approximation mechanisms are consistent with the continuous
control problem. The Galerkin approximation converges with the rate
\eqref{eq:rate}, that is, with order $O(N^{-2})$; the truncated moment
corrections converge strongly in $L^2(0,T;\mathbb R)$; the modified
Newton iteration converges geometrically, uniformly with respect to the
truncation, and remains stable under the Galerkin approximation. At the
control level this yields the successive convergence
\[
p^\ast_{N,K}(u_0)\longrightarrow p^\ast_K(u_0)\longrightarrow p^\ast(u_0),
\]
as $N\to\infty$ for fixed $K$ and then $K\to\infty$, and the
corresponding convergence of the controlled states to the ground-state
trajectory.

Results of experiments presented in Section~\ref{sec:num}, for $\mu(x)=x$, $T=2$ and an
initial state at distance $0.5436$ from $\varphi_1$ in $H^2_{(0)}$, are
consistent with these statements wherever they can be tested in the
Galerkin system. Near the ground state the Galerkin error decays faster
than $N^{-2}$, as Remark~\ref{rem:observed-rate} anticipates, whereas for
data with algebraic decay of their spectral coefficients the order
$N^{-2}$ is approached as the data leave $H^2_{(0)}$, which indicates that
it cannot be improved in general. The Newton iteration contracts with the
same observed rate, $0.0367$, for every truncation index, including the
iteration that matches all Galerkin moments, and the controls converge in
$N$ and in $K$. With the closed-form matrix, the terminal error decreases
from $9.4\times10^{-6}$ at $K=5$ to $8.2\times10^{-9}$ at $K=30$, and to
$7.1\times10^{-10}$ when all moments of a $60$-mode system are matched. In
the Galerkin system, targets close to $\psi_1(T)$, not only $\psi_1(T)$
itself, are reached from $\varphi_1$ through the fixed-target
formulation.

In addition, the numerical experiments quantify two sources of error beyond the scope of the analysis. The time discretization contributes about $10^{-11}$. The
quadrature of the coupling matrix behaves differently: with the
trapezoidal rule on $500$ nodes the computed control solves a perturbed
problem, and its terminal error stagnates near $1.95\times10^{-7}$, a
level of order $h^2$ that no truncation index lowers and that the
residual of the iteration does not reveal. For $\mu(x)=x$ the coupling
matrix has a closed form, which removes this error at no additional
cost. For a potential without a closed form, tested on
$\mu(x)=e^{-x^2}$, the error can be monitored by re-evaluating the
residual of the computed control with $2N_x-1$ quadrature nodes; this
indicator tracks the true error within a factor $1.34$ and decays at the
predicted rate $h^2$.

The computations illustrate the local mechanism established in the
analysis. They do not quantify the size of the local controllability
neighbourhood, since the constants of the theory are not computed, and
the convergence tests concern a single potential and a single final
time. A natural continuation is to derive quantitative convergence rates
for the moment truncation and for the Galerkin--Newton fixed points, and
to develop a fully discrete error analysis that includes quadrature and
time discretization. The error stagnation observed with the trapezoidal
assembly, and the fact that the residual of the iteration does not
detect it, show that the quadrature error must enter such an analysis
explicitly whenever the coupling matrix is assembled numerically.

\subsection*{Acknowledgments}  This work was developed at the Laboratório de Análise Numérica e Aplicações (LANA) \textit{via} edital pró-equipamento/CAPES-PROPG (UFPE).  

\subsection*{Funding} Henriques was partially supported by the Coordenação de Aperfeiçoamento de Pessoal de Nível Superior – Brasil (CAPES) – Finance Code 001. This work forms part of his PhD thesis in the Graduate Program in Mathematics at the Federal University of Pernambuco.  Capistrano–Filho was partially supported by CAPES/CO\-FE\-CUB grant number 88887.879175/2023-00, CNPq grant numbers 301744/2025-4 and 421573/2023-6. Carvalho was partially supported by CNPq grant number 310657/2026-1.

\subsection*{Conflicts of Interest} The authors declare no conflicts of interest.
\subsection*{Data Availability Statement} Supplementary data, including additional information on the numerical experiments and their reproducibility, will be provided as supplementary material to this work.

\makeatletter
\@setaddresses
\let\@setaddresses\@empty
\makeatother


\begin{thebibliography}{100}

\bibitem{AlabauBoussouiraCannarsaUrbani2018}
F.~Alabau-Boussouira, P.~Cannarsa, and C.~Urbani,
\emph{Exact controllability to the ground state solution for evolution
equations of parabolic type via bilinear control},
arXiv:1811.08806 (2018).

\bibitem{AlabauBoussouiraCannarsaUrbani2019}
F.~Alabau-Boussouira, P.~Cannarsa, and C.~Urbani,
\emph{Superexponential stabilizability of evolution equations of
parabolic type via bilinear control},
J. Evol. Equ. \textbf{21} (2021), 941--967.

\bibitem{AlabauBoussouiraCannarsaUrbani2021}
F.~Alabau-Boussouira, P.~Cannarsa, and C.~Urbani,
\emph{Exact controllability to eigensolutions for evolution equations
of parabolic type via bilinear control},
Nonlinear Differ. Equ. Appl. NoDEA \textbf{29} (2022), 38.

\bibitem{BallMarsdenSlemrod1982}
J.~M. Ball, J.~E. Marsden, and M.~Slemrod,
\emph{Controllability for distributed bilinear systems},
SIAM J. Control Optim. \textbf{20} (1982), 575--597.

\bibitem{beauchard2005local}
K.~Beauchard,
\emph{Local controllability of a 1-D Schr\"odinger equation},
J. Math. Pures Appl. \textbf{84} (2005), 851--956.

\bibitem{beauchard2010local}
K.~Beauchard and C.~Laurent,
\emph{Local controllability of 1D linear and nonlinear Schr\"odinger
equations with bilinear control},
J. Math. Pures Appl. \textbf{94} (2010), 520--554.

\bibitem{BeauchardMorancey2014}
K.~Beauchard and M.~Morancey,
\emph{Local controllability of 1D Schr\"odinger equations with bilinear
control and minimal time},
Math. Control Relat. Fields \textbf{4} (2014), 125--160.

\bibitem{boussaid2013weakly}
N.~Boussa\"id, M.~Caponigro, and T.~Chambrion,
\emph{Weakly-coupled systems in quantum control},
IEEE Trans. Automat. Control \textbf{58} (2013), 2205--2216.

\bibitem{bournissou2023local}
M.~Bournissou,
\emph{Local controllability of the bilinear 1D Schr\"odinger equation
with simultaneous estimates},
Math. Control Relat. Fields \textbf{13} (2023), 1047--1080.

\bibitem{CannarsaDucaUrbani2021}
P.~Cannarsa, A.~Duca, and C.~Urbani,
\emph{Exact controllability to eigensolutions of the bilinear heat
equation on compact networks},
Discrete Contin. Dyn. Syst. Ser. S \textbf{15} (2022), 1377--1401.

\bibitem{chambrion2009controllability}
T.~Chambrion, P.~Mason, M.~Sigalotti, and U.~Boscain,
\emph{Controllability of the discrete-spectrum Schr\"odinger equation
driven by an external field},
Ann. Inst. H. Poincar\'e C Anal. Non Lin\'eaire
\textbf{26} (2009), 329--349.

%
%
%

\bibitem{lubich2008analysis}
C.~Lubich,
\emph{From Quantum to Classical Molecular Dynamics:
Reduced Models and Numerical Analysis},
European Mathematical Society, Z\"urich, 2008.

\bibitem{Nersesyan2010}
V.~Nersesyan,
\emph{Global approximate controllability for Schr\"odinger equation
in higher Sobolev norms and applications},
Ann. Inst. H. Poincar\'e C Anal. Non Lin\'eaire
\textbf{27} (2010), 901--915.

\bibitem{pavaloiu2009}
I.~P\u{a}v\u{a}loiu,
\emph{A unified treatment of the modified Newton and chord methods},
Carpathian J. Math. \textbf{25} (2009), 192--196.

\bibitem{russell1978}
D.~L. Russell,
\emph{Controllability and stabilizability theory for linear partial
differential equations: Recent progress and open questions},
SIAM Rev. \textbf{20} (1978), 639--739.

\bibitem{trefethen2000spectral}
L.~N. Trefethen,
\emph{Spectral Methods in MATLAB},
SIAM, Philadelphia, PA, 2000.

\bibitem{urbani2018}
C.~Urbani,
\emph{Bilinear Control of Evolution Equations},
Ph.D. thesis, Sorbonne Universit\'e and Gran Sasso Science Institute,
2020.

\bibitem{yamamoto1987}
T.~Yamamoto,
\emph{A convergence theorem for Newton-like methods in Banach spaces},
Numer. Math. \textbf{51} (1987), 545--557.

\end{thebibliography}
\end{document}